\PassOptionsToPackage{sort&compress}{natbib}
\documentclass[preprint,12pt,nopreprintline]{elsarticle}
\usepackage[T1]{fontenc}
\usepackage{amsmath,mathtools,amsthm}
\usepackage{newtxtext,newtxmath}
\usepackage{microtype,needspace}
\usepackage[a4paper,hmargin=28mm,top=27mm,bottom=29mm,footskip=13mm]{geometry}
\usepackage{xcolor}
\definecolor{navy}{HTML}{164265}
\usepackage[unicode,colorlinks,allcolors=navy,bookmarksnumbered]{hyperref}
\hypersetup{pdftitle={Isolated singularities and Delaunay solutions of the critical Hartree--Lane--Emden system},
 pdfauthor={Tao Feng, Minbo Yang, Xianmei Zhou},
 pdfsubject={Symmetry, sharp periods and Delaunay classification}}
\journal{Calculus of Variations and Partial Differential Equations}
\newtheorem{theorem}{Theorem}[section]
\newtheorem{proposition}[theorem]{Proposition}
\newtheorem{lemma}[theorem]{Lemma}
\newtheorem{corollary}[theorem]{Corollary}
\theoremstyle{plain}
\newtheorem{remark}[theorem]{Remark}
\numberwithin{equation}{section}
\newcommand{\R}{\mathbb R}
\newcommand{\RN}{\mathbb R^N}
\newcommand{\Sn}{\mathbb S^{N-1}}
\newcommand{\dd}{\,\mathrm d}

\newcommand{\eps}{\varepsilon}
\newcommand{\doi}[2]{\href{https://doi.org/#1}{#2}}
\newcommand{\arxiv}[1]{\href{https://arxiv.org/abs/#1}{\nolinkurl{arXiv:#1}}}
\allowdisplaybreaks[1]
\newcommand{\Om}{\mathbb R^N\setminus\{0\}}
\newcommand{\loc}{\mathrm{loc}}
\newcommand{\cT}{\mathcal T}
\newcommand{\cK}{\mathcal K}
\newcommand{\cN}{\mathcal N}
\newcommand{\cL}{\mathcal L}

\newcommand{\cA}{\mathcal A}
\newcommand{\av}[1]{\left\langle #1\right\rangle}
\newcommand{\norm}[1]{\left\|#1\right\|}

\newcommand{\Eh}{E_{\rm hom}}

\begin{document}
\begin{frontmatter}
\title{Isolated singularities and Delaunay solutions of the\\ critical Hartree--Lane--Emden system}
\author{Tao Feng}
\ead{fengtao@zjnu.edu.cn}
\author{Minbo Yang}
\ead{mbyang@zjnu.edu.cn}
\author{Xianmei Zhou\corref{cor}}
\ead{xmzhou@zjnu.edu.cn}
\cortext[cor]{Corresponding author.}
\address{School of Mathematical Sciences, Zhejiang Normal University,\\
321004, Jinhua-ZJ, People's Republic of China}
\nonumnote{Minbo Yang was partially supported by the National Natural Science Foundation of China (No.~12471114) and the Natural Science Foundation of Zhejiang Province (No.~LZ26A010002).}

\begin{abstract}
\fontsize{11.5pt}{14pt}\selectfont
We study positive solutions of the critical Hartree--Lane--Emden system
\[
\begin{cases}
-\Delta u=(|\cdot|^{-\mu}*v^p)v^{p-1},\\
-\Delta v=(|\cdot|^{-\mu}*u^q)u^{q-1}
\end{cases}
\quad\text{in }\mathbb{R}^N\setminus\{0\},
\]
where $N\geq3$, $0<\mu<N$, $p,q>1$, and
\[
\frac1p+\frac1q=\frac{2(N-2)}{2N-\mu}.
\]
On the full critical hyperbola, we establish radial symmetry and sharp two-sided estimates for solutions with a nonremovable singularity at the origin. We also obtain sharp removability criteria in terms of the distribution function of either component. Near the origin, $(u,v)$ is asymptotic to the homogeneous solution at the removability threshold and to a unique Delaunay solution just above it.

The least periods of Delaunay solutions form precisely the interval $(T_*,\infty)$, where $T_*$ is the bifurcation period at the homogeneous solution. Moreover, for $T>T_*$ sufficiently close to $T_*$, the solution of least period $T$ is unique up to dilation.

For $\mu$ sufficiently close to $N$, we obtain a complete classification if~$\min\{p,q\}\geq 2-\mu/N$. Every positive singular solution then has the form
\[
 u(x)=|x|^{-\alpha}U(\log|x|),\qquad
 v(x)=|x|^{-\beta}V(\log|x|),
\]
where $\alpha=(2N-\mu)/(2q)$ and $\beta=(2N-\mu)/(2p)$. The associated Emden--Fowler system has a unique positive equilibrium $(A,B)$, where $A$ and $B$ are fixed positive constants. Either $(U,V)\equiv(A,B)$ or $U$ and $V$ are nonconstant periodic functions with the same least period. For $p\le q$, each $a\in(0,A)$ determines a unique periodic pair $(U,V)$ with $\min_{\mathbb R}U=a$, up to a common translation.

The proofs combine blow-up analysis, variational methods and a weighted comparison argument that exploits the concentration of the rescaled convolution kernel as $\mu\to N^-$.
\end{abstract}
\end{frontmatter}
\thispagestyle{plain}

\section{Introduction}

Let $N\ge3$ and $0<\mu<N$. We consider the critical Hartree--Lane--Emden system
\begin{equation}\label{sys}
\begin{cases}
\displaystyle -\Delta u(x)=\left(\int_{\RN}\frac{v(y)^p}{|x-y|^\mu}\dd y\right)v(x)^{p-1},\\[6pt]
\displaystyle -\Delta v(x)=\left(\int_{\RN}\frac{u(y)^q}{|x-y|^\mu}\dd y\right)u(x)^{q-1},
\end{cases}
\qquad u,v>0\quad\text{in }\RN\setminus\{0\},
\end{equation}
where the exponents lie on the critical hyperbola
\begin{equation}\label{crit}
 p,q>1,\qquad \frac1p+\frac1q=\frac{2(N-2)}{2N-\mu}.
\end{equation}
We assume that $u,v\in C^2(\Om)$ and that both integrals in~\eqref{sys} are finite for every $x\ne0$. We say that the singularity at the origin is removable if~$(u,v)$ extends to a positive classical solution of~\eqref{sys} in~$\RN$.

Our aim is to classify the positive solutions of~\eqref{sys} with a nonremovable singularity at the origin. For the classical Yamabe equation
\[
 -\Delta u=u^{(N+2)/(N-2)},\qquad u>0\quad\text{in }\Om,
\]
Caffarelli, Gidas and Spruck~\cite{CGS} proved that if the origin is a nonremovable singularity, then $u$ is radially symmetric about the origin. By the work of Fowler~\cite{Fowler}, $r^{(N-2)/2}u(r)$ is either constant or a nonconstant periodic function of $\log r$. In the latter case $u$ is called a Delaunay solution. For the classification of positive singular solutions of higher order and fractional Yamabe equations, see~\cite{FK,Koe,ADoRW,ADKRWY}.

Huang, Jiang, Zhou and Zhou~\cite{HJJZ} proved an analogous classification for the critical Lane--Emden system on its full critical hyperbola. If $p=q$ and $u=v$, system~\eqref{sys} reduces to the scalar critical Hartree equation. Feng and Yang~\cite[Theorem~1.3]{FY} classified its positive singular solutions for certain Riesz orders $N-\mu$, including $0<N-\mu\le2$.

Do the positive singular solutions of~\eqref{sys} admit a similar classification? We show that when $p=q$, the two components of every positive singular solution of~\eqref{sys} coincide for all $0<\mu<N$. When $p\ne q$, the two components grow at different rates near the origin. Moreover, even for radial solutions, each integral in~\eqref{sys} depends on the solution at all radii. For the unequal exponents in Theorem~\ref{class}, we prove that every positive singular solution is either homogeneous or of Delaunay type if $N-\mu$ is sufficiently small. Our results on symmetry, asymptotic behaviour and least periods hold on the full critical hyperbola~\eqref{crit}.

To describe the homogeneous singular solution, set
\begin{equation}\label{scales}
 \alpha=\frac{2N-\mu}{2q},\qquad \beta=\frac{2N-\mu}{2p},
 \qquad \alpha+\beta=N-2 .
\end{equation}
In view of~\eqref{crit}, if $(u,v)$ solves~\eqref{sys}, so does $(u_r,v_r)$, where
\[
 u_r(x)=r^\alpha u(rx),\qquad v_r(x)=r^\beta v(rx),\qquad r>0.
\]
A radial solution invariant under dilations has the form $(A|x|^{-\alpha},B|x|^{-\beta})$. Since $\alpha q=\beta p=N-\mu/2$, evaluating~\eqref{sys} at a unit vector $e$ gives
\begin{equation}\label{amp}
 \begin{gathered}
 \alpha\beta A=\kappa B^{2p-1},\qquad
 \alpha\beta B=\kappa A^{2q-1},\\
 \displaystyle\kappa=\int_{\RN}\frac{\dd y}{|e-y|^\mu |y|^{N-\mu/2}} .
 \end{gathered}
\end{equation}
There is a unique pair of positive constants $A,B$ satisfying~\eqref{amp}. The corresponding homogeneous solution is
\begin{equation}\label{model}
 u_0(x)=A|x|^{-\alpha},\qquad v_0(x)=B|x|^{-\beta}.
\end{equation}

Entire solutions of Hartree--Lane--Emden systems have been studied in the conformal case~\cite{WY,Le} and in the subcritical case~\cite{DLY,GNTW}. On the critical hyperbola, Le and Yang~\cite{LeYang} proved the existence of a positive entire solution of finite energy. Lu and Yang~\cite{LY} proved radial symmetry and nondegeneracy, and Guo, Niu, Tang and Wang~\cite{GNTWcrit} established uniqueness up to translations and dilations. Moreover, by~\cite[Corollary~1.2]{LY}, every positive entire solution satisfies
\[
 u^q(|\cdot|^{-\mu}*u^q),\quad v^p(|\cdot|^{-\mu}*v^p)\in L^1(\RN).
\]
For the homogeneous solution~\eqref{model}, both products are constant multiples of $|x|^{-N}$ and hence are not integrable near the origin.

Our first result shows that every positive solution with a nonremovable singularity has the same rates of growth as~\eqref{model}. We impose no growth condition at zero or at infinity.

\begin{theorem}\label{main}
Let $(u,v)$ be a positive solution of \eqref{sys}--\eqref{crit} with a nonremovable singularity at the origin. Then both components are radially symmetric about the origin, with $u'(r)<0$ and $v'(r)<0$ for $r>0$. Moreover,
\begin{equation}\label{apriori}
 C_1\le r^\alpha u(r)\le C_2,\qquad
 C_1\le r^\beta v(r)\le C_2\qquad (0<r<\infty),
\end{equation}
where $C_2$ depends only on $N,\mu,p,q$ and $C_1>0$ may also depend on the solution.
\end{theorem}

For the scalar critical Hartree equation, Andrade, Feng, Piccione and Yang~\cite{AFPY} proved radial symmetry under the assumption that $u(x)\to\infty$ as $x\to0$. Feng and Yang~\cite{FY} improved this result by requiring only that the singularity at the origin be nonremovable. They also obtained sharp two-sided estimates. For the critical Hartree equation with the fractional Laplacian $(-\Delta)^s$ of order $2s$, Andrade et al.~\cite{Frac} established radial symmetry for all $0<s<1$ and $0<\mu<N$.

We first prove the upper bounds in~\eqref{apriori} by a blow-up argument. To prove radial symmetry, we write the Newton and Hartree kernels as averages of Gaussians and use the extension argument in~\cite{GNTW,LY}.

The functions $r^\alpha u(r)$ and $r^\beta v(r)$ may approach their lower limits at zero along different sequences. We estimate the conserved energy along each sequence and add the estimates to show that the energy is strictly negative. The lower bounds in~\eqref{apriori} follow since the energy would vanish if either function had infimum zero on $(0,\infty)$.

We next study the behaviour of $r^\alpha u(r)$ and $r^\beta v(r)$ near zero. For the Yamabe equation in a punctured ball, a positive solution near a nonremovable singularity is asymptotic to a radial solution in~$\Om$~\cite{CGS,KMPS}, possibly of Delaunay type. Han, Li and Li~\cite{HLL} obtained higher order expansions. For related results on fractional and higher order equations, fourth order equations and systems, and the boundary Yamabe problem, see~\cite{CJSX,JX,DY}, \cite{Rat,AdO} and~\cite{JLX}, respectively.

We show that if either $r^\alpha u(r)$ or $r^\beta v(r)$ has a limit at zero, then both limits exist and are equal to $A$ and $B$, respectively.
\Needspace{6\baselineskip}
\begin{theorem}\label{asym}
Under the assumptions of Theorem~\ref{main}, exactly one of the following alternatives holds.
\begin{enumerate}
\item[\textup{(i)}] As $r\to0^+$,
\[
 u(r)=Ar^{-\alpha}(1+o(1)),\qquad v(r)=Br^{-\beta}(1+o(1)).
\]
Moreover,
\begin{equation}\label{rig}
 (u_r,v_r)\longrightarrow (u_0,v_0)\quad\text{in } C^2_{\loc}(\Om)^2 .
\end{equation}
\item[\textup{(ii)}] Both components satisfy
\[
 \begin{aligned}
 0<\liminf_{r\to0^+}r^\alpha u(r)&< A <\limsup_{r\to0^+}r^\alpha u(r)<\infty,\\
 0<\liminf_{r\to0^+}r^\beta v(r)&< B <\limsup_{r\to0^+}r^\beta v(r)<\infty .
 \end{aligned}
\]
\end{enumerate}
\end{theorem}

In particular, unless~\eqref{rig} holds, each of $u-u_0$ and $v-v_0$ changes sign infinitely often near zero. For a related result on the critical biharmonic equation, see~\cite{GHWW}.

Theorems~\ref{main} and~\ref{asym} concern nonremovable singularities. For the scalar Hartree equation, Feng and Yang~\cite[Theorem~1.1]{FY} proved that the singularity is removable if and only if $\liminf_{x\to0}|x|^{(N-2)/2}u(x)=0$. See also~\cite{CZ,GJY} for isolated singularities of Choquard and fractional Hartree equations.

For a solution of~\eqref{sys}, the distribution function of either component determines whether the singularity is removable. In the nonremovable case it also distinguishes the two alternatives in Theorem~\ref{asym}. Let $B_1$ be the unit ball centred at the origin and set
\begin{equation}\label{tails}
\begin{aligned}
 D_u&=\limsup_{\lambda\to\infty}\lambda
 \left(\frac{|\{x\in B_1:u(x)>\lambda\}|}{|B_1|}\right)^{\alpha/N},\\
 D_v&=\limsup_{\lambda\to\infty}\lambda
 \left(\frac{|\{x\in B_1:v(x)>\lambda\}|}{|B_1|}\right)^{\beta/N}.
\end{aligned}
\end{equation}
Replacing $B_1$ in the two level sets by any fixed ball centred at zero leaves $D_u,D_v$ unchanged, provided we keep $|B_1|$ in the denominators.

If the singularity is nonremovable, then $\{x\in B_1:u(x)>u(r)\}=B_r\setminus\{0\}$ for $0<r<1$ by Theorem~\ref{main}. The same holds for $v$. Hence
\[
 D_u=\limsup_{r\to0^+}r^\alpha u(r),\qquad
 D_v=\limsup_{r\to0^+}r^\beta v(r).
\]
If the singularity is removable, $u$ and $v$ are bounded near zero and $D_u=D_v=0$.

We can say more about the oscillations in Theorem~\ref{asym}\,\textup{(ii)} when $D_u$ is slightly larger than $A$ or $D_v$ is slightly larger than $B$. From now on, $U$ and $V$ denote the profiles in the abstract divided by $A$ and $B$, respectively. Thus
\begin{equation}\label{profiles}
 t=\log r,\qquad U(t)=A^{-1}r^\alpha u(r),\qquad
 V(t)=B^{-1}r^\beta v(r).
\end{equation}
The homogeneous solution~\eqref{model} corresponds to $(U,V)=(1,1)$, and dilations of $(u,v)$ correspond to common translations of $(U,V)$. We call $(u,v)$ a \emph{Delaunay solution} if $U$ and $V$ are nonconstant periodic functions with a common period.

\Needspace{4\baselineskip}
\begin{theorem}\label{threshold}
Let $(u,v)$ be a positive solution of~\eqref{sys}--\eqref{crit}. There exist $\eps,\gamma>0$, depending only on $N,\mu,p,q$, such that the following assertions hold.
\begin{enumerate}
\item[\textup{(i)}] The singularity at the origin is removable if and only if~$D_u<A$ \textup{(equivalently,~$D_v<B$)}. In this case~$D_u=D_v=0$.
\item[\textup{(ii)}] The convergence in~\eqref{rig} holds if and only if $D_u=A$ \textup{(equivalently, $D_v=B$)}. In this case, as $r\to0^+$,
\[
 u(r)=Ar^{-\alpha}\bigl(1+O(r^{\gamma})\bigr),\qquad
 v(r)=Br^{-\beta}\bigl(1+O(r^{\gamma})\bigr).
\]
\item[\textup{(iii)}] If
\[
 1<\min\left\{\frac{D_u}{A},\frac{D_v}{B}\right\}<1+\eps ,
\]
then there is a unique Delaunay solution of~\eqref{sys} with normalised profiles $(U_*,V_*)$ such that, as $r\to0^+$,
\[
 \begin{aligned}
 u(r)&=Ar^{-\alpha}\bigl(U_*(\log r)+O(r^{\gamma})\bigr),\\
 v(r)&=Br^{-\beta}\bigl(V_*(\log r)+O(r^{\gamma})\bigr).
 \end{aligned}
\]
Either $D_u$ or $D_v$ determines the periodic pair up to a common translation.
\end{enumerate}
\end{theorem}

In case~\textup{(i)}, the solution extends to all of~$\RN$ and the classification in~\cite{GNTWcrit} applies. For related classifications of positive entire solutions of the Yamabe equation, higher order equations, integral equations and the critical Lane--Emden system, see~\cite{CGS,CL,Lin,WX,CLO,GHPY}.

The asymptotic formula in~\textup{(iii)} fixes the phase modulo the least period. To obtain a single phase, we compare the periodic approximations at successive scales in Section~\ref{sec:phase}.

Theorem~\ref{threshold}\,\textup{(iii)} leads us to ask which least periods can occur for Delaunay solutions of~\eqref{sys}. In the variables~\eqref{profiles}, system~\eqref{sys} takes the form
\begin{equation}\label{eq}
 \begin{cases}
 -U''+(\alpha-\beta)U'+\alpha\beta U=\alpha\beta(H*V^p)V^{p-1},\\
 -V''+(\beta-\alpha)V'+\alpha\beta V=\alpha\beta(H*U^q)U^{q-1}
 \end{cases}\quad\text{in }\R ,
\end{equation}
where convolution is on~$\R$ and, with $\kappa$ and $e$ as in~\eqref{amp},
\begin{equation}\label{hk}
 H(t)=\frac1\kappa\int_{\Sn}
 [2(\cosh t-e\cdot\sigma)]^{-\mu/2}\dd\sigma\quad(t\ne0),\qquad \int_\R H=1 .
\end{equation}

For the fractional Yamabe equation, see~\cite{DG} for the reduction to an integral equation in $\log r$. DelaTorre, del Pino, Gonz\'alez and Wei~\cite{DPGW} constructed periodic solutions by a variational method. For every order in $(0,N)$, Jin and Xiong~\cite[Theorem~1.4]{JX} constructed a nonconstant radial solution for each sufficiently large prescribed period in $\log r$. For the fractional Hartree equation, see~\cite{Frac}.

A function of period $T$ may have least period $T/k$ for some integer $k\ge2$. Feng and Yang~\cite[Theorem~1.2]{FY} determined the range of least periods for the scalar Hartree equation. We do so for~\eqref{eq} on the full critical hyperbola and prove uniqueness up to translation for least periods close to the lower endpoint.

We look for solutions of the linearised system at $(1,1)$ of the form $(a,b)e^{i\omega t}$, with $(a,b)\ne(0,0)$. Substituting into the linearisation of~\eqref{eq}, we obtain
\begin{equation}\label{freq}
 (\alpha^2+\omega^2)(\beta^2+\omega^2)
 =(\alpha\beta)^2\bigl(p-1+p\widehat H(\omega)\bigr)
      \bigl(q-1+q\widehat H(\omega)\bigr),
\end{equation}
where $\widehat H(\omega)=\int_\R H(t)\cos(\omega t)\dd t$. Let $\omega_*$ be the unique positive root of~\eqref{freq} and set $T_*=2\pi/\omega_*$.

\begin{theorem}\label{allT}
Let $p,q$ satisfy~\eqref{crit}. Then the following assertions hold.
\begin{enumerate}
\item[\textup{(i)}] If $0<T\le T_*$, the only positive $T$-periodic solution of \eqref{eq} is $(1,1)$.
\item[\textup{(ii)}] For every $T>T_*$ there exists a positive solution of \eqref{eq} for which both components have least period $T$.
\item[\textup{(iii)}] For $T>T_*$ sufficiently close to $T_*$, the solution in~\textup{(ii)} is unique up to a common translation.
\end{enumerate}
\end{theorem}

For $T>T_*$ we obtain a nonconstant periodic pair by a variational argument. Comparing the variational problems for $T$ and $T/k$, $k\ge2$, we rule out a smaller period.

For $T\le T_*$ we follow Feng and Yang~\cite[Section~4]{FY}. The first equation in~\eqref{eq} gives an upper bound for $\|U'/U\|_2$ in terms of $\|V'/V\|_2$, and the second gives one for $\|V'/V\|_2$ in terms of $\|U'/U\|_2$. For a nonconstant pair both inequalities are strict. Multiplying them contradicts~\eqref{freq} at $\omega=\omega_*$, even when $T=T_*$.

By compactness, all solutions with least period just above $T_*$ lie, up to translation, on the local branch bifurcating from $(1,1)$. On this branch the least period increases strictly with the amplitude when the amplitude is small.

Theorem~\ref{allT} provides examples of the oscillatory solutions in Theorem~\ref{asym}\,\textup{(ii)}. Must every such solution be of Delaunay type on all of~$\Om$? In case~\textup{(i)} of Theorem~\ref{asym}, does the convergence in~\eqref{rig} imply that $(u,v)=(u_0,v_0)$ throughout~$\Om$?

For higher order Yamabe equations, Frank and K\"onig~\cite{FK} and K\"onig~\cite{Koe} proved that the value and first derivative of a bounded positive solution of the Emden--Fowler equation at one point determine the solution on~$\R$. See also~\cite{FKg,AW}. For the critical Lane--Emden system, Huang et al.~\cite[Lemma~4.3]{HJJZ} showed that the value and first derivative of just one component at one point determine both components.

For~\eqref{eq}, however, $V_1\le V_2$ on an interval need not imply $H*V_1^p\le H*V_2^p$ there, since both convolutions involve values outside the interval. When $\mu$ is close to $N$, we can control the contribution from outside the interval and adapt the comparison argument of Huang et al.

We first consider unequal exponents. Interchanging the components and their exponents if necessary, we may assume that $p<q$.

\Needspace{5\baselineskip}
\begin{theorem}\label{class}
Let $p,q$ satisfy~\eqref{crit} and
\begin{equation}\label{range}
 2-\frac{\mu}{N}\le p<q .
\end{equation}
There exists $\eps=\eps(N,q/p)>0$ such that the following assertions hold whenever \mbox{$0<N-\mu<\eps$}.
\begin{enumerate}
\item[\textup{(i)}] Every positive solution of~\eqref{sys} with a nonremovable singularity at the origin is either the homogeneous pair~\eqref{model} or a Delaunay solution of the form
\begin{equation}\label{delform}
 \begin{aligned}
 u(r)&=Ar^{-\alpha}U_m(\log r+\tau),\\
 v(r)&=Br^{-\beta}V_m(\log r+\tau)
 \end{aligned}
 \qquad (r>0),
\end{equation}
where~$0<m<1$ and~$(U_m,V_m)$ is a positive periodic solution of~\eqref{eq} normalised by~$U_m(0)=\min_{\R}U_m=m$.

\item[\textup{(ii)}] For each~$m\in(0,1)$ there is exactly one positive periodic pair $(U_m,V_m)$ satisfying the normalisation in \textup{(i)}. The two components have the same least period~$T(m)$. Each has exactly one minimum and one maximum per period, both nondegenerate. The translation~$\tau$ in~\eqref{delform} is unique modulo~$T(m)$.
\item[\textup{(iii)}] The map $m\mapsto(U_m(T(m)\,\cdot),V_m(T(m)\,\cdot))$ is of class $C^1$ from $(0,1)$ into $H^2(\R/\mathbb Z)^2$. Let $E(m)$ denote the energy~\eqref{energy} of $(U_m,V_m)$ and $\Eh=-\alpha\beta(1-1/(2p)-1/(2q))$ the energy of $(1,1)$. As $m$ increases from zero to one, $E(m)$ decreases strictly from $0$ to $\Eh$. Moreover,
\[
 \lim_{m\to0^+}T(m)=\infty,\qquad
 \lim_{m\to1^-}T(m)=T_* .
\]
\end{enumerate}
The constant~$\eps$ is independent of~$m$ and may be chosen uniformly for~$q/p$ in any compact subinterval of the range given in Remark~\ref{exponents}.
\end{theorem}

\begin{remark}\label{exponents}
By~\eqref{crit}, condition~\eqref{range} allows any $q/p>1$ for $N=3,4$ and is equivalent to $1<q/p\le N/(N-4)$ for $N\ge5$. The upper bound is sharp since any larger fixed ratio gives $p<1$ for $\mu$ close to $N$. At $q/p=N/(N-4)$, $p=2-\mu/N$ is the lower critical exponent for the Choquard equation~\cite[Section~3.1]{MVS}. As $\mu\to N^-$, the limiting system reduces, up to a constant rescaling, to the critical biharmonic equation
\begin{equation*}
 \Delta^2 w=w^{\frac{N+4}{N-4}}\qquad\text{in }\Om\,.
\end{equation*}
\end{remark}

We now explain the main idea of the proof of Theorem~\ref{class}. For fixed $q/p>1$, the exponents $\alpha,\beta$ are independent of $\mu$ and $\alpha<\beta$. We compare two solutions of~\eqref{eq} by multiplying their difference by $e^{-\eta|t|}$ with $\alpha<\eta<\beta$. As $\mu\to N^-$, the kernel in~\eqref{hk} satisfies
\[
 \int_{|s|>\delta} e^{\eta|s|}H(s)\dd s\longrightarrow0\qquad\text{for every }\delta>0 .
\]
This estimate controls the part of the convolution outside the interval of comparison. Passing to the limit in the equations for the normalised difference, we obtain a local system. By comparison we show that two bounded positive solutions of~\eqref{eq} coincide on~$\R$ if their first components have the same value and first derivative at one point.

We then continue the periodic solutions near $(1,1)$ to every minimum $m\in(0,1)$. For an arbitrary nonconstant pair $(U,V)$ arising from Theorem~\ref{main}, we do not know whether $U$ attains its infimum. Choose $t_j$ with $U(t_j)\to\inf_\R U$. Then $U'(t_j)\to0$. For large $j$ we can choose $m$ and $\tau$ in~\eqref{delform} so that $U_m(\cdot+\tau)$ and $U$ agree in value and derivative at $t_j$. It follows that $(U,V)=(U_m,V_m)(\cdot+\tau)$ on~$\R$.

It remains to consider the case $p=q$. By~\eqref{crit}, $p=q=(2N-\mu)/(N-2)$. We subtract the two equations in~\eqref{eq} and use the convexity of $s^p$ for $s>0$ and the positivity of $\widehat H$ to prove that $U=V$. We can then apply the scalar results of Feng and Yang~\cite[Theorems~1.3 and~1.4]{FY}.

\Needspace{6\baselineskip}
\begin{corollary}\label{equal}
Let $p,q$ satisfy~\eqref{crit} with $p=q$. For every $0<\mu<N$, each positive solution of~\eqref{sys} with a nonremovable singularity at the origin satisfies $u\equiv v$.

If, in addition, $N-2\le\mu<N$ or $N-\mu$ is an even integer with $4\le N-\mu\le N-4$, then all the conclusions of Theorem~\ref{class}\,\textup{(i)--(iii)} hold.
\end{corollary}

It remains open whether the classification holds on the full critical hyperbola. Even under the assumptions of Theorem~\ref{class}, we do not know whether the uniqueness in Theorem~\ref{allT}\,\textup{(iii)} holds for every $T>T_*$.

In Section~\ref{radial} we prove Theorems~\ref{main} and~\ref{asym} and derive the removability criterion. In Section~\ref{periods} we determine the asymptotic profiles in Theorem~\ref{threshold} and prove Theorem~\ref{allT}. Section~\ref{classification} is devoted to the global classification in Theorem~\ref{class} and Corollary~\ref{equal}.

We write $B_r(x)$ for the ball of radius $r$ centred at $x$ and $B_r=B_r(0)$. The letter $C$ denotes a positive constant which may vary from line to line. We write $a\lesssim b$ or $b\gtrsim a$ if $a\le Cb$.

\section{Radial symmetry and behaviour at the origin}\label{radial}
\setlength{\abovedisplayskip}{9pt plus 2pt minus 4pt}
\setlength{\belowdisplayskip}{\abovedisplayskip}

The two Hartree potentials have the same scaling exponent. Indeed, by~\eqref{scales},
\begin{equation}\label{powers}
 \alpha q=\beta p=N-\mu/2 .
\end{equation}
Convolution with $|\cdot|^{-\mu}$ reduces this exponent by $N-\mu$, leaving $\mu/2$ in both cases.

\subsection{A priori upper bounds}
Following Huang, Jiang, Zhou and Zhou~\cite[Sections 2--3]{HJJZ}, we prove the upper bounds by a blow-up argument. The first step is to write~\eqref{sys} in integral form by excluding a point mass at the origin in either equation.

Let $\Phi(x)=|x|^{2-N}/((N-2)|\Sn|)$ be the Newton kernel. We write $W=|\cdot|^{-\mu}*v^p$ and $Z=|\cdot|^{-\mu}*u^q$ for the Hartree potentials.

\begin{lemma}\label{rep}
Let~$(u,v)$ be a positive solution of~\eqref{sys}--\eqref{crit}. Then~$v^p$,~$u^q$,~$Wv^{p-1}$ and~$Zu^{q-1}$ are locally integrable in~$\RN$. Moreover,
\begin{equation}\label{fields}
 u=\Phi*(Wv^{p-1}),\qquad v=\Phi*(Zu^{q-1})\qquad\text{in }\Om\,.
\end{equation}
\end{lemma}
\begin{proof}
Since the potentials are finite, we have~$u^q,v^p\in L^1_{\loc}(\RN)$. Applying the Br\'ezis--Lions theorem~\cite[Theorem~1]{BL} to the positive superharmonic functions~$u,v$, we obtain~$Wv^{p-1},Zu^{q-1}\in L^1_{\loc}(\RN)$ and
\[
 -\Delta u=Wv^{p-1}+m_1\delta_{\{0\}},\qquad
 -\Delta v=Zu^{q-1}+m_2\delta_{\{0\}},\qquad m_1,m_2\ge0
\]
in the sense of distributions on~$\RN$.

Suppose that~$m_1>0$. By Green's formula in~$B_1$, we have~$u(x)\gtrsim r^{2-N}=r^{-\alpha-\beta}$ near zero, where~$r=|x|$. More generally, if~$u(x)\gtrsim r^{-\alpha-s}$ for some~$s>0$, then
\[
 Z(x)\gtrsim r^{-\mu}\int_{2r<|y|<3r}u(y)^q\dd y
       \gtrsim r^{-\mu/2-qs}.
\]
Since $(q-1)\alpha+\mu/2=\beta+2$ by~\eqref{scales} and~\eqref{powers}, comparison with the Dirichlet potential of a constant in~$B_{r/2}(x)$ yields
\[
 v(x)\gtrsim r^2\inf_{B_{r/2}(x)}(Zu^{q-1})
       \gtrsim r^{-\beta-(2q-1)s}.
\]
We start with~$s=\beta$ and interchange the components at each step. After two steps the exponent is~$(2p-1)(2q-1)s$, which is larger than~$s$. Eventually~$qs\ge\mu/2$, contradicting the local integrability of~$u^q$. Thus~$m_1=0$, and similarly~$m_2=0$.

The Dirichlet Green potential of~$Wv^{p-1}$ in~$B_R$ is bounded above by~$u$. Letting~$R\to\infty$ gives~$\Phi*(Wv^{p-1})\le u$. The difference is a nonnegative entire harmonic function and hence constant. A positive constant would make~$Z$ infinite. This proves the first identity in~\eqref{fields}, and the second follows by interchanging the components.
\end{proof}

For the upper bounds and the proof of symmetry we treat the two components and their potentials together. With $Y=(u,v,W,Z)$, the integral equations read
\[
 Y_i=J_i*S_i(Y),\qquad S(Y)=(Wv^{p-1},Zu^{q-1},v^p,u^q).
\]
The first two equations have the Newton kernel $J_1=J_2=\Phi$, and the last two have the Hartree kernel $J_3(x)=J_4(x)=|x|^{-\mu}$.

If the upper bounds fail, rescaling about suitable points will send the singularity to infinity and produce a positive entire limit. The following extension of Lu and Yang~\cite[Proposition B.1]{LY} rules out this possibility. For equal Riesz orders $N-\mu$, their exponents $a,b$ agree with $\alpha,\beta$.

\begin{lemma}[Isolation with a receding puncture]\label{isol}
Let~$|z_j|\to\infty$ and suppose that positive classical pairs on~$\RN\setminus\{z_j\}$ solve~\eqref{sys} with finite potentials there. If the pairs converge locally uniformly to a positive entire classical solution with finite potentials, then the punctures are removable for all sufficiently large~$j$.
\end{lemma}
\begin{proof}
Suppose to the contrary that the punctures are nonremovable along a subsequence. Interchanging the components if necessary, we may assume $\alpha\le\beta$. Denote the solutions and their potentials by $Y_j=(u_j,v_j,W_j,Z_j)$ and the entire limit and its potentials by $Y=(u,v,W,Z)$.

By~\cite[Corollary 1.2, Lemmas 3.3 and 3.4, and (3.4)]{LY}, the limit has finite interaction integrals. After a translation both components are radial about zero and strictly decreasing in the radius. Moreover, for some $\sigma>0$ the source $S_2(Y)=Zu^{q-1}$ satisfies
\begin{equation}\label{tailref}
  S_2(Y)(x)\le C(1+|x|)^{-N-\sigma},\qquad
  \sup_x\frac{1}{v(x)}\int_{B_R^c}\Phi(x-y)S_2(Y)(y)\dd y
 \longrightarrow0
\end{equation}
as $R\to\infty$. The difficulty in applying the argument of~\cite[Appendix B.1]{LY} is that no such estimate is available for $v_j$ near $z_j$.

To remove the translation and dilation modes, choose $x_j$ maximising $u_j$ on $\overline B_1$. Since $u$ has a strict maximum at zero, $x_j\to0$. Translating by $x_j$ and dilating by $(u(0)/u_j(x_j))^{1/\alpha}\to1$, we obtain $u_j(0)=u(0)$ and $\nabla u_j(0)=0$. The local limit and the condition $|z_j|\to\infty$ are unchanged.

\emph{Step 1. Control of the negative parts.}
Fix $R$ so large that the supremum in~\eqref{tailref} is at most $1/[2(2p-1)(2q-1)]$. We shall bound the negative parts of all four differences in terms of $\delta_j=\max_i\|Y_{j,i}-Y_i\|_{L^\infty(B_R)}$. Set $d_j=\|(1-v_j/v)_+\|_{L^\infty(\RN)}$.

Since $v_j\ge(1-d_j)v$, we have $W_j\ge(1-d_j)^p W$ and hence $u_j\ge(1-d_j)^{2p-1}u$ by~\eqref{fields}. Repeating the comparison for the second equation gives
\[
  S_2(Y_j)\ge (1-d_j)^{(2p-1)(2q-1)}S_2(Y) .
\]
The positive lower bounds for $u$ and $Z$ on $B_R$ give $S_2(Y_j)\ge(1-C_R\delta_j)S_2(Y)$ there. Outside $B_R$ we use Bernoulli's inequality. Splitting the Newton integral at $R$ and using~\eqref{tailref}, we obtain
\[
 \begin{aligned}
  \frac{v(x)-v_j(x)}{v(x)}
  &\le C_R\delta_j+\frac{(2p-1)(2q-1)d_j}{v(x)}
       \int_{B_R^c}\Phi(x-y)S_2(Y)(y)\dd y\\
  &\le C_R\delta_j+\tfrac12 d_j .
 \end{aligned}
\]
Taking the supremum gives $d_j\le2C_R\delta_j$. The same comparison now yields $Y_j\ge(1-C\delta_j)Y$ and $S(Y_j)\ge(1-C\delta_j)S(Y)$.

If $\delta_j=0$, then $Y_j\ge Y$ and $u_j(0)=u(0)$. Positivity of $\Phi$ in~\eqref{fields} forces $W_jv_j^{p-1}=Wv^{p-1}$ almost everywhere. Since $W_j\ge W$ and $v_j\ge v$, we have $v_j=v$ and hence $u_j=u$, a contradiction.

\emph{Step 2. Passage to the linearised system.}
We normalise the differences of the solutions and their sources by the same local error,
\[
 h_j=\frac{Y_j-Y}{\delta_j},\qquad
 T_j=\frac{S(Y_j)-S(Y)}{\delta_j}.
\]
Then $h_{j,i}=J_i*T_{j,i}$ away from the puncture. By Step~1, $(T_{j,i})_-\le CS_i(Y)$. Evaluating the convolution at zero and using $|h_{j,i}(0)|\le1$, we also control the positive part and obtain
\begin{equation}\label{weight}
 \int_{\RN}J_i(y)|T_{j,i}(y)|\dd y
 \le 1+2CY_i(0).
\end{equation}

So far we know local uniform convergence only for $u_j,v_j$. To avoid using $W_j$ as a coefficient, we write
\[
 T_{j,1}=v_j^{p-1}h_{j,3}
 + W(p-1)h_{j,2}\int_0^1((1-s)v+sv_j)^{p-2}\dd s .
\]
On each fixed ball $B_L$, the values of $u_j,v_j$ eventually lie in a compact subinterval of $(0,\infty)$. Expanding the other sources in the same way gives $|T_j|\le C_L|h_j|$. By~\eqref{weight}, $T_j$ is locally bounded in $L^1$. The corresponding bound for $h_j$ follows by integrating the kernels locally and using~\eqref{weight} on the complement.

Choose an integer~$k>N/\min(2,N-\mu)$. Since~$J_i\in L_{\loc}^{k/(k-1)}$, Young's inequality on~$B_{2L}$ and~\eqref{weight} on its complement give
\begin{equation*}
 \|h_j\|_{L^s(B_L)}\le C_L\bigl(1+\|h_j\|_{L^r(B_{2L})}\bigr),
 \qquad \frac1s=\frac1r-\frac1k,\quad 1\le r\le k\,.
\end{equation*}
Starting with~$r=1$ on~$B_{2^k L}$, we iterate this estimate to obtain a uniform bound on~$B_L$ after~$k$ steps. Local equicontinuity follows from continuity of translations in~$L^1_{\loc}$ and~$|\nabla J_i(y)|\le C J_i(y)/|y|$ for large arguments. The first two components are also locally precompact in~$C^1$ by interior elliptic estimates.

Passing to a subsequence, we have $h_j\to h$ locally uniformly. The expansion of the sources then gives $T_j\to T=S'(Y)h$ locally uniformly, where $S'(Y)$ is the Jacobian of $S$. By the normalisation at zero, $h_1(0)=0$ and $\nabla h_1(0)=0$. The choice of~$\delta_j$ ensures that
\begin{equation}\label{normal}
 \max_i\|h_i\|_{L^\infty(B_R)}=1 .
\end{equation}
Subtracting $h_{j,i}(0)$ from $h_{j,i}(x)$, we use $|J_i(x-y)-J_i(-y)|\le C(L/R')J_i(y)$ for $|x|\le L$ and $|y|>R'>2L$. Thus the contribution from $|y|>R'$ is $O(L/R')$ uniformly in $j$ by~\eqref{weight}. Letting $j\to\infty$ and then $R'\to\infty$, we find
\begin{equation}\label{limits}
 h_i=J_i*T_i+e_i
\end{equation}
for some constants $e_i$. Indeed, at zero dominated convergence applies to the negative parts by Step~1. Fatou's lemma for the positive parts then yields $\int J_i|T_i|<\infty$ and $e_i\ge0$.

\emph{Step 3. Elimination of the constants.}
To eliminate the $e_i$, we test~\eqref{limits} against the derivative of the entire solution under dilations. We first justify the integrations as in~\cite[Appendix B.1, (B.5)--(B.7)]{LY}. In this step $S_i$ denotes $S_i(Y)$.

Since $T_i^-\le CS_i$, we have $h_i^-\le CY_i$ and $J_i*|T_i|\le |h_i|+2CY_i$. Newton's formula for radial functions and~\eqref{tailref} imply~$v\le C\Phi$, whence~$\int v|T_1|<\infty$. Using~$vT_1=(p-1)S_1h_2+S_3h_3$ and the bounds on the negative parts, we deduce that~$\int(S_1|h_2|+S_3|h_3|)<\infty$. In particular,
\[
 \int u|T_2|=\int S_1(\Phi*|T_2|)\le\int S_1(|h_2|+2Cv)<\infty .
\]
The same argument applied to~$uT_2$ gives~$\int(S_2|h_1|+S_4|h_4|)<\infty$. Moreover, $W|T_3|=pS_1|h_2|$, $Z|T_4|=qS_2|h_1|$ and~$e_i\le |h_i|+CY_i$.

To symmetrise the linearisation, let $P$ interchange the first two components and divide the third and fourth by $p$ and $q$, respectively. Then
\begin{equation}\label{symmetrizer}
 P S(Y)=\nabla_Y\left(\frac{Wv^p}{p}+\frac{Zu^q}{q}\right).
\end{equation}
In particular, $P\,S'(Y)$ is symmetric. With absolute values taken componentwise, the estimates above give
\[
 \int_{\RN}\bigl(|T|\cdot PY+(|h|+e)\cdot PS\bigr)\dd x<\infty .
\]

For the dilated solution $Y_\lambda$ with components $\lambda^{k_i}Y_i(\lambda x)$, the corresponding sources are $S_i(Y_\lambda)(x)=\lambda^{s_i}S_i(\lambda x)$, where
\begin{equation}\label{degrees}
 (k_i)_{i=1}^4=(\alpha,\beta,\mu/2,\mu/2),\qquad
 (s_i)_{i=1}^4=(\alpha+2,\beta+2,N-\mu/2,N-\mu/2)\,.
\end{equation}
Newton's formula gives $|ru'|\le(N-2)u$ and the same bound for $v$. For the potentials we differentiate
\begin{equation*}
 W(\lambda x)=\lambda^{N-\mu}\int_{\RN}\frac{v(\lambda y)^p}{|x-y|^\mu}\dd y
\end{equation*}
at $\lambda=1$. For $1/2\le\lambda\le2$, Newton's bound gives $v(\lambda y)\le C v(y)$, so the differentiated integrand is bounded by $C|x-y|^{-\mu}v(y)^p$. Hence $|x\cdot\nabla W|\le CW$, and similarly for $Z$. The product rule now gives $|x\cdot\nabla S_i|\le CS_i$, which justifies differentiation under the integral sign. At $\lambda=1$ we obtain
\begin{equation*}
 \partial_\lambda Y_{\lambda,i}=k_iY_i+x\cdot\nabla Y_i
 =J_i*\bigl(s_iS_i+x\cdot\nabla S_i\bigr)=J_i*\partial_\lambda S_i(Y_\lambda)\,.
\end{equation*}
Since $\partial_\lambda S(Y_\lambda)=S'(Y)\partial_\lambda Y_\lambda$ and $T=S'(Y)h$, symmetry of $P\,S'(Y)$ implies
\[
 h\cdot P\partial_\lambda S(Y_\lambda)=T\cdot P\partial_\lambda Y_\lambda .
\]

Now $J_1=J_2$, so applying $P$ commutes with convolution in the four equations. By evenness of the kernels and Fubini's theorem,
\begin{equation*}
 \int_{\RN}(J_i*T_i)(P\partial_\lambda S(Y_\lambda))_i\dd x
 =\int_{\RN}T_i(P\partial_\lambda Y_\lambda)_i\dd x\,.
\end{equation*}
We now substitute~\eqref{limits} into the identity for $h\cdot P\partial_\lambda S(Y_\lambda)$ and integrate. Summing the last equality over $i$ cancels the convolution terms, leaving $\int_{\RN}e\cdot P\partial_\lambda S(Y_\lambda)\dd x=0$.

By~\eqref{degrees}, $(PS)_i$ scales with exponent $N-k_i$, so $(P\partial_\lambda S(Y_\lambda))_i=(N-k_i)(PS)_i+x\cdot\nabla(PS)_i$. Integration by parts yields
\begin{equation*}
 \int_{\RN}\left(\alpha e_1S_2+\beta e_2S_1+\frac{\mu}{2p} e_3S_3+\frac{\mu}{2q} e_4S_4\right)\dd x=0\,.
\end{equation*}
Indeed, for a cutoff equal to one on~$B_L$ and supported in~$B_{2L}$, the error is bounded by~$C\int_{|x|>L}e\cdot PS\dd x\to0$. Positivity forces~$e_i=0$ for all~$i$.

To check the decay in mean required for nondegeneracy, note that
\[
 \frac1{|B_L|}\int_{B_L}\Phi(x-y)\dd x\le C(L+|y|)^{2-N}.
\]
By~\eqref{limits} and dominated convergence, the averages of $|h_1|$ and $|h_2|$ over $B_L$ tend to zero as $L\to\infty$. The Riesz integrals converge absolutely, with tails tending to zero uniformly on compact sets. Hence, by~\cite[Corollary 1.3]{LY}, $(h_1,h_2)$ is a linear combination of the dilation and translation modes.

The dilation coefficient vanishes because~$h_1(0)=0$. As~$D^2u(0)=-S_1(0)\operatorname{Id}/N$ is invertible,~$\nabla h_1(0)=0$ forces all the translation coefficients to vanish as well. It follows from~\eqref{limits} that~$h_3=h_4=0$, contradicting~\eqref{normal}.
\end{proof}

To apply Lemma~\ref{isol}, we choose the scale $1/M(x)$ below to control both $-\Delta u/u$ and $-\Delta v/v$ after rescaling.

\begin{proposition}\label{bound}
For a nonremovable pair in Theorem~\ref{main}, there is a constant depending only on the parameters such that
\begin{equation}\label{M}
 M(x):=\sqrt{\frac{-\Delta u(x)}{u(x)}}+\sqrt{\frac{-\Delta v(x)}{v(x)}}
 \le \frac{C}{|x|}\qquad(x\ne0)\,.
\end{equation}
In particular, the upper bounds in~\eqref{apriori} hold. More generally, the four functions and their sources satisfy
\begin{equation}\label{bdry}
 Y_i(x)\le C|x|^{-k_i},\qquad S_i(Y)(x)\le C|x|^{-s_i}
\end{equation}
with~$k_i,s_i$ as in~\eqref{degrees}.
\end{proposition}
\begin{proof}
If \eqref{M} fails, we can choose nonremovable pairs $(u_j,v_j)$ and points $y_j$ with $|y_j|M_j(y_j)>4j$. Applying the doubling lemma~\cite[Lemma~5.1]{PQS} to $M_j$ on $\Om$ with parameter $j$, we obtain a point $x_j$ with $|x_j|>2j\ell_j$, where $\ell_j=1/M_j(x_j)$, such that
\[
 \sup_{B_{j\ell_j}(x_j)} M_j\le 2/\ell_j .
\]

This estimate controls both coefficients after rescaling, but gives no comparison between $\ell_j^\alpha u_j(x_j)$ and $\ell_j^\beta v_j(x_j)$. Following~\cite[Lemma B.2]{LY}, we therefore normalise the components separately,
\begin{equation*}
 \tilde u_j(x)=\frac{u_j(x_j+\ell_j x)}{u_j(x_j)},\qquad
 \tilde v_j(x)=\frac{v_j(x_j+\ell_j x)}{v_j(x_j)}\,.
\end{equation*}
The equations for the normalised pair are
\begin{equation}\label{rescale}
 \begin{aligned}
 -\Delta \tilde u_j&=\widetilde W_j \tilde v_j^{p-1}, &\widetilde W_j&=d_{1,j}(|\cdot|^{-\mu}*\tilde v_j^p),\\
 -\Delta \tilde v_j&=\widetilde Z_j \tilde u_j^{q-1}, &\widetilde Z_j&=d_{2,j}(|\cdot|^{-\mu}*\tilde u_j^q) .
 \end{aligned}
\end{equation}
With $a_j=\ell_j^\alpha u_j(x_j)$ and $b_j=\ell_j^\beta v_j(x_j)$, the coefficients are
\[
 d_{1,j}=b_j^{2p-1}/a_j,\qquad d_{2,j}=a_j^{2q-1}/b_j .
\]
In the new coordinates the puncture lies at $-x_j/\ell_j$ and the doubling estimate reads
\[
 \sqrt{\frac{-\Delta \tilde u_j}{\tilde u_j}}+\sqrt{\frac{-\Delta \tilde v_j}{\tilde v_j}}\le2
 \qquad\text{in }B_j\,.
\]
The sum equals one at the origin. Since $\tilde u_j(0)=\tilde v_j(0)=1$, Harnack's inequality and interior estimates give convergence along a subsequence in $C^1_{\loc}$ to a positive pair $(\tilde u,\tilde v)$.

Restricting the convolutions in~\eqref{rescale} at zero to $B_1$ gives
\[
 d_{1,j}+d_{2,j}\le C\bigl(\widetilde W_j(0)+\widetilde Z_j(0)\bigr)\le C .
\]
Passing to a further subsequence, we may assume that both coefficients and both potentials at zero converge. As in the proof of~\eqref{limits}, we subtract the values at zero to control the tails. Since $d_{1,j}\tilde v_j^p$ and $d_{2,j}\tilde u_j^q$ converge locally uniformly, so do $\widetilde W_j$ and $\widetilde Z_j$, with limits
\begin{equation}\label{general}
 \widetilde W=\sigma_1+d_1(|\cdot|^{-\mu}*\tilde v^p),\qquad \widetilde Z=\sigma_2+d_2(|\cdot|^{-\mu}*\tilde u^q) .
\end{equation}
Here $d_i=\lim_j d_{i,j}$ and $\sigma_i\ge0$ by Fatou's lemma. Terms with zero coefficient are omitted. Differentiating the density near the point of evaluation and the kernel elsewhere gives $\widetilde W,\widetilde Z\in C^1_{\loc}$. Thus $(\tilde u,\tilde v)$ is a classical solution of the limiting equations $-\Delta\tilde u=\widetilde W\tilde v^{p-1}$ and $-\Delta\tilde v=\widetilde Z\tilde u^{q-1}$.

If $\widetilde W\equiv0$, then $\tilde u\equiv1$ by Liouville's theorem. Finiteness of $\widetilde Z$ forces $d_2=0$, so $\widetilde Z\equiv1$ by the normalisation at zero. It follows that $-\Delta\tilde v=1$, and the spherical mean of $\tilde v$ at radius $r$ is $1-r^2/(2N)$, contrary to positivity. Interchanging the components excludes $\widetilde Z\equiv0$.

Thus $\sigma_i+d_i>0$ for $i=1,2$. Passing to the limit in the bound for the sum of the square roots, we obtain the estimate in~\cite[(B.8)]{LY}. Proposition B.7 of~\cite{LY} now gives~$d_1,d_2>0$ and~$\sigma_1=\sigma_2=0$.

It remains to recover the critical scaling. Eliminating $a_j$ from the expressions for $d_{1,j},d_{2,j}$ gives
\[
 b_j^{(2p-1)(2q-1)-1}=d_{1,j}^{2q-1}d_{2,j}.
\]
Since the exponent is positive, $a_j$ and $b_j$ have finite positive limits. The pair $(a_j\tilde u_j,b_j\tilde v_j)$ is the critical rescaling of $(u_j,v_j)$ about $x_j$ by $\ell_j$. Its limit solves~\eqref{sys} with finite potentials. For example, $(\lim_j a_j b_j^{1-p})\widetilde W=|\cdot|^{-\mu}*((\lim_j b_j)\tilde v)^p$. The nonremovable puncture $-x_j/\ell_j$ tends to infinity, contradicting Lemma~\ref{isol}. This proves~\eqref{M}.

Fix $x\ne0$ and set $r=|x|$. By~\eqref{M} and Harnack's inequality, $u(y)\asymp u(x)$ and $v(y)\asymp v(x)$ for $|y-x|\le r/2$. Restricting the Hartree integrals to this ball and using~\eqref{powers}, we obtain
\begin{equation*}
 \begin{aligned}
  [r^\beta v(x)]^{2p-1}&\le C r^{\alpha+2}(-\Delta u(x))\le C r^\alpha u(x),\\
  [r^\alpha u(x)]^{2q-1}&\le C r^{\beta+2}(-\Delta v(x))\le C r^\beta v(x).
 \end{aligned}
\end{equation*}
Since $(2p-1)(2q-1)>1$, substituting either inequality into the other proves the upper bounds in~\eqref{apriori}. By~\eqref{amp} and the change of variables $y=|x|z$,
\[
 W(x)\le C\int_{\RN}\frac{\dd y}{|x-y|^\mu |y|^{N-\mu/2}}
 = C\kappa |x|^{-\mu/2}.
\]
The same bound holds for $Z$, and~\eqref{bdry} follows from the expressions for the sources.
\end{proof}

\subsection{Radial symmetry}

Fix a nonremovable pair as in Theorem~\ref{main}. We extend $Y=(u,v,W,Z)$ to the half-space $\mathcal H=\RN\times(0,\infty)$, with $Y(x,0)=Y(x)$ for $x\ne0$. Following~\cite[Section~3.2]{GNTW} and~\cite[Appendix B.3]{LY}, we shall recover the centre of symmetry from the spatial and vertical derivatives of the extension.

We begin with a representation of both kernels as averages of Gaussians. For $L(x)=C_L|x|^{-\nu}$ with $\nu=N-2$ or $\mu$, we have
\begin{equation}\label{gauss}
 L(x-y)=\int_0^\infty g_\rho(x,y)\dd\lambda_L(\rho),\qquad g_\rho(x,y)=e^{-\rho |x-y|^2/2}\,,
\end{equation}
where $\dd\lambda_L(\rho)=C_L\rho^{\nu/2-1}\dd\rho/(2^{\nu/2}\Gamma(\nu/2))$. To average in height, we use the probability measure on $[0,\infty)$ given by
\[
 \pi_{\rho,h}=e^{-\rho h}\sum_{k=0}^\infty
 \frac{(\rho h)^k}{k!}\bigl(\rho e^{-\rho l}\dd l\bigr)^{*k}.
\]
Here the zeroth convolution power is the unit mass at zero and the $k$th power has mean $k/\rho$. Thus $\pi_{\rho,h}(\{0\})=e^{-\rho h}$ and $\int_{[0,\infty)} l\dd\pi_{\rho,h}(l)=h$.

For a source $G$, set
\[
 (\mathcal A_L G)(x,h)=
 \int_0^\infty\int_{\RN} g_\rho(x,y)\int_{[0,\infty)}G(y,l)\dd\pi_{\rho,h}(l)\dd y\dd\lambda_L(\rho).
\]
At $h=0$ this reduces to $L*G(\cdot,0)$. In the proof of symmetry we use the negative vertical derivatives as weights. Their positivity almost everywhere will follow from the next lemma.

\begin{lemma}\label{extension}
The two components and their potentials admit positive extensions with the prescribed boundary values away from the origin. They satisfy~$Y_i=\mathcal A_{J_i}S_i(Y)$ for~$h>0$, where~$J_i$ is the kernel in the corresponding convolution. If~$F$ is any component of~$Y$ or~$S(Y)$ and~$d$ is its scaling exponent in~\eqref{degrees}, then~$F$ is nonincreasing in~$h$ and
\begin{equation}\label{convex}
 (x,\zeta)\longmapsto\log F(x,\zeta-|x|^2/2)
 \quad\text{is convex for }\zeta>|x|^2/2\,.
\end{equation}
The function $F$ is continuous up to the boundary except at~$(0,0)$ and satisfies
\begin{equation}\label{par}
 F(x,h)\le C(|x|^2+2h)^{-d/2}\,.
\end{equation}
\end{lemma}
\begin{proof}
Starting with the prescribed boundary values and zero in $h>0$, we iterate the maps $\mathcal A_{J_i}S_i$ simultaneously. By Lemma~\ref{rep}, the boundary values away from zero are unchanged, and the value at zero does not affect the integrals. The maps preserve order, so the iterates are nondecreasing. Since $\pi_{\rho,h+s}=\pi_{\rho,h}*\pi_{\rho,s}$ for $s\ge0$, averaging preserves monotonicity in height. Each iterate is therefore nonincreasing in $h$.

Only the atom at height zero contributes to the first iterate. The change of variables $\zeta=h+|x|^2/2$ makes the logarithm of the resulting kernel affine in $(x,\zeta)$, since
\begin{equation*}
 \log\big(e^{-\rho h}g_\rho(x,y)\big)=-\rho\zeta+\rho x\cdot y-\rho|y|^2/2\,.
\end{equation*}
By H\"older's inequality, integration against a positive measure preserves log-convexity, as do products and positive powers. The convexity inequalities initially hold with extended values.

To bound a log-convex iterate at~$(x,h)$ with~$h>0$, choose~$w\perp x$ of length~$\sqrt{2h}$. In the coordinates $(x,\zeta)$ of~\eqref{convex} this point is the midpoint of the boundary points over~$x\pm w$. The upper bounds at the boundary therefore give
\begin{equation}\label{mid}
 F(x,h)\le\sqrt{F(x+w,0)F(x-w,0)}\le C(|x|^2+2h)^{-d/2}\,.
\end{equation}
In particular, the iterates are finite even above~$x=0$, so their convex logarithms are continuous in the interior. At a nonzero boundary point the first iterate is lower semicontinuous by Fatou's lemma. Since the continuous boundary data bound all iterates from above, each positive iterate and the limit are continuous there.

To carry out the induction, fix a unit vector $e$ and write $x=a+se$, $y=z+te$, with $a,z\perp e$. Then
\[
 g_\rho(x,y)=e^{-\rho|a-z|^2/2}e^{-\rho(s-t)^2/2}.
\]
For fixed $z\ne0$, the preceding source on $y=z+te$ is positive, continuous up to the boundary and bounded by $C|z|^{-d}$. It is nonincreasing in height and log-convex in $(t,h+t^2/2)$. By~\cite[Lemma 3.1]{GNTW} or~\cite[Lemma B.3]{LY}, averaging in $t$ with Gaussian variance $1/\rho$ and in height with respect to $\pi_{\rho,h}$ preserves these properties.

The factor $e^{-\rho|a-z|^2/2}$ is independent of $s,h$. Integration in $z,\rho$ thus preserves log-convexity along the line through $a$ in direction $e$, as $\zeta=h+s^2/2+|a|^2/2$ there. The omitted set $z=0$ has measure zero. Since the spatial projection of each segment lies in such a line, we obtain~\eqref{convex} and hence~\eqref{mid}. The limit inherits both estimates and solves the extension equations by monotone convergence.
\end{proof}

In this subsection a dot denotes the negative vertical derivative, $\dot F=-\partial_h F$. By~\eqref{convex}, $F$ is convex in $(x,\zeta)$ and hence locally Lipschitz in the interior. For fixed $x\ne0$ the function $h\mapsto F(x,h)$ is continuous at zero, convex and decreasing to zero. Integrating first on compact subintervals of~$(0,\infty)$ and then passing to the endpoints, we find
\begin{equation}\label{dotmass}
 \int_0^\infty\dot F(x,h)\dd h=F(x,0),\qquad \dot F>0\quad\text{almost everywhere}\,.
\end{equation}
Indeed, if the vertical derivative vanished at an interior point, convexity and monotonicity would force the function to remain constant and positive above that point.

To see how the centre enters the argument, consider $F(x,h)=\psi(h+|x-x_0|^2/2)$ with $\psi'<0$. Then $\nabla_x F=(x_0-x)\dot F$, so the vector
\[
 b_F(x,h)=x+\frac{\nabla_xF(x,h)}{\dot F(x,h)}
\]
is identically $x_0$. For the functions in Lemma~\ref{extension}, $b_F$ is defined almost everywhere by~\eqref{dotmass}. If $b_u=x_0$ almost everywhere, the tangential derivatives of $u$ on spheres centred at $x_0$ vanish almost everywhere.

To prove that $b_u$ is constant, we shall apply Jensen's inequality to $(|b_F|-\delta)_+$ and integrate over $\mathcal H$. The last estimate in the next lemma ensures that the resulting integrals are finite both near zero and at infinity.

\begin{lemma}[Uniform estimates in height]\label{height}
Let $F$ be a component of $Y$ or $S(Y)$ of degree $d$. For $r=|x|>0$,
\begin{equation}\label{increment}
 0\le F(x,0)-F(x,h)\le C F(x,0)\min(1,h/r^2)\,.
\end{equation}
At almost every interior point,
\begin{equation}\label{gradient}
 \dot F(x,h)\le C(r^2+h)^{-(d+2)/2},\qquad
 |\nabla_x F(x,h)|\le C(r^2+h)^{-(d+1)/2}\,.
\end{equation}
For any~$\delta>0$ we also have
\begin{equation}\label{flat}
 \dot F(x,h)\big(|b_F(x,h)|-\delta\big)_+
 \le
 \begin{cases}
 C_\delta,&r<\delta/4,\\
 C r^{-d-1},&r\ge\delta/4\,.
 \end{cases}
\end{equation}
\end{lemma}
\begin{proof}
For $|y-x|\le r/4$, we claim that $F(y,0)\asymp F(x,0)$. For $u,v$ this follows from~\eqref{M} and Harnack's inequality. For $W$, the contribution of $B_{r/2}(x)$ at either point is comparable to $r^{N-\mu}v(x)^p$, and the kernels are comparable outside the ball. The same argument applies to $Z$, proving the claim also for the sources. In particular, restricting the integral for $Y_i=\mathcal A_L G$ to $B_{r/4}(x)$, with $G=S_i(Y)$ and $L(x)=C_L|x|^{-\nu}$, gives
\begin{equation}\label{masslocal}
 r^{N-\nu} G(x,0)\le C Y_i(x,0)\,.
\end{equation}

We prove~\eqref{increment}, a relative version of~\cite[(B.41)]{LY}, by induction. By monotonicity we may assume $h\le r^2$. Choose an integer $k$ with $2/k<\min(2,N-\mu)$. The estimate with $(h/r^2)^{j/k}$ in place of $h/r^2$ is immediate for $j=0$. Suppose it holds for some $j<k$. For $|y-x|<r/4$, H\"older's inequality on $(0,\infty)$ with respect to $\pi_{\rho,h}$ gives
\begin{align*}
 \int_{(0,\infty)}\bigl(G(y,0)-G(y,l)\bigr)\dd\pi_{\rho,h}(l)
 &\le C G(x,0)(h/r^2)^{j/k}\min(1,\rho h)^{1-j/k}\\
 &\le C G(x,0)(h/r^2)^{(j+1)/k}(\rho r^2)^{1/k}\,.
\end{align*}
Here we used the first moment $h$ and the bound $\pi_{\rho,h}((0,\infty))=1-e^{-\rho h}\le\min(1,\rho h)$. The extra factor $(\rho r^2)^{1/k}$ is integrable against the Gaussian average. Indeed, $\nu+2/k<N$, so~\eqref{gauss} and~\eqref{masslocal} yield
\begin{align*}
 &G(x,0)\int_{B_{r/4}(x)}\int_0^\infty
    (\rho r^2)^{1/k}g_\rho(x,y)\dd\lambda_L(\rho)\dd y\\
 &\qquad\le C G(x,0)r^{2/k}\int_{|z|<r/4}|z|^{-\nu-2/k}\dd z
 \le C G(x,0)r^{N-\nu}\le C Y_i(x,0).
\end{align*}
Outside the ball we bound the difference by~$\rho hG(y,0)$. The identity
\begin{equation}\label{moment}
 \int_0^\infty \rho g_\rho(x,y)\dd\lambda_L(\rho)=\nu |x-y|^{-2} L(x-y)
\end{equation}
bounds this contribution by~$C(h/r^2)Y_i(x,0)$. This completes the induction step for the four fields. For their products and powers, we apply~$1-st^a\le(1-s)+\max(1,a)(1-t)$ for~$s,t\in[0,1]$ and~$a>0$ to the ratios of the fields to their boundary values. Thus~\eqref{increment} holds even for~$p,q$ below two.

By convexity in $h$,
\[
 \dot F(x,h)\le
 \begin{cases}
  \bigl(F(x,0)-F(x,h)\bigr)/h,&0<h\le r^2,\\
  2F(x,h/2)/h,&h>r^2 .
 \end{cases}
\]
The first bound in~\eqref{gradient} follows from~\eqref{increment} and~\eqref{par}. To estimate the spatial gradient, we evaluate the supporting plane of $(x,\zeta)\mapsto F(x,\zeta-|x|^2/2)$ at the boundary point over $x+w\ne0$. This gives
\begin{equation}\label{support}
 w\cdot\nabla_x F(x,h)+(h-|w|^2/2)\dot F(x,h)
 \le F(x+w,0)-F(x,h)\,.
\end{equation}
Choose~$w$ along the gradient, of length~$r/2$ if~$h\le r^2$ and~$2\sqrt h$ if~$h>r^2$. Then~$|x+w|\gtrsim\sqrt{r^2+h}$. The second estimate in~\eqref{gradient} now follows from the first and the boundary estimate.

For $r\ge\delta/4$, the left-hand side of~\eqref{flat} is bounded by $r\dot F+|\nabla_x F|$, so the estimate follows from~\eqref{gradient}. Suppose $r<\delta/4$ and $|b_F|>\delta$. Then $|\nabla_x F|>(3\delta/4)\dot F$. Taking $w$ of length $\delta/2$ along the gradient in~\eqref{support} and noting that $|x+w|\ge\delta/4$, we obtain
\begin{equation*}
 \frac{\delta}{3}|\nabla_x F|
 \le \frac{\delta}{2}|\nabla_x F|-\frac{\delta^2}{8}\dot F
 \le C_\delta\,.
\end{equation*}
This controls both~$|\nabla_x F|$ and~$r\dot F$ there, proving~\eqref{flat}.
\end{proof}

To express $b_{Y_i}$ as a weighted average of $b_{S_i}$, we verify the identities of Lu and Yang~\cite[(B.43), pp.~72--73]{LY} in the presence of the puncture. The common kernel for $\dot Y_i$ and $\nabla_xY_i+x\dot Y_i$ involves the height variables through
\[
 T_\rho(h,l)=\rho e^{-\rho(h+l)}
 \sum_{n=0}^\infty\frac{(\rho^2hl)^n}{(n!)^2}.
\]
For $\xi=(x,h)$ and $\eta=(y,l)$ in $\mathcal H$, let
\[
 \cK_L(\xi,\eta)=\int_0^\infty g_\rho(x,y)T_\rho(h,l)\dd\lambda_L(\rho),\qquad
 (\cT_L b)(\xi)=\int_{\mathcal H}\cK_L(\xi,\eta)b(\eta)\dd\eta\,.
\]
By the kernel estimates preceding~\cite[(B.43)]{LY}, $\cK_L$ is symmetric and, for~$x\ne y$,
\begin{equation}\label{kernel}
 0<\cK_L(\xi,\eta)\le \nu |x-y|^{-2}L(x-y),\qquad
 \int_0^\infty\cK_L(\xi,\eta)\dd l=L(x-y)\,.
\end{equation}

The desired average follows by dividing the second identity in~\eqref{twoid} by the first.

\begin{lemma}\label{average}
If~$Y_i=\mathcal A_L G$ is any of the four equations, then almost everywhere on~$\mathcal H$,
\begin{equation}\label{twoid}
 \dot Y_i=\cT_L\dot G,\qquad
 \dot Y_ib_{Y_i}=\cT_L(\dot Gb_G)\,.
\end{equation}
The vector integral converges absolutely.
\end{lemma}
\begin{proof}
For fixed $y\ne0$, Lemma~\ref{extension} and~\eqref{dotmass} show that $G(y,\cdot)$ is bounded, nonincreasing and locally absolutely continuous on $[0,\infty)$. Applying the identities of Lu and Yang~\cite[(B.18), (B.44)]{LY} to this function at parameter $1/\rho$, we obtain
\begin{align}
 -\partial_h\int_{[0,\infty)}G(y,l)\dd\pi_{\rho,h}(l)
 &=\int_0^\infty T_\rho(h,l)\dot G(y,l)\dd l,\notag\\
 \rho\,\int_{[0,\infty)}G(y,l)\dd\pi_{\rho,h}(l)
 &=\int_0^\infty T_\rho(h,l)\bigl(\dot G(y,l)+\rho G(y,l)\bigr)\dd l.\label{by}
\end{align}
Integrating the first identity over a finite height interval and using Tonelli's theorem gives $\dot Y_i=\cT_L\dot G$ almost everywhere.

For the second identity in~\eqref{twoid}, restrict the $\rho$-integral to $1/j\le\rho\le j$ and denote the truncated operators and kernels by a superscript $j$. Differentiating the Gaussian in $x$ and using~\eqref{by}, we integrate the term $\rho(y-x)g_\rho G=-(\nabla_y g_\rho)G$ by parts in $y$. This yields
\begin{equation}\label{vector}
 \nabla_x(\mathcal A_L^jG)(\xi)=
 \int_{\mathcal H}\cK_L^j(\xi,\eta)
 \big[(y-x)\dot G(\eta)+\nabla_y G(\eta)\big]\dd\eta\,.
\end{equation}
For each~$l>0$ the function~$G(\cdot,l)$ is locally Lipschitz across the axis~$y=0$ by Lemma~\ref{extension}. Spatial differentiation at fixed $\rho$ is justified by Gaussian decay and the locally integrable majorant~$C|y|^{-d}$ for~$G(y,0)$, where~$d$ is the degree of this source. The same bounds allow us to remove the spatial cutoff after integration by parts.

To pass to the limit as $j\to\infty$ in~\eqref{vector}, fix~$0<a\le |x|\le b$. When~$|y|<a/2$, the kernel is uniformly bounded by~\eqref{kernel}, but the derivatives of the source may be singular. Integrating these derivatives in height first, we obtain from~\eqref{dotmass} and~\eqref{gradient}
\begin{equation*}
 \int_0^\infty\dot G(y,l)\dd l=G(y,0)\le C|y|^{-d},\qquad
 \int_0^\infty|\nabla_y G(y,l)|\dd l\le C|y|^{1-d}\,.
\end{equation*}
Elsewhere the derivatives are bounded uniformly in height, so we integrate the kernel first. Combining the two estimates gives, uniformly in~$j$,
\[
 \begin{aligned}
 &\int_0^\infty\cK_L^j(\xi,\eta)
 \bigl(|y-x|\dot G(\eta)+|\nabla_y G(\eta)|\bigr)\dd l\\
 &\qquad\le C_{a,b}
 \begin{cases}
 |y|^{-d},& |y|<a/2,\\
 L(x-y),&a/2\le |y|\le2b,\\
 |y|^{-d-1}L(x-y),& |y|>2b .
 \end{cases}
 \end{aligned}
\]
The majorant is integrable since $1<d<N$ and $d+\nu=N+k_i$. Thus the right-hand side of~\eqref{vector} converges by dominated convergence. On the left, local $L^1$ convergence away from $x=0$ gives convergence of the gradients in distributions. Adding $x\dot Y_i$ and using the first identity in~\eqref{twoid}, we obtain the second since $\nabla_yG+y\dot G=\dot G\,b_G$.
\end{proof}

\begin{proof}[Proof of the symmetry assertion in Theorem~\ref{main}]
Let $\cT$ act on component $i$ by $\cT_{J_i}$. By the chain rule and Lemma~\ref{average}, $\dot S=S'(Y)\dot Y$ and $\dot Y=\cT\dot S$. Combining the chain rule for $\nabla_x S$ with the second identity in~\eqref{twoid}, we obtain
\begin{align*}
 b_{S_i}&=\sum_j\frac{\partial S_i}{\partial Y_j}
            \frac{\dot Y_j}{\dot S_i}\,b_{Y_j},\\
 b_{Y_i}(\xi)&=\int_{\mathcal H} b_{S_i}(\eta)
   \frac{\cK_{J_i}(\xi,\eta)\dot S_i(\eta)}{\dot Y_i(\xi)}\dd\eta .
\end{align*}
The weights in each average sum or integrate to one, and the integral converges absolutely by Lemma~\ref{average}. For $\delta>0$ define $Y_\delta$ and $S_\delta$ by
\[
 (Y_\delta)_i=\dot Y_i\bigl(|b_{Y_i}|-\delta\bigr)_+,\qquad
 (S_\delta)_i=\dot S_i\bigl(|b_{S_i}|-\delta\bigr)_+\,.
\]
Applying Jensen's inequality to the convex function $z\mapsto(|z|-\delta)_+$ in each average yields
\begin{equation}\label{chain}
 S_\delta\le S'(Y)Y_\delta,\qquad Y_\delta\le\cT S_\delta .
\end{equation}

We claim that $Y_\delta=\cT S_\delta$ almost everywhere. Recall that the map $P$ in~\eqref{symmetrizer} interchanges the first two entries and divides the last two by $p,q$, respectively. Consider the integrals
\begin{equation}\label{finite}
 \int_{\mathcal H}(P\dot S)\cdot Y_\delta\dd\xi,\qquad
 \int_{\mathcal H}(P\dot Y)\cdot S_\delta\dd\xi.
\end{equation}
Each summand is a constant multiple of $\dot F(|b_F|-\delta)_+\dot G$, where $F$ and $G$ have degrees $d$ and $N-d$ by~\eqref{degrees}. By~\eqref{flat} and~\eqref{dotmass},
\[
 \int_0^\infty \dot F(|b_F|-\delta)_+\dot G\dd h\le
 \begin{cases}
 C_\delta |x|^{-(N-d)},& |x|<\delta/4,\\
 C |x|^{-N-1},&|x|\ge\delta/4 .
 \end{cases}
\]
Thus both integrals are finite.

We test the two inequalities in~\eqref{chain} against $P\dot Y$ and $P\dot S$, respectively. By~\eqref{symmetrizer}, $S'(Y)^{\mathsf T}P\dot Y=P\dot S$. Also, $\cT(P\dot S)=P\dot Y$ since $J_1=J_2$. The symmetry of the kernels and Tonelli's theorem therefore give
\begin{equation}\label{closing}
 \int_{\mathcal H}(P\dot S)\cdot Y_\delta
 \le \int_{\mathcal H}(P\dot Y)\cdot S_\delta
 \le \int_{\mathcal H}(P\dot S)\cdot Y_\delta .
\end{equation}
By the finiteness of~\eqref{finite}, equality holds throughout~\eqref{closing}. Since every entry of $P\dot S$ is positive, $Y_\delta=\cT S_\delta$ almost everywhere.

It suffices to consider the fourth equation $Z=\mathcal A_{J_4}(u^q)$. Fix $\xi$ where~\eqref{twoid} holds and $(Y_\delta)_4=(\cT S_\delta)_4$ for all positive rational $\delta$. Such points have full measure. Since $b_{u^q}=b_u$, the vector $x_0=b_Z(\xi)$ is a weighted average of $b_u$. For every rational $\delta>|x_0|$, equality in Jensen's inequality gives
\begin{equation*}
 \int_{\mathcal H} (|b_u(\eta)|-\delta)_+
 \frac{\cK_{J_4}(\xi,\eta)\dot S_4(\eta)}{\dot Z(\xi)}\dd\eta
 =(|x_0|-\delta)_+=0\,.
\end{equation*}
Letting $\delta\to |x_0|^+$ and using positivity of the weight, we obtain $|b_u|\le |x_0|$ almost everywhere. With the same weight, the average of $|b_u-x_0|^2$ equals that of $|b_u|^2-|x_0|^2$ and is therefore zero. Hence $b_u=x_0$ almost everywhere on $\mathcal H$.

We have proved that
\[
 \nabla_x u(x,h)=(x_0-x)\dot u(x,h)\quad\text{a.e. in }\mathcal H.
\]
Thus for almost every $h>0$ the tangential gradient of $u(\cdot,h)$ vanishes about $x_0$. By the Poincar\'e inequality, $u(\cdot,h)$ is constant on almost every sphere centred at $x_0$, hence on every such sphere by continuity. Letting these heights tend to zero proves radial symmetry about $x_0$ wherever the boundary values are defined.

By Lemma~\ref{rep} and the radial symmetry of the kernels, $Z,v,W$ are also radial about~$x_0$. If $x_0\ne0$, reflection $x\mapsto 2x_0-x$ identifies the values near zero with those near the regular point $2x_0$. The pair then extends across zero and satisfies the convolution formulas there by the same reflection, contrary to nonremovability. Thus $x_0=0$.

Returning to the boundary values, we integrate the radial equations. Since Lemma~\ref{rep} excludes a point mass at the origin, we obtain
\begin{align*}
 -r^{N-1}u'(r)&=\int_0^r s^{N-1}W(s)v(s)^{p-1}\dd s>0,\\
 -r^{N-1}v'(r)&=\int_0^r s^{N-1}Z(s)u(s)^{q-1}\dd s>0.\qedhere
\end{align*}
\end{proof}

\subsection{The first integral and the lower bounds}\label{bounds}

At $r=e^t$ the profiles in~\eqref{profiles} are $U=u/u_0$ and $V=v/v_0$. If either ratio approaches zero along a sequence, the energy must vanish. We show that every nonremovable pair has negative energy, proving the lower bounds in~\eqref{apriori}.

To compute the potentials, take a unit vector $e$ and use polar coordinates $y=e^s\sigma$. By~\eqref{powers} and the definition of $H$ in~\eqref{hk},
\[
 (|\cdot|^{-\mu}*v^p)(e^t e)=\kappa B^p e^{-\mu t/2}(H*V^p)(t).
\]
Combining this identity and its analogue for $u$ with~\eqref{amp}, we recover~\eqref{eq}. For the linear and nonlinear terms in this system we write
\begin{equation}\label{operators}
 L_\pm=-\partial_t^2\pm(\alpha-\beta)\partial_t+\alpha\beta,\qquad
 \cN_r(w)=(H*w^r)w^{r-1},\qquad r=p,q.
\end{equation}
On bounded functions the operators~$\alpha\beta L_\pm^{-1}$ are convolutions with the probability kernels
\begin{equation}\label{green}
 G(t)=\frac{\alpha\beta}{\alpha+\beta}
 \begin{cases}e^{-\beta t}& t\ge0,\\e^{\alpha t}&t<0,\end{cases}
 \qquad G^\vee(t)=G(-t).
\end{equation}
We can therefore write the system as
\begin{equation}\label{greenpair}
 U=G*\cN_p(V),\qquad V=G^\vee*\cN_q(U).
\end{equation}
Since both half-lines contribute positively to each convolution, differentiation of~\eqref{greenpair} yields the strict inequalities
\begin{equation}\label{log}
 -\beta<U'/U<\alpha,\qquad -\alpha<V'/V<\beta\,.
\end{equation}
To derive a first integral, we multiply the equations in~\eqref{eq} by $V'$ and $U'$, respectively, and add them. The terms $(\alpha-\beta)U'V'$ and $(\beta-\alpha)V'U'$ cancel. For $w=V^p$ or $U^q$, differentiating $w(H*w)$ leaves an extra term $w(H*w)'$. Its primitive involves pairs of points on opposite sides of $t$,
\[
 \mathcal P[w](t)=\int_{x<t<y}[-H'(y-x)]w(x)w(y)\dd x\dd y .
\]
In the notation of Feng and Yang~\cite[Lemma~2.2]{FY}, $H=K_{N-\mu}/\kappa$. Their formula (2.1) implies $\int_0^\infty s|H'(s)|\dd s=1/2$. Hence $\mathcal P[w]$ converges absolutely for bounded $w$. The first integral
\begin{equation}\label{energy}
\begin{aligned}
 E=U'V'-\alpha\beta UV&+\frac{\alpha\beta}{p}\{V^p(H*V^p)-\mathcal P[V^p]\}\\
            &+\frac{\alpha\beta}{q}\{U^q(H*U^q)-\mathcal P[U^q]\}
\end{aligned}
\end{equation}
is therefore continuous under local $C^1$ convergence of uniformly bounded profiles.

By Proposition~\ref{bound} and~\eqref{log}, both $w$ and $w'$ are bounded for $w=V^p$ or $U^q$. The calculation in the proof of~\cite[Lemma~2.6]{FY} gives~$(\mathcal P[w])'=w(H*w)'$, which cancels the extra term above. Differentiating~\eqref{energy} and using~\eqref{eq}, we obtain
\[
 \begin{aligned}
 E'&=V'\bigl[U''+\alpha\beta(\cN_p(V)-U)\bigr]
       +U'\bigl[V''+\alpha\beta(\cN_q(U)-V)\bigr]\\
   &=(\alpha-\beta)U'V'+(\beta-\alpha)U'V'=0 .
 \end{aligned}
\]

If we restrict the convolutions in~\eqref{greenpair} to intervals of length two centred at the points of evaluation, then~\eqref{log} gives
\begin{equation}\label{lowcompare}
 U\ge C^{-1}V^{2p-1},\qquad V\ge C^{-1}U^{2q-1}.
\end{equation}
The translates of $(U,V)$ are precompact in~$C^2_{\loc}(\R)^2$. Indeed, \eqref{log} and the equations first give precompactness in~$C^1_{\loc}$. Since convolution with~$H$ preserves locally uniform convergence of uniformly bounded sequences, the equations then yield convergence of the second derivatives.

Interchanging the components if necessary, we assume $\alpha\ge\beta$ for the rest of this subsection. Near a small minimum of $U$ we need $\cN_p(V)=o(U)$ to control the growth of $U$ and a bound on $\cN_q(U)$ to estimate the energy.

\begin{lemma}\label{gain}
There exist $\delta>0$ and $\lambda>\beta/\alpha$ such that on $\R$
\[
 \cN_p(V)\le C U^{1+\delta},\qquad \cN_q(U)\le C U^\lambda .
\]
\end{lemma}
\begin{proof}
Choose $0<\sigma<\beta/\alpha$ sufficiently close to $\beta/\alpha$. Since $H(s)=O(e^{-\mu|s|/2})$ at infinity by~\eqref{hk} and $\alpha\sigma<\beta$, we obtain from~\eqref{log}
\[
 (H*U^{\mu\sigma/(2\beta)})(t)
 \le U(t)^{\mu\sigma/(2\beta)}\int_\R H(s)e^{\mu\alpha\sigma |s|/(2\beta)}\dd s
 \le C U(t)^{\mu\sigma/(2\beta)}.
\]
As $U$ is bounded and $q>\mu\sigma/(2\beta)$, this yields $\cN_q(U)\le C U^\lambda$ with $\lambda=q-1+\mu\sigma/(2\beta)$. The exponent $\lambda$ tends to $(\beta+2)/\alpha$ as $\sigma\to(\beta/\alpha)^-$, so $\lambda>\beta/\alpha>\sigma$. In view of $\alpha\sigma<\beta$ and~\eqref{green},
\[
 V=G^\vee*\cN_q(U)\le C(G^\vee*U^\sigma)\le C U^\sigma .
\]
Finally, $p>\mu/(2\beta)$ allows us to use the same estimate for $H*V^p$. In view of~\eqref{powers},
\[
 \cN_p(V)\le C U^{(p-1)\sigma+\mu\sigma/(2\beta)}
            = C U^{(\alpha+2)\sigma/\beta}.
\]
Thus we may take $\delta=(\alpha+2)\sigma/\beta-1>0$.
\end{proof}

\begin{proof}[Completion of the proof of Theorem~\ref{main}]\leavevmode\par\nobreak
\emph{Step 1. A lower bound near the origin.}
Suppose~$\liminf_{t\to-\infty}U(t)=0$. Along a sequence realising this lower limit, the translates of both profiles converge to zero in~$C^1_{\loc}$ by~\eqref{log} and~\eqref{lowcompare}. Continuity of the first integral then gives~$E=0$.

Let $\delta,\lambda$ be as in Lemma~\ref{gain} and choose
\[
 \max\left\{\alpha-\beta,\frac{\beta}{\lambda},\frac{\alpha}{1+\delta}\right\}<\rho<\alpha.
\]

First suppose $\limsup_{t\to-\infty}U(t)>0$. To bound $\cN_q(U)/V$ at a small minimum of $U$, we estimate how long it takes $U$ to return to a fixed level $\epsilon$. Since $(\alpha-\rho)(\beta+\rho)>0$ and $\cN_p(V)=o(U)$, for $\epsilon$ sufficiently small we have
\[
 \big[e^{(\rho-\alpha+\beta)t}(U'-\rho U)\big]'\ge0
 \qquad\text{on }\{U<\epsilon\}.
\]
Choose bounded components of~$\{U<\epsilon\}$ tending to~$-\infty$ with minima~$U(t_i)\to0$, and denote their right endpoints by~$t_i+T_i$. Integrating from~$t_i$ and using~$U'(t_i)=0$, we find for~$0\le s\le T_i$
\[
 e^{-\rho s}U(t_i+s)\ge U(t_i)\left(1-\rho\int_0^s e^{-(2\rho-\alpha+\beta)y}\dd y\right)
 \ge C^{-1}U(t_i).
\]
Taking $s=T_i$ gives $T_i\le C+\rho^{-1}\log(1/U(t_i))$. Since $U(t_i+T_i)=\epsilon$, estimate~\eqref{lowcompare} gives $V(t_i+T_i)\ge C^{-1}\epsilon^{2q-1}$. Hence~\eqref{log} yields
\[
 V(t_i)\ge e^{-\beta T_i}V(t_i+T_i)\ge C^{-1} U(t_i)^{\beta/\rho}.
\]
At~$t_i$ we have~$U'=0$. Using the preceding lower bound and~$\mathcal P\ge0$ in~\eqref{energy}, we obtain

\[
 0=\frac{E}{\alpha\beta UV}\le -1+\frac{\cN_p(V)}{pU}+\frac{\cN_q(U)}{qV}
 \le -1+C(U^\delta+U^{\lambda-\beta/\rho}),
\]
a contradiction since both exponents are positive.

It remains to consider $U(t)\to0$ as $t\to-\infty$. We shall show that $u,v$ are then bounded near zero. By Lemma~\ref{gain} and the choice of $\rho$, for $t\le t_0$ sufficiently negative we have
\[
 \alpha\beta\,\frac{\cN_p(V)}{U}\le (\alpha-\rho)(\beta+\rho)<\alpha\beta.
\]
Thus $e^{\rho t}$ is a supersolution of $(L_+-\alpha\beta\,\cN_p(V)/U)U=0$. Since both functions tend to zero at $-\infty$, comparison gives $U(t)\le U(t_0)e^{\rho(t-t_0)}$ for $t\le t_0$. By Lemma~\ref{gain},
\[
 \cN_p(V)(t)=O(e^{(1+\delta)\rho t}),\qquad
 \cN_q(U)(t)=O(e^{\lambda\rho t}).
\]
Since $(1+\delta)\rho>\alpha$ and $\lambda\rho>\beta$, splitting the convolutions in~\eqref{greenpair} at $t$ and $t_0$ yields $U(t)=O(e^{\alpha t})$ and $V(t)=O(e^{\beta t})$. Thus $u$ and $v$ are bounded near zero.

The contributions to the potentials from outside $B_1$ are smooth near zero. For the local parts, the~$L^1$ translation estimate for~$|x|^{-\mu}$ gives H\"older continuity of any order below~$\min(1,N-\mu)$. Lemma~\ref{rep} and interior estimates now imply that the pair extends across zero as a positive classical solution, a contradiction.

\emph{Step 2. Global lower bounds.}
By Step~1 and~\eqref{lowcompare}, the two numbers
\[
 m_1=\liminf_{t\to-\infty}U(t),\qquad m_2=\liminf_{t\to-\infty}V(t)
\]
are strictly positive. The two lower limits need not be attained along the same sequence. We therefore evaluate $E$ along a minimising sequence for each component.

Choose $t_j\to-\infty$ with $U(t_j)\to m_1$. A subsequence of translates converges to a pair, still denoted by $(U,V)$, with $U(0)=m_1$, $U\ge m_1$ and $V\ge m_2$. Its energy is $E$ by continuity of~\eqref{energy}.

For $w\ge\ell\ge0$, expanding $\mathcal P[w-\ell](0)$ and using $\int_{x<0<y}[-H'(y-x)]\dd x\dd y=1/2$, we find
\begin{equation*}
 \begin{aligned}
  \mathcal P[w](0)&=\mathcal P[w-\ell](0)+\ell(H*w)(0)-\frac{\ell^2}{2}\\
                  &\ge\ell(H*w)(0)-\frac{\ell^2}{2}\ge\frac{\ell^2}{2}.
 \end{aligned}
\end{equation*}
With $w=U^q$ and $\ell=m_1^q$, the first lower bound cancels the term $U^q(H*U^q)$ at zero in~\eqref{energy}. For $V^p$ we use only $\mathcal P[V^p](0)\ge m_2^{2p}/2$. At the minimum of $U$ we have $U'(0)=0$ and $\cN_p(V)(0)=m_1-U''(0)/(\alpha\beta)\le m_1$. Hence
\begin{align*}
 \frac{E}{\alpha\beta}
 &\le -m_1V(0)+\frac{V(0)\cN_p(V)(0)}{p}
       +\frac{m_1^{2q}}{2q}-\frac{m_2^{2p}}{2p}\\
 &\le -\left(1-\frac1p\right)m_1m_2
       +\frac{m_1^{2q}}{2q}-\frac{m_2^{2p}}{2p}\,.
\end{align*}
The energy is the same along both sequences. Taking a second limit with $V(0)=m_2$ and repeating the calculation with the components interchanged, we obtain
\begin{equation*}
 \frac{E}{\alpha\beta}\le -\left(1-\frac1q\right)m_1m_2
       +\frac{m_2^{2p}}{2p}-\frac{m_1^{2q}}{2q}\,.
\end{equation*}
Adding the two estimates cancels the pure powers and gives
\[
 \frac{2E}{\alpha\beta}\le -\left(2-\frac1p-\frac1q\right)m_1m_2<0.
\]
If either component had infimum zero on $\R$, translating along a minimising sequence as in Step~1 would force $E=0$. This contradiction proves the lower bounds in~\eqref{apriori}.
\end{proof}

\subsection{Asymptotic behaviour at the origin}\label{stability}
By~\eqref{apriori}, every limit of translates as $t\to-\infty$ is a positive solution on the line. To prove the oscillatory alternative in Theorem~\ref{asym}, it suffices to show that each component of a nonconstant limit takes values both above and below one.

\begin{lemma}\label{oneside}
Let $(\bar U,\bar V)$ be a bounded positive solution of \eqref{eq} on $\R$. If either component lies on one side of $1$ on the whole line, then $\bar U=\bar V=1$.
\end{lemma}
\begin{proof}
By~\eqref{greenpair}, both components lie on the same side of one. If $\bar V\le1$, then $1-\cN_p(\bar V)\ge H*(1-\bar V^p)\ge H*(1-\bar V)$. Reversing the differences when $\bar V\ge1$, we obtain in either case
\[
 |\bar U-1|\ge G*H*|\bar V-1| .
\]
The corresponding estimate for $|\bar V-1|$ yields $|\bar U-1|\ge M*|\bar U-1|$, where $M=G*G^\vee*H*H$. Since $G*G^\vee$ is even, $M$ is an even probability density with finite second moment. Let $\chi$ be a nonnegative smooth cutoff equal to one near zero and set $\chi_R(t)=\chi(t/R)$. Taylor's formula and evenness give
\begin{align*}
 0\le\int_\R\chi_R\bigl(|\bar U-1|-M*|\bar U-1|\bigr)
 &\le\|\bar U-1\|_\infty\|\chi_R-M*\chi_R\|_1\\
 &\le\frac{\|\bar U-1\|_\infty\|\chi''\|_1}{2R}\int_\R s^2M(s)\dd s\,.
\end{align*}
Letting $R\to\infty$ gives $|\bar U-1|=M*|\bar U-1|$. If $\bar U$ differed from one anywhere, the strict inequality $|\bar U^q-1|>|\bar U-1|$ there would make the estimate for $|\bar V-1|$ strict everywhere, a contradiction. Hence $\bar U=\bar V=1$.
\end{proof}

\begin{proof}[Proof of Theorem~\ref{asym}]
By Theorem~\ref{main}, along any sequence $t_i\to-\infty$ a subsequence of $(U,V)(t_i+\cdot)$ converges in $C^2_{\loc}$ to a bounded positive solution of~\eqref{eq}. If the only limit is $(1,1)$, the whole family converges. Taking $t_i=\log r_i$ gives~\eqref{rig}.

Otherwise let $(\bar U,\bar V)\ne(1,1)$ be such a limit. Since $\bar U(s)=\lim_i U(t_i+s)$ along the chosen subsequence for every fixed $s$, Lemma~\ref{oneside} implies
\[
 \liminf_{t\to-\infty} U(t)\le \inf_\R \bar U<1<\sup_\R \bar U\le\limsup_{t\to-\infty} U(t).
\]
The same argument applies to $\bar V$ and $V$. Returning to \eqref{profiles} proves \textup{(ii)}.
\end{proof}

\begin{proof}[Proof of Theorem~\ref{threshold}\,\textup{(i)} and the equivalence in~\textup{(ii)}]
If the singularity is removable, local boundedness implies $D_u=D_v=0$. Otherwise the superlevel sets are punctured balls centred at zero, as observed after~\eqref{tails}. Thus~\eqref{profiles} gives
\begin{equation}\label{tailformula}
 D_u/A=\limsup_{t\to-\infty} U(t),\qquad
 D_v/B=\limsup_{t\to-\infty} V(t).
\end{equation}
Both equivalences now follow from Theorem~\ref{asym}. We prove the rate in~\textup{(ii)} and the asymptotic formula in~\textup{(iii)} in Section~\ref{sec:phase}.
\end{proof}
By \eqref{apriori}, removability is also equivalent to either of the conditions
\[
 u\in L^{N/\alpha}(B_1),\qquad
 \int_{B_1}\int_{B_1}\frac{u^q(x)u^q(y)}{|x-y|^\mu}\dd x\dd y<\infty .
\]
Indeed, in the singular case each dyadic annulus contributes at least a fixed positive amount to both integrals, since $2\alpha q+\mu=2N$. The same holds for $v$ with $\alpha,q$ replaced by $\beta,p$.

By~\eqref{scales}, the condition $p\ge2-\mu/N$ in~\eqref{range} is equivalent to $\beta\le N/2$. For solutions in Theorem~\ref{main}, $v(r)\asymp r^{-\beta}$ by~\eqref{apriori}. Hence $v$ belongs to weak $L^2(B_1)$ precisely when $p\ge2-\mu/N$, and to $L^2(B_1)$ precisely when the inequality is strict. At equality the integral of $v^2$ diverges logarithmically.

Taking the supremum over all levels in the whole space yields the following characterisation of the homogeneous solution.

\begin{corollary}\label{globalweak}
Under the assumptions of Theorem~\ref{main}, we have
\[
 \sup_{\lambda>0}\lambda
 \left(\frac{|\{x\in\RN:u(x)>\lambda\}|}{|B_1|}\right)^{\alpha/N}\ge A .
\]
The analogous inequality holds for $v$ with $\alpha,A$ replaced by $\beta,B$. Equality in either inequality holds if and only if $(u,v)\equiv(u_0,v_0)$ in $\Om$.
\end{corollary}
\begin{proof}
By Theorem~\ref{main}, for each $\lambda>0$ there is a unique $r>0$ with $u(r)=\lambda$. Hence
\[
 \lambda\left(\frac{|\{u>\lambda\}|}{|B_1|}\right)^{\alpha/N}
 =r^\alpha u(r)=A U(\log r).
\]
If the supremum is at most $A$, then $U\le1$ on $\R$, so Lemma~\ref{oneside} gives $U=V=1$. The same argument applies to $v$. Conversely, the homogeneous pair gives equality in both estimates.
\end{proof}

We next consider the behaviour near the threshold in Theorem~\ref{threshold}. For a nonremovable singularity, set
\begin{equation}\label{defexcess}
 \delta_0=\min\{D_u/A,D_v/B\}-1\ge0 .
\end{equation}

\begin{lemma}\label{qualitative}
Under the assumptions of Theorem~\ref{main}, for every $\sigma>0$ there exists $\eta>0$, depending only on $\sigma,N,\mu,p,q$, such that if $\delta_0\le\eta$, then
\[
 \|(U,V)-(1,1)\|_{C^2((-\infty,t_0])}<\sigma
\]
for some $t_0$ which may depend on the solution.
\end{lemma}
\begin{proof}
Suppose the assertion fails for a sequence of solutions with $\delta_0\to0$. Passing to a subsequence and interchanging the components if necessary, we may assume by~\eqref{tailformula} that
\[
 1\le\limsup_{t\to-\infty} U_n(t)\le1+1/n .
\]
There exists $b_n$ such that $U_n\le1+2/n$ on $(-\infty,b_n]$. Since the conclusion fails on every left half-line, we can choose $t_n<b_n-n$ with
\[
 \sum_{j=0}^2\big|\partial_t^j\big((U_n,V_n)-(1,1)\big)(t_n)\big|\ge\sigma/2 .
\]

For any $s_n\le t_n$, the translates $(U_n,V_n)(s_n+\cdot)$ are precompact in $C^2_{\loc}$ by the uniform upper bound in~\eqref{apriori} and the argument following~\eqref{lowcompare}. Each limit solves~\eqref{eq} and has first component at most one on $\R$. By~\eqref{log} and~\eqref{lowcompare}, either both components vanish identically or both are positive. In the latter case Lemma~\ref{oneside} gives $(1,1)$.

Taking $s_n=t_n$ excludes $(1,1)$ by the choice of $t_n$. Hence $U_n(t_n)\to0$. Since $\limsup_{t\to-\infty}U_n(t)\ge1$, continuity gives $s_n<t_n$ with $U_n(s_n)=1/2$ for large $n$. Neither limit is then possible.
\end{proof}

\section{Asymptotic profiles and least periods}\label{periods}

We use Lemma~\ref{qualitative} and the local branch through $(1,1)$ to complete the proof of Theorem~\ref{threshold}. This branch also enters the proofs of Theorems~\ref{allT}\,\textup{(iii)} and~\ref{class}.

\subsection{Solutions near the homogeneous pair}\label{sec:branch}
Rescaling the logarithmic variable in~\eqref{profiles}, we seek solutions of the form
\begin{equation}\label{branch:ansatz}
 u(r)=A r^{-\alpha}U(\omega\log r),\qquad
 v(r)=B r^{-\beta}V(\omega\log r),\qquad \omega>0,
\end{equation}
where $U,V$ are positive $2\pi$-periodic functions of $x=\omega t$. A least period of $2\pi$ in $x$ corresponds to a least period of $2\pi/\omega$ in $t=\log r$. In the new variable convolution with $H$ in~\eqref{hk} acts by
\begin{equation}\label{Hrho}
 H_\omega h(x)=\int_{\R}H(s)h(x+\omega s)\dd s .
\end{equation}

By~\eqref{eq} and~\eqref{amp}, the profiles satisfy
\begin{equation}\label{branch:profile}
 \begin{aligned}
 -\omega^2 U''+(\alpha-\beta)\omega U'+\alpha\beta U
   &=\alpha\beta H_\omega(V^p)V^{p-1},\\
 -\omega^2 V''+(\beta-\alpha)\omega V'+\alpha\beta V
   &=\alpha\beta H_\omega(U^q)U^{q-1}.
 \end{aligned}
\end{equation}
For the scalar equation, Feng and Yang~\cite[Lemma~3.6]{FY} restrict the problem to even functions. If both profiles in~\eqref{branch:profile} were even about the same point, the odd parts of the equations would give $(\alpha-\beta)U'=(\beta-\alpha)V'=0$. For $p\ne q$ this would force both profiles to be constant. We therefore retain the sine and cosine terms of the first harmonic.

\begin{proposition}\label{prop:branch}
Equation~\eqref{freq} has a unique positive root~$\omega_*$. Near~$(1,1,\omega_*)$ in~$H^2(\R/2\pi\mathbb Z)^2\times\R$, the nonconstant solutions of~\eqref{branch:profile} form a single real analytic branch~$(U_s,V_s,\omega(s))$ up to simultaneous translation. For small~$s>0$, each profile has least period~$2\pi$. The branch extends to~$s=0$ with~$\omega(0)=\omega_*$ and
\begin{equation}\label{branch:expansion}
 \begin{aligned}
 (U_s,V_s)&=(1,1)+s\,\operatorname{Re}\big((z,1)e^{ix}\big)+O(s^2)
 \quad\text{in }H^2,\\
 z&=\frac{\alpha\beta\big(p-1+p \widehat H(\omega_*)\big)}
          {\alpha\beta+\omega_*^2+i(\alpha-\beta)\omega_*}.
 \end{aligned}
\end{equation}
\end{proposition}

\begin{proof}
Normalising the multiplier in~\cite[(3.3)--(3.4)]{FY} at zero gives the following product formula (see also~\cite[(1.4), (2.2)]{ADKRWY} with $\sigma=(N-\mu)/2$).
\begin{equation}\label{prod}
 \widehat H(\xi)=\prod_{j=0}^\infty
 \frac{1+\xi^2/(N-\mu/2+2j)^2}{1+\xi^2/(\mu/2+2j)^2}.
\end{equation}
By the calculation following~\cite[(3.4)]{FY}, $\widehat H'(\xi)<0$ for $\xi>0$. At $\omega=0$ the ratio of the right-hand side of~\eqref{freq} to the left-hand side is $(2p-1)(2q-1)>1$. As $\omega$ increases, the right-hand side decreases and the left-hand side increases to infinity. Thus~\eqref{freq} has a unique positive root, which is simple.

Let $S_\omega(U,V)$ denote the left-hand sides of~\eqref{branch:profile} minus the right-hand sides, with the equation for $V$ first. In this order the two differential operators are adjoint to each other, and the linearisation at $(1,1)$ is symmetric in the real $L^2$ inner product $\langle\cdot,\cdot\rangle$.

We first verify that $S_\omega$ depends analytically on $(U,V,\omega)$ near $(1,1,\omega_*)$ as a map from $(H^2)^2\times\R$ into $(L^2)^2$. Since the power maps are analytic near $1$ in $H^2$, it suffices to consider $H_\omega$. Choose a complex disc about $\omega_*$ on which $\operatorname{Re}(\omega^2)>0$. For $\xi=n\omega$ each factor in~\eqref{prod} has modulus at most one, and the product converges locally uniformly for each $n$. Cauchy's estimates on a smaller disc are uniform in $n$, proving analyticity in operator norm.

On the~$n$-th Fourier mode the linearisation~$L_\omega=DS_\omega(1,1)$ has the Hermitian matrix
\[
 \begin{pmatrix}
 -\alpha\beta\big(q-1+q \widehat H(n\omega)\big)&(\alpha+in\omega)(\beta-in\omega)\\
 (\alpha-in\omega)(\beta+in\omega)&-\alpha\beta\big(p-1+p \widehat H(n\omega)\big)
 \end{pmatrix}.
\]
By~\eqref{freq}, at~$\omega=\omega_*$ only the modes~$n=\pm1$ are singular. Thus
\[
 \ker L_{\omega_*}=\operatorname{span}_{\R}\{\Phi,\Phi'\},\qquad
 \Phi(x)=\operatorname{Re}((z,1)e^{ix}).
\]
Translations act on this kernel by rotations. To fix the phase, we require $w=(U,V)-(1,1)$ to be orthogonal to $\Phi'$ and first solve the projected equation
\[
 S_\omega(U,V)\in\R\Phi',\qquad w\in (H^2)^2\cap(\Phi')^\perp .
\]
At $(w,\omega)=(0,\omega_*)$ the projected linearisation has kernel $\R\Phi$ and range $\{\Phi,\Phi'\}^\perp$. Indeed, the inverse matrices are $O(|n|^{-2})$ for large $|n|$. At $n=1$ the determinant has a simple zero, whereas the second eigenvalue is nonzero. The eigenvalue corresponding to $\Phi$ thus has nonzero derivative at $\omega_*$, so
\begin{equation*}
 \left.\frac{\mathrm d}{\mathrm d\omega}\langle L_\omega\Phi,\Phi\rangle\right|_{\omega=\omega_*}\ne0\,.
\end{equation*}
It follows from Buffoni and Toland~\cite[Theorem~8.3.1]{BT} that all nearby nontrivial solutions of the projected equation lie on a single analytic curve. Since its tangent in the $w$ variable is $\Phi$, we may take $s=\langle w,\Phi\rangle/\|\Phi\|_2^2$ as a local parameter. Then $w=s\Phi+O(s^2)$ in $(H^2)^2$.

We claim that $S_\omega(U,V)=0$ on this curve. For $h=U^q$ or $V^p$, periodicity and the evenness of $H$ give
\[
 \langle H_\omega h,h'\rangle=-\langle H_\omega h',h\rangle
 =-\langle H_\omega h,h'\rangle=0.
\]
The terms in $U'V'$ cancel, and the remaining local terms integrate to zero. Thus $\langle S_\omega(U,V),(U',V')\rangle=0$. On the other hand, since $\Phi''=-\Phi$,
\[
 \langle\Phi',(U',V')\rangle
 =\langle\Phi',w'\rangle=\langle\Phi,w\rangle=s\|\Phi\|_2^2.
\]
For $s\ne0$ this inner product is nonzero, so the only multiple of $\Phi'$ orthogonal to $(U',V')$ is zero. This proves the claim.

Conversely, a translation of any nearby nonconstant solution gives $w\perp\Phi'$ and $s\ge0$. Hence the solution lies on the curve with $s>0$, since $s=0$ corresponds to $(1,1)$. By~\eqref{branch:expansion}, each profile has a nonzero first harmonic and thus least period $2\pi$.
\end{proof}

The inverses of the second-order operators in~\eqref{branch:profile} depend analytically on~$\omega$ as maps from~$H^2$ to~$H^4$ near~$\omega_*$. Hence the branch is analytic in~$H^4$ and the expansion~\eqref{branch:expansion} holds in~$C^3$. For small $s>0$, both profiles are positive and the solutions in~\eqref{branch:ansatz} are comparable to~\eqref{model}. In particular, their potentials are finite away from the origin.

The leading harmonics have nondegenerate extrema. Applying the implicit function theorem to $U_s'/s$ and $V_s'/s$ at $s=0$, we see that each profile has exactly one minimum and one maximum per period for small $s>0$. In particular,
\[
 \frac{\dd}{\dd s}(\min U_s,\min V_s)=-(|z|,1)+O(s),\qquad
 \frac{\dd}{\dd s}(\max U_s,\max V_s)=(|z|,1)+O(s).
\]

To prescribe $U(0)$ and $U'(0)$ in the variable $t=\log r$, write $a=se^{i\theta}$ and set
\begin{equation}\label{localdata}
 \begin{aligned}
 P_a(t)&=(U_s,V_s)(\theta+\omega(s)t),\\
 \Psi(a)&=\big(U_s(\theta),\omega(s)U_s'(\theta)\big).
 \end{aligned}
\end{equation}
Set $P_0=(1,1)$ and $\Psi(0)=(1,0)$. By~\eqref{branch:expansion}, the linear part of $\Psi(a)-(1,0)$ is $(\operatorname{Re}(za),-\omega_*\operatorname{Im}(za))$. The derivatives of the $O(s^2)$ remainder in $s$ and $\theta$ are $O(s)$ and $O(s^2)$, respectively. Thus $\Psi$ is $C^1$ at zero and, since $z\ne0$, has a $C^1$ inverse near $(1,0)$.

The next lemma shows that the initial data of $U$ determine both components near $(1,1)$, even if we do not assume periodicity.

\begin{lemma}\label{smallthm}
For each fixed choice of admissible parameters there exists $\delta>0$ such that every positive solution of~\eqref{eq} satisfying
\[
 \sup_{t\in\R}(|U(t)-1|+|V(t)-1|)<\delta
\]
is either the equilibrium or a translate of a member of the branch in~\eqref{branch:expansion}. Within this neighbourhood the minimum of either component determines the orbit uniquely.
\end{lemma}

\begin{proof}
We first estimate the difference of two solutions for which $U(0)$ and $U'(0)$ agree. Let $\mathcal J$ be the linearisation of~\eqref{eq} at $(1,1)$. By~\eqref{operators}, $\cN_r'(1)w=(r-1)w+rH*w$ for $r=p,q$. Thus for $Z=(h,j)$ bounded in $C^2(\R)$ the equation $\mathcal J Z=(R_1,R_2)$ reads
\[
 \begin{aligned}
 L_+h-\alpha\beta\cN_p'(1)j&=R_1,\\
 L_-j-\alpha\beta\cN_q'(1)h&=R_2.
 \end{aligned}
\]
Eliminating $j$, we obtain
\[
 \big[L_-L_+-(\alpha\beta)^2\cN_p'(1)\cN_q'(1)\big]h
 =L_-R_1+\alpha\beta\cN_p'(1)R_2 .
\]
The operator on the left has Fourier symbol
\[
 d(\xi)=(\alpha^2+\xi^2)(\beta^2+\xi^2)
 - (\alpha\beta)^2(p-1+p\widehat H(\xi))(q-1+q\widehat H(\xi)).
\]
By Proposition~\ref{prop:branch} and its proof, $d$ has precisely two real zeros, $\pm\omega_*$, both simple. Since $H$ decays exponentially, $d$ extends analytically to $|\operatorname{Im}\xi|<\mu/2$, with $d(\xi)=\xi^4+O(|\xi|^2)$ at infinity on each closed substrip. We can therefore choose $0<2\gamma<\min(\alpha,\beta,\mu/2,1)$ so that there are no other zeros in $|\operatorname{Im}\xi|\le2\gamma$. Let $\mathcal M$ be the Fourier multiplier with symbol
\[
 M(\xi)=\frac{(\xi^2-\omega_*^2)(1+\xi^2)}{d(\xi)}\,.
\]
The zeros at $\pm\omega_*$ cancel, so $M$ is analytic in this smaller strip and $M(\xi)-1=O((1+|\xi|)^{-2})$. Shifting the contour in the inverse Fourier transform of $M-1$ to $\operatorname{Im}\xi=\pm2\gamma$, we see that $\mathcal M$ is the identity plus convolution with a kernel bounded by $Ce^{-2\gamma|t|}$.

We apply $\mathcal M(1-\partial_t^2)^{-1}$ to the equation for $h$ to obtain, in the sense of tempered distributions,
\[
 (-\partial_t^2-\omega_*^2)h
  =\mathcal M(1-\partial_t^2)^{-1}\big(L_-R_1+\alpha\beta\cN_p'(1)R_2\big).
\]
For the right-hand side we use the norm $\norm{w}_{\gamma}=\sup_t e^{-\gamma|t|}|w(t)|$. The kernel of $(1-\partial_t^2)^{-1}$ is $e^{-|t|}/2$, so $(1-\partial_t^2)^{-1}L_-$ is a multiple of the identity plus convolution with a kernel of order $O(e^{-|t|})$.

When $h(0)=h'(0)=0$, we integrate the equation for $h$ against the sine kernel from $0$ to $t$. Together with the representation of $j$ using $G^\vee$ in~\eqref{green}, this gives
\[
 \begin{aligned}
 \norm h_{\gamma}&\le \frac{1}{\omega_*\gamma}\norm{h''+\omega_*^2h}_{\gamma}
       \le C_{\gamma}(\norm{R_1}_{\gamma}+\norm{R_2}_{\gamma}),\\
 \norm j_{\gamma}&\le C(\norm h_{\gamma}+\norm{R_2}_{\gamma}).
 \end{aligned}
\]
It follows that
\begin{equation}\label{weightedlin}
 \|Z\|_{\gamma}\le C_{\gamma}\|\mathcal J Z\|_{\gamma}
 \quad\text{whenever } Z_1(0)=Z_1'(0)=0 .
\end{equation}
For the difference $Z$ of two solutions in the stated neighbourhood, Taylor's formula and the exponential moment of $H$ give $\|\mathcal J Z\|_\gamma\le C\delta\|Z\|_\gamma$. If $Z_1(0)=Z_1'(0)=0$, we conclude from~\eqref{weightedlin} that $Z=0$ for small $\delta$.

Subtracting the constant solution in~\eqref{greenpair} and differentiating, we see that $U'$ is uniformly small. We can therefore choose $a=\Psi^{-1}(U(0),U'(0))$ in~\eqref{localdata}. Taking the neighbourhood smaller if necessary, the uniqueness just proved gives $(U,V)=P_a$. The derivative estimates following~\eqref{branch:expansion} show that both minima decrease strictly with $s$.
\end{proof}

\subsection{The asymptotic profile at the origin}\label{sec:phase}

Lemma~\ref{qualitative} gives control only on a left half-line. We use the weight in~\eqref{weightedlin} to estimate the contribution from the rest of the line.

\begin{proof}[Completion of the proof of Theorem~\ref{threshold}]
For $\delta_0$ sufficiently small we shall find a constant or periodic solution $P$ of~\eqref{eq} such that
\begin{equation}\label{phaseas}
 \sum_{j=0}^2|\partial_t^j((U,V)-P)(t)|=O(e^{\gamma t})
 \qquad(t\to-\infty).
\end{equation}
Given a small $\sigma>0$, we choose $\eps>0$ by Lemma~\ref{qualitative}. For $0\le\delta_0<\eps$, a translation then gives
\[
 \|(U,V)-(1,1)\|_{C^2((-\infty,0])}<\sigma .
\]

For each integer $n\ge1$, choose $a_n=\Psi^{-1}(U(-n),U'(-n))$ as in~\eqref{localdata}. Then $|a_n|\le C\sigma$, and the difference $Z_n(t)=(U,V)(t-n)-P_{a_n}(t)$ satisfies $Z_{n,1}(0)=Z_{n,1}'(0)=0$. We claim that
\[
 \|\mathcal J Z_n\|_{\gamma}\le C\sigma\|Z_n\|_{\gamma}+C e^{-\gamma n}.
\]
For $t\le n$ both pairs are close to $(1,1)$. For $t>n$ we replace $(U,V)(t-n)$ by $(1,1)$ only in the nonlinear remainders. The resulting changes in the powers are bounded and supported in $(n,\infty)$, so their weighted norms are $O(e^{-\gamma n})$. The same bound holds after convolution, since
\[
 \|H*h\|_\gamma\le\|h\|_\gamma\int_\R e^{\gamma|s|}H(s)\dd s
 \le C_\gamma\|h\|_\gamma .
\]
The modified difference has weighted norm at most $\|Z_n\|_\gamma+Ce^{-\gamma n}$. Taylor's formula now proves the claim without differentiating the modified functions.

For small $\sigma$ we can now absorb the term $C\sigma\|Z_n\|_\gamma$ in~\eqref{weightedlin} to obtain $\|Z_n\|_\gamma\le Ce^{-\gamma n}$. The convolution estimate gives the same bound on $[-2,2]$ for the difference of the Hartree potentials. Interior estimates then yield
\[
 \|Z_n\|_{\gamma}+\|Z_n\|_{C^2([-1,1])}\le C e^{-\gamma n}.
\]

To determine the phase, note that $P_a(\ell+\cdot)=P_{\Phi_\ell a}$ with $\Phi_\ell a=e^{i\ell\omega(|a|)}a$. These maps form a group since they preserve $|a|$. Moreover, $\operatorname{Lip}(\Phi_\ell)\le1+C|\ell|$ since $\omega'$ is bounded.

At $t=-n-1$, applying $\Psi^{-1}$ to the values and derivatives of the first components gives $|a_{n+1}-\Phi_{-1}a_n|\le Ce^{-\gamma n}$. Translating both approximations to time zero, we find that $w_n=\Phi_n a_n$ satisfies
\[
 |w_{n+1}-w_n|\le C(1+n)e^{-\gamma n}.
\]
Thus $w_n\to w$ for some $w$. To avoid the factor $1+n$ in the error estimate, we compare the phases at time $-n$ before summing. For $j\ge n$,
\begin{align*}
 |\Phi_{-n}w_{j+1}-\Phi_{-n}w_j|
 &=|\Phi_{j+1-n}a_{j+1}-\Phi_{j+1-n}(\Phi_{-1}a_j)|\\
 &\le C(1+j-n)e^{-\gamma j}\,.
\end{align*}
Since~$\Phi_{-n}w_n=a_n$, it follows that
\begin{equation*}
 |a_n-\Phi_{-n}w|\le C\sum_{j=n}^{\infty}(1+j-n)e^{-\gamma j}\le C'e^{-\gamma n}\,.
\end{equation*}
By~\eqref{branch:expansion} and the regularity of the branch, $a\mapsto P_a$ is Lipschitz into $C^2([-1,1])$. Since $P_w(t-n)=P_{\Phi_{-n}w}(t)$, the estimates for $Z_n$ and $a_n$ give
\[
 \|(U,V)-P_w\|_{C^2([-n-1,-n+1])}\le Ce^{-\gamma n}.
\]
Undoing the initial translation gives~\eqref{phaseas}.

Write $P(t)=(U_s,V_s)(\theta+\omega(s)t)$ as in~\eqref{localdata}. By~\eqref{tailformula}, \eqref{phaseas} and~\eqref{branch:expansion},
\begin{equation}\label{tailbranch}
 \frac{D_u}{A}=\max U_s=1+|z|s+O(s^2),\qquad
 \frac{D_v}{B}=\max V_s=1+s+O(s^2).
\end{equation}
Since $z\ne0$, we have $s=0$ precisely when $\delta_0=0$. For small $s>0$ the two maxima increase strictly with $s$, so either $D_u$ or $D_v$ determines the orbit. Substitution of $t=\log r$ in~\eqref{phaseas} gives the expansions in~\textup{(ii)} and~\textup{(iii)}.

Finally, any other periodic pair satisfying the expansion in~\textup{(iii)} is close to $(1,1)$ for all sufficiently negative $t$, hence on $\R$ by periodicity. By Lemma~\ref{smallthm} and~\eqref{tailbranch} it is a translate of $P$. The difference of these two translates is periodic and tends to zero as $t\to-\infty$, so it vanishes identically.
\end{proof}

We can now read off the optimal linear estimate from~\eqref{tailbranch}.

\begin{corollary}\label{th:stability}
Under the assumptions of Theorem~\ref{main}, there exist $\eta,C>0$, depending only on $N,\mu,p,q$, such that for $0\le\delta_0\le\eta$,
\begin{equation}\label{linear}
 \max\{A,B\}\delta_0
 \le\limsup_{r\to0^+}\bigl(
 \|u_r-u_0\|_{C^2}+\|v_r-v_0\|_{C^2}\bigr)
 \le C\delta_0 .
\end{equation}
Both norms are taken on the annulus $1/2\le |x|\le2$. The linear order in $\delta_0$ is optimal.
\end{corollary}
\begin{proof}
Evaluating on the unit sphere and using~\eqref{tailformula} gives the lower bound. For the upper bound, take $\eta$ small enough to apply~\eqref{phaseas}. By~\eqref{tailbranch},
\[
 \delta_0=\min\{|z|,1\}s+O(s^2).
\]
The expansion~\eqref{branch:expansion} in $C^2$ and the boundedness of $\omega(s)$ give $\|P-(1,1)\|_{C^2(\R)}\le Cs$. On the annulus, $u_r(x)=u_0(x)U(\log r+\log|x|)$ and similarly for $v_r$. Thus~\eqref{phaseas} bounds the upper limit in~\eqref{linear} by $Cs\le C'\delta_0$. The solutions on the branch with $s\to0^+$ have $\delta_0>0$ tending to zero, so the lower bound rules out a uniform $o(\delta_0)$ estimate.
\end{proof}

\subsection{Solutions of prescribed least period}\label{exist}

Proposition~\ref{prop:branch} only gives periods near $T_*$. To prescribe an arbitrary least period $T>T_*$, we maximise the interaction between the two sources in~\eqref{greenpair} and rule out both constant maximisers and repetitions of shorter orbits.

\begin{proof}[Proof of Theorem~\ref{allT}\,\textup{(ii)}]
\emph{Step 1. The variational problem.}
Fix $T>T_*$ and set $\omega=2\pi/T$. As in~\eqref{branch:ansatz}, we work on the circle of length $2\pi$ with $x=\omega t$ and denote the mean by $\av{\cdot}$. In this variable the convolutions with $H$ and $G$ in~\eqref{greenpair} are given by $H_\omega$ in~\eqref{Hrho} and
\[
 K_\omega w(x)=\int_\R G(s)w(x-\omega s)\dd s .
\]
The multiplier on $e^{inx}$ is $\widehat G(n\omega)$, where
\[
 \widehat G(\xi)=\int_\R G(s)e^{-i\xi s}\dd s
 =\frac{\alpha\beta}{(\alpha-i\xi)(\beta+i\xi)} .
\]
Replacing $G$ by $G^\vee$ gives the adjoint $K_\omega^*$. Both operators map finite measures to continuous functions since the periodised kernels are continuous and strictly positive.

We choose a norm whose derivative gives the Hartree source up to a constant. For $r=p,q$ and real continuous $w$, set
\[
 N_{r,\omega}(w)=\av{|w|^r H_\omega |w|^r}^{1/(2r)}.
\]
To prove the triangle inequality, we take the $L^r$ norm in $(x,s)\in[0,2\pi]\times\R$ with respect to $H(s)\dd s\,\dd x/(2\pi)$. By~\eqref{prod}, the form $(\phi,\psi)\mapsto\av{\phi H_\omega \psi}$ is positive definite. Hence~\eqref{Hrho} and Cauchy--Schwarz yield
\[
 \|\phi(x)\psi(x+\omega s)\|_{L^r}
 =\av{|\phi|^r H_\omega |\psi|^r}^{1/r}\le N_{r,\omega}(\phi)N_{r,\omega}(\psi).
\]
Expanding $(\phi+\psi)(x)(\phi+\psi)(x+\omega s)$ and applying Minkowski's inequality, we obtain $N_{r,\omega}(\phi+\psi)^2\le (N_{r,\omega}(\phi)+N_{r,\omega}(\psi))^2$. Hence $N_{r,\omega}$ is a norm.

Let $\mathcal B_{r,\omega}$ consist of all finite nonnegative measures $\ell$ such that $\ell(w)\le N_{r,\omega}(w)$ for every $w\ge0$. At each $w>0$ equality holds for exactly one such measure. Its density with respect to $\dd x/(2\pi)$ is
\begin{equation}\label{per:support}
 \frac{H_\omega(w^r)w^{r-1}}{N_{r,\omega}(w)^{2r-1}} .
\end{equation}
Indeed, the density in~\eqref{per:support} represents $DN_{r,\omega}(w)$. The triangle inequality gives $DN_{r,\omega}(w)[\varphi]\le N_{r,\omega}(\varphi)$, with equality for $\varphi=w$ by homogeneity. Conversely, if $\ell(w)=N_{r,\omega}(w)$, then for $s>0$ small,
\[
 \pm s\ell(\varphi)\le N_{r,\omega}(w\pm s\varphi)-N_{r,\omega}(w).
\]
Dividing by $s$ and letting $s\to0^+$ gives $\ell(\varphi)=DN_{r,\omega}(w)[\varphi]$. We call $\ell$ the supporting measure at $w$.

Pairing one source with the potential generated by the other, we consider
\[
 M_\omega=\max_{\xi\in\mathcal B_{q,\omega},\ \zeta\in\mathcal B_{p,\omega}}
             \xi(K_\omega\zeta).
\]
Testing with $w=1$ bounds the mass of each admissible measure by one. The two sets are weak-star closed and hence weak-star compact. Approximating the continuous kernel uniformly by finite sums of products $a(x)b(y)$, we see that the maximum is attained. By Jensen's inequality and~\eqref{prod}, the uniform probability measures are admissible and give $M_\omega\ge1$.

For a maximiser $(\xi,\zeta)$, let $w_1=K_\omega\zeta$ and $w_2=K_\omega^*\xi$. Both functions are positive. Maximising in each variable separately gives
\[
 \xi(w_1)=N_{q,\omega}(w_1)=M_\omega,\qquad \zeta(w_2)=N_{p,\omega}(w_2)=M_\omega.
\]
Thus $\xi$ and $\zeta$ are the supporting measures at $w_1$ and $w_2$. Substituting their densities from~\eqref{per:support} yields
\begin{align*}
 w_1&=M_\omega^{1-2p}K_\omega\big(H_\omega(w_2^p)w_2^{p-1}\big),\\
 w_2&=M_\omega^{1-2q}K_\omega^*\big(H_\omega(w_1^q)w_1^{q-1}\big).
\end{align*}
The pair $(U,V)=(aw_1,bw_2)$ solves~\eqref{branch:profile} provided $a=(M_\omega b)^{2p-1}$ and $b=(M_\omega a)^{2q-1}$. Taking logarithms determines $a,b>0$ uniquely. The Green representations then show that $(U,V)$ is a classical solution.

\emph{Step 2. Nonconstancy.}
We show that $M_\omega>1$ by perturbing the constant densities in the first Fourier mode. Let $\xi_s,\zeta_s$ be the supporting measures at $1+s\phi$ and $1+s\psi$, respectively, where $\phi,\psi$ are real first harmonics. Write $P=p-1+p\widehat H(\omega)$ and $Q=q-1+q\widehat H(\omega)$. Differentiating~\eqref{per:support} at $s=0$ gives $Q\phi$ and $P\psi$ for the first variations of the two densities. For the first measure,
\[
 \xi_s(1+s\phi)=N_{q,\omega}(1+s\phi)=1+\tfrac12s^2 Q\av{\phi^2}+o(s^2),
\]
so~$\xi_s(1)=1-\tfrac12s^2 Q\av{\phi^2}+o(s^2)$. Expanding the second measure in the same way, we find that the coefficient of $s^2$ in $\xi_s(K_\omega\zeta_s)$ is
\[
 PQ\av{\phi K_\omega \psi}-\tfrac12 Q\av{\phi^2}-\tfrac12 P\av{\psi^2}.
\]
For fixed $\psi\ne0$ the quadratic expression is largest at $\phi=P K_\omega \psi$, where it equals
\[
 \frac{P}{2}\av{\psi^2}\big(PQ|\widehat G(\omega)|^2-1\big).
\]
By the formula for $\widehat G$ and~\eqref{freq}, this is positive for $\omega<\omega_*$. Hence $M_\omega>1$ and the maximising pair is nonconstant.

\emph{Step 3. The least period.}
Suppose the maximising profiles have period $T/k$ for some integer $k\ge2$. We shall prove that $M_\omega\le1$, contrary to Step~2. By~\eqref{per:support}, $\xi$ and $\zeta$ have densities $\xi_0(kx)$ and $\zeta_0(kx)$. Parseval's identity and~\eqref{prod} give
\[
 N_{r,\omega}(w)^{2r}
 =\sum_{n\in\mathbb Z}\widehat H(n\omega)
      \big|\widehat{|w|^r}(n)\big|^2
  \ge N_{r,k\omega}(w)^{2r}.
\]

Testing $\xi$ against $w(k\,\cdot)$, we obtain for every continuous $w\ge0$
\[
 \av{\xi_0w}=\xi(w(k\,\cdot))\le N_{q,\omega}(w(k\,\cdot))=N_{q,k\omega}(w)\le N_{q,\omega}(w).
\]
The analogous estimate for $\zeta_0$ with $p$ in place of $q$ proves admissibility at both frequencies.

Since $K_\omega[\zeta_0(k\,\cdot)](x)=(K_{k\omega}\zeta_0)(kx)$, we have $\av{\xi_0 K_{k\omega}\zeta_0}=M_\omega$. We next express $K_{k\omega}\zeta_0$ as an average of translates of $K_\omega\zeta_0$. Indeed, $\widehat G(nk\omega)/\widehat G(n\omega)$ is the product of two factors of the form
\[
  \frac{1+z}{1+kz}=\frac1k+\left(1-\frac1k\right)\frac1{1+kz},
\]
with $z=-i\omega n/\alpha$ and $z=i\omega n/\beta$, respectively. Each factor is the Fourier transform of a convex combination of a point mass and a periodised one-sided exponential. The resulting probability measure gives positive mass to every open arc.

It follows that $M_\omega$ is the average of $\av{\xi_0(\cdot)(K_\omega\zeta_0)(\cdot-s)}$ with respect to this measure. Each value is at most $M_\omega$ by translation invariance. Since the integrand is continuous and the measure has full support, equality holds for every $s$. Averaging now with respect to $\dd s/(2\pi)$, we obtain
\[
 M_\omega=\int_0^{2\pi}\av{\xi_0(\cdot)(K_\omega\zeta_0)(\cdot-s)}
       \frac{\dd s}{2\pi}=\av{\xi_0}\av{\zeta_0}\le1,
\]
as claimed. This contradiction proves that the pair has least period $T$. By~\eqref{greenpair} any period of either component is a period of the pair.
\end{proof}

\subsection{Estimates for logarithmic derivatives}

To exclude nonconstant solutions of period $T\le T_*$, we follow Feng and Yang~\cite[Section 4]{FY} and estimate the logarithmic derivatives of the two components. Repeated differentiation of~\eqref{eq} shows that the profiles are smooth. In this and the next subsection we write $Dw=w'/w$ and retain $\omega=2\pi/T$. All norms and integrals of periodic functions are taken over one period unless otherwise indicated.

The Green kernels in~\eqref{green} correspond to the two adjoint operators $L_\pm$ in~\eqref{operators}. Since
\[
 \frac{L_+}{\alpha\beta}=(1-\partial_t/\alpha)(1+\partial_t/\beta),
\]
we first consider a single first-order equation. The strict inequality obtained after two such estimates will be needed at $T=T_*$.

\begin{lemma}\label{firstorder}
For smooth positive periodic $F$, suppose $h+\epsilon h'/\lambda=F$ on the circle, where $\epsilon=\pm1$ and $\lambda>0$. Then the periodic solution is positive and satisfies
\[
 \norm{Dh}_2\le (1+\omega^2/\lambda^2)^{-1/2}\norm{DF}_2 .
\]
For nonconstant input, the estimate obtained by composing two such inverses is strict.
\end{lemma}
\begin{proof}
Since $h(t)=\int_0^\infty \lambda e^{-\lambda s}F(t-\epsilon s)\dd s$, we have $h>0$. Let $W=F/h=1+\epsilon Dh/\lambda$. Then $DF=Dh+DW$, and the cross term integrates to zero by periodicity, since $(Dh)(DW)=\epsilon\lambda(W'-DW)$. Consequently,
\[
 \|DF\|_2^2=\|Dh\|_2^2+\|DW\|_2^2 .
\]
Since $W$ has mean one, the function $\varphi(\theta)=\int_0^\theta W(s/\omega)\dd s$ satisfies $\varphi'>0$ and $\varphi(\theta+2\pi)=\varphi(\theta)+2\pi$. Applying Schwartz's inequality~\cite{Sch} in the form~\cite[(3.3)]{BO}, integrating by parts and changing variables back to $t=\theta/\omega$, we obtain
\[
 \|DW\|_2^2\ge\omega^2\|W-1\|_2^2
 =\frac{\omega^2}{\lambda^2}\|Dh\|_2^2 .
\]
These two estimates prove the bound for $Dh$. Equality requires the circle map $e^{i\theta}\mapsto e^{i\varphi(\theta)}$ to be M\"obius, so $1/W(t)=|e^{i\omega t}-z|^2/(1-|z|^2)$ for some $|z|<1$.

Suppose equality holds in both steps, with $h+\epsilon h'/\lambda=w$ and $w+\epsilon' w'/\lambda'=F$. Then $P=h/w$ and $Q=w/F$ are trigonometric polynomials of degree at most one. Since $Dw=Dh-DP$,
\[
 \lambda' P=Q\big[\lambda' P+\epsilon'\epsilon\lambda(1-P)-\epsilon' P'\big].
\]
If $P$ and $Q$ are both nonconstant, the coefficient of $e^{2i\omega t}$ on the right is $\widehat P(1)\widehat Q(1)(\lambda'-\epsilon'\epsilon\lambda-i\epsilon'\omega)\ne0$, whereas the left-hand side has degree at most one. Hence either $P$ or $Q$ is constant. The corresponding logarithmic derivative $Dh$ or $Dw$ is constant and thus zero by periodicity. In either case $F$ is constant.
\end{proof}

Applying Lemma~\ref{firstorder} to the two factors of $L_+/(\alpha\beta)$, we obtain for nonconstant $F>0$
\begin{equation}\label{driftbound}
 \norm{D(G*F)}_2
 <\frac{\alpha\beta}{\sqrt{(\alpha^2+\omega^2)(\beta^2+\omega^2)}}\norm{DF}_2 .
\end{equation}
The adjoint factorisation gives the same estimate for $G^\vee$. For $R_\lambda=(1-\partial_t^2/\lambda^2)^{-1}$ the factor is at most $(1+\omega^2/\lambda^2)^{-1}$. We shall use the representation
\[
 (R_\lambda F)(t)=\frac{\lambda}{2}\int_\R e^{-\lambda|s|}F(t+s)\dd s\,.
\]

For $0<\lambda<\Lambda$, the quotient $(1+\xi^2/\Lambda^2)/(1+\xi^2/\lambda^2)$ in~\eqref{prod} is the Fourier multiplier of the weighted average
\[
 Q_{\lambda,\Lambda}F=\frac{\lambda^2}{\Lambda^2}F+
       \left(1-\frac{\lambda^2}{\Lambda^2}\right)R_\lambda F\,.
\]
The following estimate for this average is adapted from~\cite[Lemmas 4.3--4.4]{FY}. Allowing $\xi$ to be smaller than $\omega$ will enable us to use the same value $\xi=\omega_*$ for all $T\le T_*$.

\Needspace{10\baselineskip}
\begin{lemma}\label{quotient}
Let $F$ be a smooth positive $T$-periodic function. Suppose that $F\le(1+M)R_\lambda F$ for some $M\ge0$. If $0<\xi\le 2\pi/T$ and
\begin{equation}\label{criterion}
 M+\frac{\xi^4}{\lambda^2}
 \left(\frac{1}{\lambda^2+\Lambda^2}+\frac{M}{2\Lambda^2}\right)
 \le\frac{\Lambda^2}{\xi^2}\,,
\end{equation}
then
\begin{equation}\label{quotientbound}
 \norm{D(Q_{\lambda,\Lambda}F)}_2\le
 \frac{1+\xi^2/\Lambda^2}{1+\xi^2/\lambda^2}\norm{DF}_2 .
\end{equation}
\end{lemma}
\begin{proof}
Set $s=\lambda t$ and continue to write $F$ for $F(s/\lambda)$. The period is now $\lambda T$, and all derivatives are taken with respect to $s$. Let $w=R_1F$ and $y=w'/w$. The first-order inverses give $w\pm w'>0$, whence $B=1-y^2>0$. Since $w-w''=F$,
\[
 S=\frac{F}{w}=B-y'\le1+M\,.
\]
Write $\theta_0=\lambda^2/\Lambda^2$ for the weight of $F$ in the average. Then $Q_{\lambda,\Lambda}F=w(1-\theta_0+\theta_0 S)$, so
\[
 DF=y+DS,\qquad D(Q_{\lambda,\Lambda}F)=y+\theta\,DS,
\]
where $\theta=\theta_0 S/(1-\theta_0+\theta_0 S)$. To compare the squares of these expressions, let $m$ be the factor on the right of~\eqref{quotientbound}. Since $x=\xi^2/\Lambda^2$ satisfies $xM<1$ by~\eqref{criterion}, we have
\[
 m-\theta=\frac{(1-\theta_0)[1+x(1-S)]}{(1+\xi^2/\lambda^2)(1-\theta_0+\theta_0 S)}>0.
\]
Completing the square, we find
\begin{align*}
 &m^2(y+DS)^2-(y+\theta\,DS)^2\\
 &\quad=\frac{m+\theta}{m-\theta}\big((m-\theta)\,DS-(1-m)y\big)^2\\
 &\qquad\quad+2m(1-\theta_0)
 \left(\frac{1-\theta}{1-\theta_0}y\,DS
                -\frac{\xi^2}{\lambda^2}\frac{y^2}{1+x(y^2+y')}\right).
\end{align*}
It remains to show that the integral of the expression in parentheses is nonnegative. We first integrate the term in $y\,DS$ by parts, using $S=B-y'$. The resulting square in $y'$ will control the error in replacing $1+x(y^2+y')$ by $1+xy^2$ in the denominator of the second term.

Choose a primitive $\Phi$ of $r\mapsto 1/[r(1-\theta_0+\theta_0 r)]$. Since $B$ depends only on $y$, periodicity gives $\int y'\Phi(B)=0$. Integrating by parts and using $S=B-y'$, we obtain
\begin{align*}
 I&:=\int\frac{1-\theta}{1-\theta_0}y\,DS
 =\int y'\big(\Phi(B)-\Phi(S)\big)\\
 &=\int y'^2\int_0^1\Phi'(B-ry')\dd r\dd s .
\end{align*}
To estimate the inner integral, put
\[
 \zeta(y)=\frac12\left(1+\frac{\theta_0 B}{1-\theta_0 y^2}\right)
 \le\frac{1+\theta_0}{2}.
\]
Dividing the two factors in the denominator of $\Phi'(B-ry')$ by their values at $r=0$ and applying the arithmetic--geometric mean inequality, we find
\[
 B(1-\theta_0 y^2)\int_0^1\Phi'(B-ry')\dd r
 \ge\int_0^1\frac{\dd r}{(1-\zeta r y'/B)^2}
 =\frac1{1-\zeta y'/B}.
\]
Since $y'<B$, the denominator is positive. It is precisely $\dd\tau/\dd s$ for the change of variable
\[
 \tau=s-\int_0^{y(s)}\frac{\zeta(r)}{1-r^2}\dd r.
\]
The new circle still has length $\lambda T$. Moreover, the integrals of $y$ and $y^2$ are unchanged, since the correction terms are total derivatives. As $y$ has mean zero and $2\pi/T\ge\xi$, Poincar\'e's inequality gives
\[
 \int\frac{y'^2}{1-\zeta y'/B}\dd s
 =\int |y_\tau|^2\dd\tau
 \ge\frac{\xi^2}{\lambda^2}\int y^2\dd s .
\]
To estimate the contribution of $1/[B(1-\theta_0 y^2)]-1$ to $I$, we use $B\le1$, $S\le1+M$ and the upper bound on $\zeta$ to obtain
\[
 \frac{1/[B(1-\theta_0 y^2)]-1}{1-\zeta y'/B}
 =\frac{y^2(1+\theta_0-\theta_0 y^2)}
 {(1-\theta_0 y^2)((1-\zeta)B+\zeta S)}
 \ge\frac{(1+\theta_0)y^2}{1+(1+\theta_0)M/2}.
\]
It follows that
\[
 I\ge\frac{\xi^2}{\lambda^2}\int y^2+
 \frac{1+\theta_0}{1+(1+\theta_0)M/2}\int y^2 y'^2 .
\]
We now return to the second term in the completed square. Expanding the reciprocal of $1+xy^2+xy'$ to first order in $xy'$, we find that the linear term integrates to zero by periodicity. The bound $1+x(y^2+y')=1+x(1-S)\ge1-xM$ then yields
\begin{align*}
 \int\frac{y^2}{1+x(y^2+y')}
 &=\int\frac{y^2}{1+xy^2}
 +x^2\int\frac{y^2y'^2}{(1+xy^2)^2[1+x(y^2+y')]}\\
 &\le \int y^2+\frac{x^2}{1-xM}\int y^2 y'^2 .
\end{align*}
In terms of $x$ and $\theta_0$, condition~\eqref{criterion} reads
\[
 \frac{\xi^2}{\lambda^2}\frac{x^2}{1-xM}
 \le\frac{1+\theta_0}{1+(1+\theta_0)M/2}\,.
\]
Multiplying the preceding integral estimate by $\xi^2/\lambda^2$ and comparing with the lower bound for $I$ proves~\eqref{quotientbound}.
\end{proof}

\subsection{Exclusion of short periods}
Let $(U,V)$ be a positive $T$-periodic solution of~\eqref{eq} with $\omega=2\pi/T\ge\omega_*$. In view of~\eqref{freq} and~\eqref{driftbound}, the estimate we need for the Hartree terms is
\begin{equation}\label{Hartbound}
 \norm{D(H*F)}_2\le\widehat H(\omega_*)\norm{DF}_2,\qquad F=U^q,\ V^p\,.
\end{equation}
Indeed, $D\cN_p(V)=(p-1)DV+D(H*V^p)$, with a similar identity for $\cN_q(U)$. Thus~\eqref{Hartbound} gives the two factors on the right of~\eqref{freq}. The strict inequality needed at $T=T_*$ will come from~\eqref{driftbound}.

To prove~\eqref{Hartbound}, we factor the convolution using~\eqref{prod}. The two sequences of rates start at $\mu/2$ and $N-\mu/2$ and differ by $N-\mu$. Following~\cite[(2.3)]{ADKRWY}, we separate the first $j=\lfloor(N-\mu)/2\rfloor$ resolvents. The next rate $\lambda_0=\mu/2+2j$ satisfies $0\le N-\mu/2-\lambda_0<2$, and
\begin{equation}\label{factor}
 H*=\prod_{i=0}^{j-1} R_{\mu/2+2i}\,
       \prod_{i=0}^\infty Q_{\lambda_0+2i,N-\mu/2+2i}\,.
\end{equation}
If $\lambda_0=N-\mu/2$, the second product is the identity. Otherwise we apply Lemma~\ref{quotient} with $\xi=\omega_*$. We need a common $M$ such that
\[
 F\le (1+M)R_\lambda F\qquad\text{for all }\lambda\ge\lambda_0,\quad F=U^q,\ V^p.
\]
All factors in~\eqref{factor} commute and preserve positivity, so these inequalities continue to hold after each application. For fixed $M$ the left-hand side of~\eqref{criterion} decreases with $i$ and the right-hand side increases. It therefore suffices to check the first pair $(\lambda_0,N-\mu/2)$.

Multiplying by $x=4\omega_*^2/(2N-\mu)^2$ and using $1/(\lambda^2+\Lambda^2)\le1/\Lambda^2$, we see that it is enough to prove
\begin{equation}\label{firstpair}
 xM+x^2\frac{\omega_*^2}{\lambda_0^2}\left(1+\frac M2\right)\le1\,.
\end{equation}
We first bound $x$ in terms of the exponents and then estimate $M$ by comparing $F$ with its exponential average $R_\lambda F$.

Set $\vartheta=2\sqrt{pq}/(p+q)=2\sqrt{\alpha\beta}/(\alpha+\beta)$. For $0<N-\mu<2$ we choose $a(r)=17/20-r/4$ so that, when $N=3$ and $p=q$, the resulting bound in~\eqref{firstpair} tends to one as $\mu\to1^+$.

\begin{lemma}\label{frequpper}
The positive root of~\eqref{freq} satisfies
\begin{equation*}
 \left(\frac{2\omega_*}{2N-\mu}\right)^2
 \le\begin{cases}
 \vartheta/4,&N-\mu\ge2\,,\\[3pt]
 \displaystyle \vartheta\,\frac{\mu}{2N-\mu}\,a\!\left(\frac{\mu}{2N-\mu}\right),&0<N-\mu<2\,.
 \end{cases}
\end{equation*}
\end{lemma}
\begin{proof}
With $\ell=(\alpha+\beta)/(2N-\mu)$, equation~\eqref{freq} reads
\begin{equation*}
 x^2+2\ell^2(2-\vartheta^2)x=\vartheta^2\ell^2\bigl(1+\widehat H(\omega_*)\bigr)\bigl(1+\widehat H(\omega_*)-2\ell\bigr)\,.
\end{equation*}
We seek an upper bound for $1+\widehat H((N-\mu/2)\sqrt y)$ of the form $P(y)=2-ey/(r^2+y)$ for $y\ge0$. When $N-\mu\ge2$, the first resolvent in~\eqref{factor} has rate $\mu/2\le(\alpha+\beta)/2$, so we may take $e=1$ and $r=\ell$.

For $0<N-\mu<2$ we take $e=(N-\mu)/2$ and $r=\mu/(2N-\mu)$. Indeed, $s\mapsto\log(1+\xi^2/s^2)$ is convex on $s>0$. Interpolating between $\mu/2+2i$ and $\mu/2+2i+2$ in~\eqref{prod} and summing the resulting telescoping series, we obtain
\[
 \widehat H(\xi)\le(1+4\xi^2/\mu^2)^{-e}
 \le 1-e\frac{4\xi^2}{\mu^2+4\xi^2}
\]
where the last inequality follows from concavity of the power~$e$.

Take $S=1/4$ if $N-\mu\ge2$ and $S=ra(r)$ otherwise. To prove $x\le\vartheta S$, we compare the two sides of the frequency equation at $x=\vartheta S$. The left-hand side increases with $x$, while the right-hand side decreases. Replacing $1+\widehat H((N-\mu/2)\sqrt y)$ by $P(y)$ bounds the right-hand side from above, since $1+\widehat H((N-\mu/2)\sqrt y)\ge1>\ell$. After division by $\vartheta^2$ it therefore suffices to prove
\[
 S^2+2\ell^2 S(2/\vartheta-\vartheta)-\ell^2P(\vartheta S)\big(P(\vartheta S)-2\ell\big)\ge0 .
\]
The left-hand side is smallest at $\vartheta=1$. In fact, $-\vartheta\,\frac{\dd}{\dd \vartheta}P(\vartheta S)=er^2\vartheta S/(r^2+\vartheta S)^2\le e/4$ and $2+\vartheta^2\ge3\vartheta$, so its derivative with respect to $\vartheta$ is bounded above by
\[
 -\frac{2\ell^2}{\vartheta}\left(3S-\frac{e(2-\ell)}4\right)<0 .
\]
For $N-\mu\ge2$ the sign follows from $3S=3/4$ and $e=1$. Otherwise $r\ge\ell\ge1/5$ and $ra(r)$ is increasing on $[1/5,1]$, so $3S\ge12/25>9/20\ge e(2-\ell)/4$.

At $\vartheta=1$ the left-hand side factors as
\[
 (S+\ell P(S))\big(S-\ell(P(S)-2\ell)\big).
\]
If $N-\mu\ge2$, then $S\ge\ell(1-\ell)$ and $P(S)\le P(\ell(1-\ell))=1+\ell$. Thus the second factor is nonnegative.

In the remaining case $0<N-\mu<2$, we have $S=ra(r)$ with $r=\mu/(2N-\mu)$. Using $2\ell-1=r-2(1+r)/N$ and $\ell e=(N-2)(1-r)/4$, we reduce the claim to
\[
 r a(r)+\frac12\left(r-\frac{2(1+r)}N\right)^2
       +\frac{N-2}{4}(1-r)\frac{a(r)}{r+a(r)}\ge\frac12\,.
\]
As $r+a(r)\ge1$ for $r\ge1/5$, it follows that $a(r)/(r+a(r))=1-r/(r+a(r))\ge1-r$. For $N=3$ the left-hand side is therefore at least
\[
 ra(r)+\frac{(2-r)^2}{18}+\frac{(1-r)^2}{4}
 =\frac12+\frac{(r-1/5)(2r+5)}{36}\,.
\]
The middle term equals $(1-r)^2/8$ when $N=4$. For $N\ge5$ the last term alone is at least $3(1-r)^2/4$. Thus for all $N\ge4$ the left-hand side is bounded below by
\[
 ra(r)+\frac58(1-r)^2=\frac12+\frac{(4r-2)^2+1-r^2}{40}>\frac12\,.\qedhere
\]
\end{proof}

We now choose $M$ in~\eqref{firstpair} for both $F=U^q$ and $F=V^p$, uniformly in $\lambda\ge\lambda_0$. Write $\delta=(q-p)/(q+p)=(\beta-\alpha)/(\alpha+\beta)$, so $\vartheta^2=1-\delta^2$. Interchanging the components changes the sign of $\delta$ and leaves $\vartheta$ unchanged.

\noindent\emph{Case 1. $N-\mu\ge2$.}
Since $\lambda_0\ge2$ and $N-\mu/2<\lambda_0+2$, we have $(N-\mu/2)/\lambda_0\le2$. For $F=U^q$ and $s\ge0$, integration of~\eqref{log} gives
\begin{equation*}
 F(t+s)\ge F(t)e^{-q\beta s},\qquad
 F(t-s)\ge F(t)e^{-q\alpha s}\,.
\end{equation*}
The corresponding rates for $F=V^p$ are $p\alpha$ and $p\beta$. In either case one rate equals $\alpha q=\beta p=N-\mu/2$ and the other is at most $(N-\mu/2)(1+|\delta|)/(1-|\delta|)$. Integration against $\lambda e^{-\lambda s}/2$ yields
\[
 \frac{F}{R_\lambda F}\le
 \frac{2}{1/3+(1-|\delta|)/(3+|\delta|)}
 =1+\frac{6+4|\delta|}{3-|\delta|}.
\]
We may therefore take $M=2+3|\delta|$. By Young's inequality and $\vartheta^2+\delta^2=1$,
\[
 \vartheta M=(2+3|\delta|)\vartheta\le 1+2\vartheta^2+\tfrac94\delta^2
 =3+\tfrac14\delta^2\le\tfrac{13}4 .
\]
Lemma~\ref{frequpper} gives $x\le \vartheta/4$ and $\omega_*^2/\lambda_0^2\le4x\le \vartheta$. This proves~\eqref{firstpair}, since
\[
 xM+x^2\frac{\omega_*^2}{\lambda_0^2}\left(1+\frac M2\right)\le\frac{13}{16}+\frac1{16}\left(1+\frac{13}8\right)=\frac{125}{128}<1.
\]

\noindent\emph{Case 2. $0<N-\mu<2$.}
Here $\lambda_0=\mu/2$. To see why a sharper estimate is needed, take $N=3$ and $\alpha=\beta$. Integrating the two exponential bounds gives $M=(2N-\mu)/\mu$. With this choice, the upper bound from Lemma~\ref{frequpper} for the term $xM(1+2x\omega_*^2/\mu^2)$ alone tends to $132/125>1$ as $\mu\to1^+$.

To improve the estimate for $F=U^q$, we use the equation $L_+U=W$, where $W=\alpha\beta\,\cN_p(V)$. By~\eqref{log}, the logarithmic derivative of $H*V^p$ lies between $-p\alpha$ and $p\beta$. Hence
\[
 -(2p-1)\alpha\le DW\le (2p-1)\beta .
\]
Factoring $L_+$ as in the proof of~\eqref{driftbound} and using the lower bound on $DW$, we obtain
\[
 U(\beta+DU)=\int_0^\infty e^{-\alpha s}W(t+s)\dd s
 \ge W(t)\int_0^\infty e^{-2p\alpha s}\dd s=\frac{W(t)}{2p\alpha}.
\]
Integration over the other half-line and the upper bound on $DW$ give $U(\alpha-DU)\ge W(t)/(2p\beta)$. Thus
\[
 \frac{W}{U}\le 2p\min\{\alpha(\beta+DU),\beta(\alpha-DU)\}
 \le 2p(\alpha-DU)(\beta+DU).
\]
By~\eqref{eq},
\begin{equation}\label{curv}
 -(DU)'=W/U-(\alpha-DU)(\beta+DU)\le (2p-1)(\alpha-DU)(\beta+DU).
\end{equation}
To average this inequality, we use $F''/F=q(DU)'+(DF)^2$ and $p\beta=q\alpha$. Multiplication of~\eqref{curv} by $pqF/(2p-1)$ then gives
\begin{equation}\label{curv2}
 \frac{p}{2p-1}F''\ge b\frac{(F')^2}{F}
     +(q-p)\alpha F'-(q\alpha)^2 F\,,
\end{equation}
where $b=p/(2p-1)+p/q$. The corresponding inequality for $F=V^p$ follows by interchanging $p,q$ and $\alpha,\beta$.

Fix $\lambda\ge\mu/2$ and put $w=R_\lambda F$. The smallest admissible constant for this $\lambda$ is
\begin{equation*}
 M=\max_{t\in\R}\frac{F(t)-w(t)}{w(t)}\,.
\end{equation*}
Since $\int F=\int w$, we have $M\ge0$. At a point $t$ of maximum, write $y=w'(t)/(\lambda w(t))$. Integration by parts gives
\begin{align*}
 \int_0^\infty\lambda e^{-\lambda s}F(t\pm s)\dd s
 &=w(1\pm y),\\
 \int_0^\infty\lambda e^{-\lambda s}F'(t\pm s)\dd s
 &=\pm\lambda\big[w(1\pm y)-F\big].
\end{align*}
In particular, $|y|<1$. The Cauchy--Schwarz inequality on each half-line now yields
\[
 \frac{R_\lambda((F')^2/F)}{\lambda^2 w}
 \ge\frac12\sum_\pm\frac{(\pm y-M)^2}{1\pm y}
 = M^2+\frac{(1+M)^2y^2}{1-y^2}.
\]
At this point $w''(t)=-\lambda^2 Mw(t)$. Applying $R_\lambda$ to~\eqref{curv2} and using the last bound, we find
\begin{equation*}
 \frac{pM}{2p-1}+b M^2
 \le\frac{(q\alpha)^2}{\lambda^2}-\frac{(q-p)\alpha}{\lambda}y
             -b(1+M)^2y^2\,.
\end{equation*}
We maximise the right-hand side over $y$. Since $q\alpha/\lambda\le(2N-\mu)/\mu$ and $(q-p)/(2q)=\delta/(1+\delta)$, this yields
\begin{equation}\label{mineq}
 \left(\frac{\mu}{2N-\mu}\right)^2
 \left(b M^2+\frac{pM}{2p-1}\right)
 \le 1+\frac{\delta^2}{b(1+\delta)^2(1+M)^2}\,.
\end{equation}

To combine this estimate with Lemma~\ref{frequpper}, we claim that for $F=U^q$ and $F=V^p$,
\begin{equation}\label{newbound}
 \max_{t\in\R}\frac{F(t)}{(R_\lambda F)(t)}
 < 1+\frac{(2N-\mu)(p+q)}{2\mu\sqrt{pq}}\,
 \left[\frac{17}{20}+\frac3{10}\left(\frac{q-p}{q+p}\right)^2\right].
\end{equation}
If~\eqref{newbound} fails, then $\vartheta\mu M/(2N-\mu)\ge17/20+3\delta^2/10$. In particular $M>0$. Using $(1+M)^2\ge4M$ in~\eqref{mineq} gives
\begin{equation}\label{Flinear}
 b\left(\frac{\mu M}{2N-\mu}\right)^2
 +\frac{pM}{2p-1}\left(\frac{\mu}{2N-\mu}\right)^2
 -\frac{\delta^2}{4M b(1+\delta)^2}\le1\,.
\end{equation}
The sum of the last two terms is positive. Indeed, $p/(2p-1)>1/2$, $b(1+\delta)^2\ge\vartheta^2$ and $2(\vartheta\mu M/(2N-\mu))^2\ge2(17/20)^2>\delta^2$. For $\delta\le0$ we have $p\ge q$, whence $b\ge3/2$ and the first term alone exceeds one.

Suppose $\delta>0$. Since $p<q$ and $\mu>N-2$, condition~\eqref{crit} implies $p<(2N-\mu)/(N-2)\le5$. Hence $p/(2p-1)\ge5/9$ and
\[
 b(1+\delta)^2\ge\tfrac59(1+\delta)^2+1-\delta^2\ge\tfrac32\,.
\]
Since $\mu M/(2N-\mu)\ge17/20$, we have $M b(1+\delta)^2\ge(2N-\mu)/\mu$. Using $\mu/(2N-\mu)\ge1/5$, we bound the sum of the last two terms in~\eqref{Flinear} from below by
\begin{equation*}
 \frac{\mu}{2N-\mu}\left(\frac59\cdot\frac{17}{20}-\frac{\delta^2}{4}\right)
 \ge\frac{17}{180}-\frac{\delta^2}{20}\,.
\end{equation*}
For the first term we use $b\ge5/9+\vartheta^2/(1+\delta)^2$. Completing the square twice and recalling that $\vartheta\mu M/(2N-\mu)\ge17/20+3\delta^2/10$, we obtain
\begin{align*}
 \left(\frac{\mu M}{2N-\mu}\right)^2
 &\ge \frac{2\vartheta\mu M}{2N-\mu}-\vartheta^2
 \ge \frac7{10}+\frac85\delta^2\,,\\
 \left(\frac{\vartheta\mu M}{(1+\delta)(2N-\mu)}\right)^2
 &\ge \frac{\vartheta\mu M}{2N-\mu}-\frac{(1+\delta)^2}{4}
 \ge\frac35-\frac\delta2+\frac{\delta^2}{20}\,.
\end{align*}
Multiplying the first bound by $5/9$ and adding the second cancels the term $-\delta^2/20$ above. Thus~\eqref{Flinear} leads to the contradiction
\begin{equation*}
 0\ge\frac1{12}-\frac{\delta}{2}+\frac89\delta^2
   =\frac{(1-3\delta)^2}{12}+\frac5{36}\delta^2>0\,.
\end{equation*}

The right-hand side of~\eqref{newbound} is independent of $\lambda$. Subtracting one, we obtain a common value of $M$ for both profiles and all $\lambda\ge\mu/2$.

We can now verify~\eqref{firstpair}. With $r=\mu/(2N-\mu)$, Lemma~\ref{frequpper} gives $x\le \vartheta ra(r)$, while $\omega_*^2/\lambda_0^2=x/r^2$. Hence $xM\le a(r)(17/20+3\delta^2/10)$, and the left-hand side of~\eqref{firstpair} is bounded above by
\begin{equation*}
 \Xi(r)=a(r)\left(\frac{17}{20}+\frac3{10}\delta^2\right)
       \big(1+\tfrac12a(r)^2\vartheta^2\big)+a(r)^3\vartheta^3r\,.
\end{equation*}
It suffices to estimate $\Xi$ at $r=1/5$. Indeed, $a'(r)=-1/4$, $a(r)\le4/5$ and $0<\vartheta\le1$, so for $1/5\le r\le1$ we have
\begin{align*}
 \Xi'(r)&\le-\frac{17}{80}\left(1+\tfrac32a(r)^2\vartheta^2\right)
 +a(r)^2\vartheta^3\left(\tfrac{17}{20}-r\right)\\
 &\le \vartheta^3\left[-\tfrac{17}{80}+a(r)^2\left(\tfrac{17}{32}-r\right)\right]
 \le-\frac{\vartheta^3}{2000}.
\end{align*}
Finally, $a(1/5)=4/5$ and $\vartheta^3\le \vartheta^2=1-\delta^2$ yield
\[
 \Xi(r)\le\Xi(1/5)\le 1-\frac{2\delta^2+48\delta^4}{625}\le1 .
\]
This proves~\eqref{firstpair} in both cases. For a finite product in~\eqref{factor}, apply Lemma~\ref{quotient} to each $Q_{\lambda,\Lambda}$ and Lemma~\ref{firstorder} twice to each $R_\lambda$. Since $\omega\ge\omega_*$, the product of the bounds is at most the corresponding Fourier multiplier at $\omega_*$.

By~\eqref{prod} the multipliers converge pointwise to $\widehat H$ and are bounded by one. For smooth periodic $F$ the finite products applied to $F$ therefore converge to $H*F$ in $C^1$. Each average is bounded below by $\min F>0$, so the logarithmic derivatives converge uniformly. Passing to the limit proves~\eqref{Hartbound}.

\begin{proof}[Proof of Theorem~\ref{allT}\,\textup{(i)}]
Suppose that $(U,V)$ is nonconstant and $\omega\ge\omega_*$. By~\eqref{greenpair}, both components and both sources are nonconstant. Applying~\eqref{driftbound} and~\eqref{Hartbound} to the two equations, we find
\[
 \begin{aligned}
 \sqrt{(\alpha^2+\omega_*^2)(\beta^2+\omega_*^2)}\,\norm{DU}_2
 &<\alpha\beta\big(p-1+p\widehat H(\omega_*)\big)\norm{DV}_2,\\
 \sqrt{(\alpha^2+\omega_*^2)(\beta^2+\omega_*^2)}\,\norm{DV}_2
 &<\alpha\beta\big(q-1+q\widehat H(\omega_*)\big)\norm{DU}_2 .
 \end{aligned}
\]
Both inequalities are strict even at $\omega=\omega_*$ by~\eqref{driftbound}. Multiplying them and cancelling $\norm{DU}_2\norm{DV}_2$ contradicts~\eqref{freq}. For a constant pair, $U=V^{2p-1}$ and $V=U^{2q-1}$ imply $U=V=1$.
\end{proof}

\begin{proof}[Proof of Theorem~\ref{allT}\,\textup{(iii)}]
Let $(U_i,V_i)$ be positive solutions with least periods $T_i>T_*$ tending to $T_*$. By~\eqref{lowcompare}, both components are uniformly bounded above. Both take the value one by Lemma~\ref{oneside}, so~\eqref{log} and the boundedness of $T_i$ give a uniform positive lower bound. Any limit on a fixed circle corresponds to a positive $T_*$-periodic solution of~\eqref{eq}. Hence compactness and part~\textup{(i)} imply
\[
 (U_i(T_i\,\cdot),V_i(T_i\,\cdot))\longrightarrow(1,1)
 \quad\text{in } C^2(\R/\mathbb Z)^2 .
\]

It follows from Lemma~\ref{smallthm} that all solutions with least period sufficiently close to $T_*$ from above lie on the branch of Proposition~\ref{prop:branch}, up to translation. The analytic function $2\pi/\omega(s)-T_*$ vanishes at zero and is positive for small $s>0$ by part~\textup{(i)}. Its first nonzero Taylor coefficient is therefore positive. Hence the least period increases strictly for small $s>0$, which together with part~\textup{(ii)} proves the assertion.
\end{proof}

\section{Classification of singular solutions}\label{classification}

We now classify singular solutions on all of $\Om$ without restricting $\delta_0$. Under the assumptions of Theorem~\ref{class}, the values of $U$ and $U'$ at one point determine both profiles. We use this fact to continue the branch of Proposition~\ref{prop:branch} to every minimum in $(0,1)$. The case $p=q$ is treated in Section~\ref{sec:equal}.

\subsection{Uniqueness from two initial data for small Riesz order}\label{normalise}

Suppose that two distinct solutions have the same $U(0)$ and $U'(0)$ along a sequence $\mu\to N^-$. We normalise their difference and apply the comparison argument of Huang, Jiang, Zhou and Zhou~\cite[Sections 4--6]{HJJZ} to its limit. A difficulty arises when both solutions tend locally uniformly to zero. In this case we compare the original solutions on a finite interval and use the concentration of $H$ to estimate the contribution from its complement.

By~\eqref{scales}, condition~\eqref{range} is equivalent to $0<\alpha<\beta\le N/2$. Throughout the proof of Theorem~\ref{class}, we let $q/p$ vary in a fixed compact subinterval of the range in Remark~\ref{exponents}. Along a sequence $\mu_n\to N^-$, we may assume, after passing to a subsequence, that $\alpha_n\to\alpha$ and $\beta_n\to\beta$. We omit the index $n$ when there is no ambiguity and use~\eqref{operators} also for the limiting coefficients. In particular,
\begin{equation*}
 p_n\longrightarrow p_0=\frac{N}{2\beta}\ge1,\qquad q_n\longrightarrow q_0=\frac{N}{2\alpha}>1\,.
\end{equation*}

We first show that the kernel in~\eqref{hk} concentrates at zero even with an exponential weight. For each $0\le\ell<N/2$, as $\mu\to N^-$,
\begin{equation}\label{delta}
 \int_\R e^{\ell|s|} H(s)\dd s\longrightarrow1,\qquad
 \int_{|s|>\delta} e^{\ell|s|} H(s)\dd s\longrightarrow0\quad(\delta>0).
\end{equation}
Restricting the integral defining~$\kappa$ to~$|e-y|<1/2$ gives
\begin{equation*}
 \kappa\ge C^{-1}\int_0^{1/2}r^{N-\mu-1}\dd r\ge\frac1{C(N-\mu)}\,.
\end{equation*}
For~$|s|\ge\delta>0$, we have~$2(\cosh s-e\cdot\sigma)\ge e^{|s|}(1-e^{-\delta})^2$. Substituting this bound into~\eqref{hk}, we obtain
\begin{equation}\label{tailH}
 H(s)\le C_\delta\,(N-\mu)e^{-\mu|s|/2}\qquad (|s|\ge\delta)\,.
\end{equation}
Since $\mu/2\to N/2>\ell$, this proves the second limit in~\eqref{delta}. The first follows by using $1\le e^{\ell|s|}\le e^{\ell\delta}$ on $|s|<\delta$ and $\int_\R H=1$, and then letting $\delta\to0^+$.

Since $\int_{-1}^1 H\to1$, the constant in~\eqref{lowcompare} is uniform for $\mu$ close to $N$. Combining the two inequalities there, we obtain $U^{(2p-1)(2q-1)-1}\le C$ and the same bound for $V$. The exponent stays uniformly positive. Thus both profiles are uniformly bounded, and their translates are precompact in $C^1_{\loc}$ by~\eqref{log} and~\eqref{eq}.

For $(r,w)=(p,V)$ or $(q,U)$, boundedness, equicontinuity and~\eqref{delta} give
\[
 \cN_r(w)-w^{2r-1}=w^{r-1}(H*w^r-w^r)\longrightarrow0
 \quad\text{locally uniformly}.
\]
Here we need no lower bound on $w$ since $r>1$. By~\eqref{eq} the translates therefore converge in $C^2_{\loc}$ along a subsequence. It follows from~\eqref{log} and~\eqref{lowcompare} that the limit is either the zero pair or a positive solution of
\begin{equation}\label{local}
 L_+U=\alpha\beta V^{2p_0-1},\qquad L_-V=\alpha\beta U^{2q_0-1}.
\end{equation}
Since $\beta(2p_0-1)=\alpha+2$ and $\alpha(2q_0-1)=\beta+2$, the pair $((\alpha\beta)^{\alpha/2}U,(\alpha\beta)^{\beta/2}V)$ solves the Emden--Fowler system in~\cite[(1.6)]{HJJZ} with coefficients $\alpha-\beta$ and $\beta-\alpha$ for the first derivatives. The limiting exponents lie on the critical hyperbola
\[
 \frac1{2p_0}+\frac1{2q_0}=\frac{N-2}{N}.
\]
It follows from~\cite[Corollary~6.2]{HJJZ} that any positive solution of~\eqref{local} on $\R$ is constant, periodic or a translate of the ground-state homoclinic orbit. The hypotheses in~\cite[(1.2)]{HJJZ} include $p_0=1$, when the first equation is linear. In this case we may eliminate $V$ to obtain
\begin{equation*}
 (-\partial_t^2+\alpha^2)(-\partial_t^2+\beta^2)U
   =(\alpha\beta)^2 U^{(N+4)/(N-4)}\,.
\end{equation*}

For two bounded positive solutions $(U_i,V_i)$ of~\eqref{eq}, let $h=U_1-U_2$ and $j=V_2-V_1$. We reverse the order in the second difference so that both coupling operators preserve positivity. The same argument applies when $(h,-j)$ is a polynomially bounded solution of the linearised system at $(U,V)$, which we call a Jacobi field. In this case we set $(U_1,V_1)=(U_2,V_2)=(U,V)$ in the coefficients only.

For $(r,w)=(p,V)$ or $(q,U)$, write $w_\theta=(1-\theta)w_2+\theta w_1$. Averaging the derivative of $\cN_r$ along this segment, we obtain
\begin{equation}\label{lin}
 \cL_r z=\int_0^1\big\{(r-1)(H*w_\theta^r)w_\theta^{r-2}z
    +r\big[H*(w_\theta^{r-1}z)\big]w_\theta^{r-1}\big\}\dd\theta .
\end{equation}
Since $\cN_r(w_1)-\cN_r(w_2)=\cL_r(w_1-w_2)$, the pair $(h,j)$ satisfies in either case
\begin{equation}\label{coop}
 \begin{aligned}
 h''&=(\alpha-\beta)h'+\alpha\beta\big(h+\cL_p j\big),\\
 j''&=(\beta-\alpha)j'+\alpha\beta\big(j+\cL_q h\big).
 \end{aligned}
\end{equation}
To estimate the first term in~\eqref{lin} when $w_\theta$ is small, a direct use of~\eqref{log} would require an exponential moment of $H$ of order at least $\beta$. At $\beta=N/2$ this moment is infinite. We claim that for $r=p,q$,
\begin{equation}\label{lowpower}
 H*w_\theta^r\le Cw_\theta^{\mu/(2\beta)}\,.
\end{equation}
Indeed,~\eqref{lowpower} bounds the coefficient of $z$ in the first term of~\eqref{lin} by $C(r-1)w_\theta^{r-2+\mu/(2\beta)}$. The smaller of the two exponents occurs at $r=p$, and~\eqref{scales} gives
\[
 p-2+\frac{\mu}{2\beta}=\frac{N}{\beta}-2
 =\frac{2N}{2N-\mu}\left(p-2+\frac{\mu}{N}\right).
\]
Thus the lower bound on $p$ in~\eqref{range} keeps this estimate uniform as $w_\theta\to0$. At equality the coefficient for $r=p$ is bounded by $C(p-1)$.

To prove~\eqref{lowpower}, we may assume $w_\theta\le1$ after division by a uniform upper bound. By~\eqref{log},
\[
 w_\theta(t+s)\le\min\{1,w_\theta(t)e^{\beta|s|}\}.
\]
The two bounds agree at $|s|=L=\beta^{-1}\log(1/w_\theta(t))$. On $|s|\le1$ the contribution to the convolution is at most $Cw_\theta(t)^r$. For the remaining integral we use~\eqref{tailH} with $\delta=1$ and split at $L$ if $L>1$. It follows that
\begin{align*}
 (H*w_\theta^r)(t)
 &\le Cw_\theta(t)^r\left(1+(N-\mu)\int_0^L e^{(r\beta-\mu/2)s}\dd s\right)
       +C(N-\mu)e^{-\mu L/2}\\
 &\le Cw_\theta(t)^{\mu/(2\beta)},
\end{align*}
since $r\beta-\mu/2\ge p\beta-\mu/2=N-\mu$.

The uncoupled equations in~\eqref{coop} have characteristic roots $\alpha,-\beta$ for $h$ and $\beta,-\alpha$ for $j$. We choose $\eta=(\alpha+\beta)/2=(N-2)/2$ so that $\alpha<\eta<\beta$ with a uniform gap on the given interval of ratios. For $Z=(h,j)$ and $|Z|=|h|+|j|$, set
\[
 D(t)=\sup_{s\in\R}e^{-\eta|s|}|Z(t+s)|.
\]
The supremum is attained since $Z$ grows at most polynomially. Let $\mu_n\to N^-$ and $t_n\in\R$. We translate the solutions and the nonzero difference or Jacobi field by $t_n$, dividing only $Z_n$ by $D_n(t_n)$. Then
\[
 \frac{|Z_n(t_n+s)|}{D_n(t_n)}\le e^{\eta|s|}.
\]
By~\eqref{lin}, \eqref{lowpower} and~\eqref{delta}, the normalised coupling terms are locally bounded. On each unit interval the mean value theorem bounds the derivative of each component at some point. Integrating~\eqref{coop} from that point yields local bounds for the first two derivatives. Along a subsequence $Z_n(t_n+\cdot)/D_n(t_n)$ converges in $C^1_{\loc}$ to a pair $(h,j)$. We show that the limit satisfies
\begin{equation}\label{limit}
 \begin{aligned}
 h''&=(\alpha-\beta)h'+\alpha\beta h+a(t)j,\\
 j''&=(\beta-\alpha)j'+\alpha\beta j+b(t)h ,
 \end{aligned}
\end{equation}
where $a,b$ are bounded and nonnegative. Let $z$ be either component of the normalised pair and suppress the index $n$. By~\eqref{log}, $|(w_\theta^{r-1})'|\le\beta(r-1)w_\theta^{r-1}$, so $w_\theta^{r-1}z$ is equicontinuous on compact intervals. The exponential bound on $z$ and~\eqref{delta} then imply
\begin{equation*}
 H*(w_\theta^{r-1}z)=w_\theta^{r-1}z+o(1)
\end{equation*}
locally uniformly in~$t$ and uniformly in~$\theta$.

At points where the limiting profile vanishes,~\eqref{lowpower} controls the first term of~\eqref{lin} provided the limiting exponent is greater than one. Indeed, $q_n-2+\mu_n/(2\beta_n)\to q_0-2+N/(2\beta)>0$. For $p_0>1$ the corresponding exponent in the first equation also has a positive limit. Hence, in terms of the limiting profiles,
\begin{equation*}
 \begin{aligned}
 b&=\alpha\beta(2q_0-1)\int_0^1 U_\theta^{2q_0-2}\dd\theta,\\
 a&=\alpha\beta(2p_0-1)\int_0^1 V_\theta^{2p_0-2}\dd\theta\qquad(p_0>1).
 \end{aligned}
\end{equation*}
The formula for $b$ holds also when $p_0=1$.

In this last case the first term of~\eqref{lin} for $r=p$ is locally $O(p-1)$ by~\eqref{lowpower}, but the convolution term need not vanish. Passing to a further subsequence, we have
\begin{equation}\label{residualcoupling}
 a(t)\equiv \alpha\beta\lim_{n\to\infty}\int_0^1 V_{\theta,n}(0)^{2(p_n-1)}\dd\theta\in[0,\alpha\beta]\,.
\end{equation}
Indeed, by~\eqref{log},
\[
 \left|\log\frac{V_{\theta,n}(t)^{2(p_n-1)}}{V_{\theta,n}(0)^{2(p_n-1)}}\right|
 \le 2\beta_n(p_n-1)|t|\longrightarrow0
\]
locally uniformly in $t$ and uniformly in $\theta$. If either limiting pair is positive, dominated convergence in~\eqref{residualcoupling} gives $a\equiv\alpha\beta$.

Thus $a,b$ are strictly positive unless both limiting pairs vanish identically. In all cases the right-hand sides of the normalised equations converge locally uniformly to those of~\eqref{limit}. The convergence is therefore in $C^2_{\loc}$.

To see that the limit is nonzero, we locate the points where the weighted maximum is attained.

\begin{lemma}[Location of the weighted maximum]\label{escape}
There exist $R,\eps>0$ such that, for $0<N-\mu<\eps$ and every nonzero difference or Jacobi field as above, the maximum defining $D(t)$ is attained only at points $|s|\le R$, uniformly in $t\in\R$.
\end{lemma}
\begin{proof}
Suppose otherwise. Choose $\mu_n\to N^-$, centres $t_n$ and maximisers $s_n$ with $|s_n|\to\infty$. By maximality,
\[
 \frac{|Z_n(t_n+s_n+t)|}{|Z_n(t_n+s_n)|}
 \le e^{\eta(|s_n+t|-|s_n|)}\le e^{\eta|t|}.
\]
We translate by $t_n+s_n$ and divide $Z_n$ by $|Z_n(t_n+s_n)|$. The last bound allows us to apply the preceding compactness argument. Along a subsequence we obtain a solution $Z$ of~\eqref{limit} with $|Z(0)|=1$. If $s_n\to+\infty$, the first inequality gives
\begin{equation}\label{one}
 |Z(t)|\le e^{\eta t}\qquad(t\in\R).
\end{equation}
If $s_n\to-\infty$, the same argument gives $|Z(t)|\le e^{-\eta t}$. Replacing $(h,j,a,b)(t)$ by $(j,h,b,a)(-t)$ preserves the form of~\eqref{limit} and gives~\eqref{one} again.

For a Jacobi field the two solutions in the coefficients of~\eqref{limit} coincide. In the case of a difference we have $|Z_n(t_n+s_n)|\le C$ by the uniform bounds on the profiles. Undoing the normalisation in~\eqref{one}, we see that the limiting pairs differ by at most $Ce^{\eta t}$ and hence approach each other as $t\to-\infty$.

By the classification for~\eqref{local}, either both limiting pairs tend to zero at $-\infty$, or they coincide and are constant or periodic. Indeed, two periodic pairs admit common approximate periods tending to infinity by rational approximation of the period ratio. Translating to the left by these periods shows that the pairs coincide if their difference tends to zero at $-\infty$.

\smallskip\noindent\emph{The two limits coincide and are constant or periodic.}
At the equilibrium the characteristic equation is
\[
 (\lambda^2-\alpha^2)(\lambda^2-\beta^2)=(\alpha\beta)^2(2p_0-1)(2q_0-1).
\]
There are two purely imaginary roots and two real roots of modulus greater than~$\beta$. No nonzero solution can therefore satisfy~\eqref{one}.

If the common limiting solution has least period $T$, let $M$ be the monodromy matrix, which maps the data $(h,h',j,j')$ at zero to their values at $T$. The rescaling following~\eqref{local} and the change $j\mapsto-j$ reduce~\eqref{limit} to the linearised system in~\cite[(5.4)]{HJJZ}, up to the time reversal described above. By the proof of~\cite[Proposition~5.1(ii), pp.~31--32]{HJJZ},
\[
 \operatorname{spec}(M)=\{\Lambda,\Lambda^{-1},1,1\},\qquad \Lambda>1 .
\]
Time reversal replaces each eigenvalue by its reciprocal and hence preserves this list. Since the first-order system is cooperative, comparison with $a=b=0$ gives $\Lambda\ge e^{\beta T}>e^{\eta T}$. Thus $e^{-\eta T}M$ has no eigenvalue of modulus one. But~\eqref{one} and the corresponding derivative bound imply that $e^{-\eta nT}(h,h',j,j')(nT)$ is bounded for $n\in\mathbb Z$, which is impossible for nonzero initial data.

\smallskip\noindent\emph{Both limiting solutions tend to zero as $t\to-\infty$.}
For $p_0=1$, one of $a,b$ may still have a positive limit. With either choice of time direction, the formulas for the coefficients give $\|a\|_\infty\|b\|_\infty\to0$ as $t_0\to-\infty$, where both suprema are taken over $(-\infty,t_0]$. On this half-line we estimate $h$ and $j$ separately in the weighted norm
\[
 \|w\|_{t_0}=\sup_{t\le t_0}e^{-\eta(t-t_0)}|w(t)| .
\]
The homogeneous equation for~$h$ has characteristic roots~$\alpha,-\beta$. Since~$\eta>\alpha$, variation of constants gives
\begin{equation}\label{volterra}
 h(t)=\int_{-\infty}^t
 \frac{e^{\alpha(t-x)}-e^{-\beta(t-x)}}{\alpha+\beta}\, a(x)j(x)\dd x .
\end{equation}
For $j$ we write $(\partial_t+\alpha)(j'-\beta j)=bh$ and integrate twice to obtain
\begin{align*}
 j'(t)-\beta j(t)&=\int_{-\infty}^t e^{-\alpha(t-x)}b(x)h(x)\dd x\,,\\
 j(t)&=e^{\beta(t-t_0)}j(t_0)-\int_t^{t_0} e^{\beta(t-x)}\bigl(j'(x)-\beta j(x)\bigr)\dd x\,.
\end{align*}
The derivative bounds from~\eqref{one} justify the endpoint terms. Since $\alpha<\eta<\beta$, the integral formulas yield
\[
 \|h\|_{t_0}\le C \|a\|_\infty\|j\|_{t_0},\qquad
 \|j\|_{t_0}\le |j(t_0)|+C \|b\|_\infty\|h\|_{t_0} .
\]
Substituting the first bound into the second and using $\|a\|_\infty\|b\|_\infty\to0$, we obtain $\|j\|_{t_0}\le2|j(t_0)|$ for all sufficiently negative $t_0$. The formula for $j'-\beta j$ at $t_0$ now gives
\[
 |j'(t_0)-\beta j(t_0)|\le C\|b\|_\infty\|h\|_{t_0}\le C\|a\|_\infty\|b\|_\infty |j(t_0)|.
\]
If $j(t_0)=0$, both norms vanish, contrary to uniqueness for~\eqref{limit} and $|Z(0)|=1$. Changing sign if necessary, we have $j>0$ for all sufficiently negative $t$. The last estimate then gives $j'>0$, while~\eqref{volterra} yields $h,h'\ge0$. These inequalities persist by comparison. In particular, comparison with the uncoupled equation gives $j(t)\ge c e^{\beta t}$ for all large $t$, contrary to~\eqref{one}.
\end{proof}

If both translated pairs tend locally uniformly to zero, then $b\equiv0$ in~\eqref{limit}, but $a$ may still be positive by~\eqref{residualcoupling}. We shall compare the solutions backwards in time until the sum of the four profiles reaches a fixed positive level. The next lemma allows us to keep track of the sign of $j$ on this interval.

Write $\Sigma=U_1+U_2+V_1+V_2$, so that $\Sigma=2(U+V)$ for a Jacobi field. Let $\kappa_*$ be the maximum of $\beta/[2(\beta-\alpha)]$ over the fixed compact set of exponents.

\begin{lemma}[Estimates at small values]\label{neck}
There exists $C_0>0$ such that for every $\delta>0$ one can choose $r_0,\eps_0>0$ with the following property. If $0<N-\mu<\eps_0$ and $\Sigma(t)\le r_0$, then $D(t)\le C_0|Z(t)|$ and
\begin{equation}\label{slow}
 \begin{aligned}
  |j'(t)+\alpha j(t)|&\le\delta |Z(t)|,\\
  |h'(t)-\alpha h(t)|&\le 2\alpha\kappa_* |j(t)|+\delta |Z(t)|\,.
 \end{aligned}
\end{equation}
\end{lemma}
\begin{proof}
Fix $C_0>1+2\kappa_*$. If the assertion fails for some $\delta>0$, choose $\mu_n\to N^-$ and points $t_n$ such that $\Sigma_n(t_n)\to0$ and at least one estimate fails at $t_n$. By Lemma~\ref{escape} the weighted maxima are attained in a fixed compact interval after translation. Thus, along a subsequence,
\[
 \frac{Z_n(t_n+\cdot)}{D_n(t_n)}\longrightarrow Z
 \quad\text{in }C^2_{\loc},\qquad
 \sup_{s\in\R} e^{-\eta|s|}|Z(s)|=1.
\]

By~\eqref{log}, both translated pairs tend locally uniformly to zero. Hence $b\equiv0$ and $a$ is a constant in $[0,\alpha\beta]$. Since $\eta<\beta$, the growth bound excludes the term $e^{\beta t}$ in $j$ at $+\infty$ and the term $e^{-\beta t}$ in $h$ at $-\infty$. Solving~\eqref{limit} first for $j$ and then for $h$, we find
\begin{equation}\label{trianglemodes}
 j(t)=j(0)e^{-\alpha t},\qquad
 h(t)=h(0)e^{\alpha t}+\frac{a j(0)}{2\alpha(\beta-\alpha)}\bigl(e^{\alpha t}-e^{-\alpha t}\bigr)\,.
\end{equation}
Since $0\le a\le\alpha\beta$ and $\alpha<\eta$, taking the weighted supremum yields
\begin{equation*}
 1\le |h(0)|+(1+2\kappa_*)|j(0)|\le(1+2\kappa_*)|Z(0)|\,.
\end{equation*}
In particular, $C_0|Z(0)|>1$. By~\eqref{trianglemodes}, $j'+\alpha j=0$ and $h'-\alpha h=aj/(\beta-\alpha)$. Since $a/(\beta-\alpha)\le 2\alpha\kappa_*$ and $\delta|Z(0)|>0$, all three estimates hold strictly at zero for the normalised limit. Local $C^1$ convergence gives a contradiction.
\end{proof}

The following uniqueness result allows us to compare a solution with its translates and to continue the periodic family.

\begin{proposition}\label{inj}
For~$q/p$ in a fixed compact subinterval of the range in Remark~\ref{exponents} and all sufficiently small~$N-\mu>0$, the following assertions hold for bounded positive solutions of~\eqref{eq}.
\begin{enumerate}
\item[\textup{(i)}] If the first components of two solutions have the same value and derivative at a point, the two pairs coincide on $\R$.
\item[\textup{(ii)}] At a fixed solution the map from polynomially bounded Jacobi fields $(h,-j)$ to $(h(0),h'(0))$ is injective.
\item[\textup{(iii)}] Every critical point of either component of a nonconstant solution is nondegenerate.
\end{enumerate}
\end{proposition}

\begin{proof}
We first consider the limiting system~\eqref{limit} with $a,b>0$. For any solution satisfying $|Z(t)|\le Ce^{\eta|t|}$, we claim that
\[
 h(0)=h'(0)=0\quad\Longrightarrow\quad Z=0.
\]
For either choice $s=\pm t$, the first-order system for $(h,j,\partial_s h,\partial_s j)$ is cooperative. Suppose $Z\ne0$. Changing sign if necessary, we may assume that $j(0)>0$ or that $j(0)=0$ and $j'(0)>0$.

If $j'(0)\ge0$, comparison with the uncoupled equation gives $j(t)\ge c e^{\beta t}$ for $t\ge1$. If $j'(0)<0$, we reverse time. Since $a>0$ and $j(0)>0$, the term $aj$ makes $h$ and $\partial_s h$ positive for $s=-t>0$. The uncoupled equation for $h$ now has positive root $\beta$, so $h(-t)\ge c e^{\beta t}$ for $t\ge1$. Both bounds contradict $\eta<\beta$.

Interchanging the components and reversing time gives the same conclusion when $j(0)=j'(0)=0$. We shall also use the fact that if $h(0)\ge0$ and $j(0)>0$, then
\begin{equation}\label{forbid}
 \max\{h'(0),j'(0)\}>0 .
\end{equation}
Indeed, if both derivatives were nonpositive, the same backward comparison would again force $h$ to grow at least at rate $\beta$.

Suppose now that \textup{(i)} or \textup{(ii)} fails along a sequence $\mu_n\to N^-$. After translation, $h_n(0)=h_n'(0)=0$ and $Z_n\ne0$. If $\limsup\Sigma_n(0)>0$, pass to a subsequence on which $\Sigma_n(0)$ stays bounded away from zero. By Lemma~\ref{escape}, $Z_n/D_n(0)$ converges along a further subsequence to a nonzero solution of~\eqref{limit} with $a,b>0$. Since $h(0)=h'(0)=0$, this contradicts the claim.

It remains to consider $\Sigma_n(0)\to0$. Again the normalised limit is nonzero by Lemma~\ref{escape}. By~\eqref{trianglemodes}, $h(0)=h'(0)=0$ implies $aj(0)=0$, and hence
\[
 h\equiv0,\qquad j(t)=j(0)e^{-\alpha t},\qquad j(0)\ne0.
\]
Since $\alpha<\eta$, this solution satisfies the growth bound. We therefore follow the original solutions backwards until $\Sigma_n$ reaches a fixed small value. At that point both limiting coefficients will be positive, and we shall derive a contradiction to~\eqref{forbid}.

Fix~$M>\max\{1,\kappa_*\}$ and choose~$\delta>0$ in Lemma~\ref{neck} so small that
\begin{equation*}
 \delta(1+M)<\alpha/2,\qquad
 \delta(1+M)^2<2\alpha(M-\kappa_*)
\end{equation*}
throughout the compact set. For $n$ large, $h_n(0)=0$ and $0<D_n(0)\le C_0|Z_n(0)|$ by Lemma~\ref{neck}, so we may choose the sign to have $j_n(0)>0$. Suppressing $n$, we claim that on the largest interval ending at zero on which $\Sigma\le r_0$,
\begin{equation}\label{cone}
 |h|\le Mj,\qquad j>0,\qquad j'\le-\alpha j/2\,.
\end{equation}
The last inequality follows from the first two and~\eqref{slow}. On the boundary~$|h|=Mj>0$, the same estimates give
\begin{equation*}
 (|h|-Mj)'\ge\bigl(2\alpha(M-\kappa_*)-\delta(1+M)^2\bigr)j>0\,.
\end{equation*}
Thus the solution cannot leave the cone in backward time. Integrating the last inequality in~\eqref{cone} gives $j(t)\ge j(0)e^{-\alpha t/2}$ on this interval. Since $Z$ grows at most polynomially, the interval has a finite left endpoint $t_n$ with $\Sigma_n(t_n)=r_0$.

We next show that $\cL_p j>0$ on $[t_n,0]$. The product $V_\theta^{p-1}j$ may be arbitrarily small there, and its sign outside the interval is unknown. We therefore estimate the relative error in the convolution. For $t\in[t_n,0]$ and $s\in\R$, Lemma~\ref{neck} and~\eqref{cone} give
\[
 \frac{|V_\theta(t+s)^{p-1}j(t+s)|}{V_\theta(t)^{p-1}j(t)}
 \le C_0(1+M)e^{((p-1)\beta+\eta)|s|}\,.
\]
Choose $N/2-\beta+\eta<\ell<N/2$. Since $(p_n-1)\beta_n+\eta\to N/2-\beta+\eta$, the right-hand side is bounded by $Ce^{\ell|s|}$ for large $n$.

For $|s|\le1$, the quotient without the absolute value differs from one by at most $C|s|$. This follows from~\eqref{log} and the local bound $|j'(t+s)|\le C D(t)$ obtained from~\eqref{coop}. Splitting the convolution at $|s|=d$, $0<d<1$, we obtain
\[
 \left|\frac{[H*(V_\theta^{p-1}j)](t)}{V_\theta(t)^{p-1}j(t)}-1\right|
 \le Cd+C\int_{|s|>d}e^{\ell|s|}H(s)\dd s\,.
\]
By~\eqref{delta}, the integral tends to zero for each fixed $d$. Letting $d\to0^+$ then gives
\begin{equation}\label{relative}
 [H*(V_\theta^{p-1}j)](t)=(1+o(1)) V_\theta(t)^{p-1}j(t)
\end{equation}
uniformly in $\theta$ and $t\in[t_n,0]$, including both endpoints. In particular, $\cL_p j>0$ on this interval. Solving the first equation of~\eqref{coop} with zero data at $t=0$, we obtain
\[
 h(t)=\frac{\alpha\beta}{\alpha+\beta}\int_t^0
 \bigl(e^{\beta(x-t)}-e^{-\alpha(x-t)}\bigr)(\cL_p j)(x)\dd x .
\]
Hence $h(t)>0$ and $h'(t)<0$ for $t_n\le t<0$.

We now translate by $t_n$ and divide $Z_n$ by $D_n(t_n)$. Since $\Sigma_n(t_n)=r_0$, both limiting coefficients are strictly positive. Moreover, Lemma~\ref{neck} and~\eqref{cone} imply
\begin{equation*}
 \frac{j_n(t_n)}{D_n(t_n)}\ge\frac{1}{C_0(1+M)}\,.
\end{equation*}
The limit therefore satisfies~$j(0)>0$, while~$h(0)\ge0$, $h'(0)\le0$ and~$j'(0)\le0$. This contradicts~\eqref{forbid} and proves \textup{(i)} and \textup{(ii)}.

To prove \textup{(iii)}, differentiate the solution with respect to translation. By~\eqref{log}, boundedness and~\eqref{lowpower}, $(U',V')$ is a bounded Jacobi field. If $U'=U''=0$ at some point, part \textup{(ii)} gives $U'\equiv V'\equiv0$, contrary to the assumption that the solution is nonconstant.

Suppose now that $V_n'(t_n)=V_n''(t_n)=0$ along a sequence $\mu_n\to N^-$. If $V_n(t_n)$ stays bounded away from zero along a subsequence, we centre and normalise $(U_n',-V_n')$ at $t_n$. Lemma~\ref{escape} gives a nonzero limit with $a,b>0$ and $j(0)=j'(0)=0$, contrary to the comparison above.

It remains to consider $V_n(t_n)\to0$. We show that $V_n''(t_n)>0$ for large $n$. Choose
\begin{equation*}
 \frac1{2q_0-1}<\sigma<\frac1{q_0}=\frac{2\alpha}{N}\le\frac{\alpha}{\beta}
\end{equation*}
in terms of the limiting exponents. By~\eqref{lowpower} and $\beta\le N/2$, we have $\cN_p(V)\le CV^{N/\beta-1}\le CV^\sigma$. For all large $n$, $\sigma\beta_n<\alpha_n$ with a fixed positive gap. Hence~\eqref{greenpair} and~\eqref{log} yield
\[
 U(t)\le CV(t)^\sigma\int_\R G(s)e^{\sigma\beta|s|}\dd s\le CV(t)^\sigma .
\]
Since $\sigma q_n\beta_n$ stays strictly below $N/2$, it follows from~\eqref{delta} that
\[
 (H*U^q)(t)\le CV(t)^{\sigma q}\int_\R H(s)e^{\sigma q\beta|s|}\dd s
             \le CV(t)^{\sigma q}.
\]
Now $\sigma(2q_0-1)>1$, so $\cN_q(U)\le CV^{\sigma(2q-1)}=o(V)$ uniformly as $V\to0$. Thus $V''=\alpha\beta(V-\cN_q(U))>0$ at the critical points in question for large indices, a contradiction.
\end{proof}

\subsection{Continuation of the periodic family}\label{continue}
\begin{proof}[Proof of Theorem~\ref{class}]
Let $q/p$ vary in a fixed compact subinterval of the range in Remark~\ref{exponents}, and suppose $0<N-\mu<\eps$ with $\eps$ as in Proposition~\ref{inj}. By~\eqref{greenpair}, every period of $U$ is a period of $V$, and conversely. For nonconstant periodic pairs we also have, by Lemma~\ref{oneside},
\begin{equation}\label{rangef}
 0<\min U<1<\max U,\qquad 0<\min V<1<\max V .
\end{equation}

\emph{Step 1. Continuation at a prescribed minimum.}
On the branch of Proposition~\ref{prop:branch}, $\min U_s$ decreases strictly for small $s>0$. By~\eqref{localdata}, the initial data $(U(0),U'(0))$ of the translated profiles cover a neighbourhood of $(1,0)$. Hence, by Proposition~\ref{inj}\,\textup{(i)}, any bounded positive solution for which $(U,U')$ enters this neighbourhood is either $(1,1)$ or a translate of a solution on the branch.

We now continue the family away from $(1,1)$. Fix a nonconstant solution $X=(U,V)$ of least period $T$ with $U(0)=\min U=m$. Write nearby solutions as $P(\lambda t)$, with $P$ of period $T$ and $\lambda$ close to one. The corresponding period in $t$ is $T/\lambda$. As in Proposition~\ref{prop:branch}, let $S_\lambda(P)$ denote the left-hand sides of~\eqref{branch:profile} minus the right-hand sides, with $\omega=\lambda$ and the equation for $P_2$ first.

In this order the first-order operators $(\alpha-\beta)\partial_t$ and $(\beta-\alpha)\partial_t$ are adjoint to each other, and the zeroth-order terms are symmetric by~\eqref{lin}. Thus $J=D_PS_1(X)$ is self-adjoint on $(L^2_{\rm per})^2$ with domain $(H^2_{\rm per})^2$. The leading part has compact resolvent, so $J$ is Fredholm of index zero. The finite moments of $H$ and the algebra property of $H^2_{\rm per}$ imply that $(P,\lambda)\mapsto S_\lambda(P)$ is $C^1$ near $(X,1)$.

We impose $P_1(0)=m$ and $P_1'(0)=0$. Translation invariance gives $JX'=0$, so we allow an error in the direction of $X'$. Consider the map from $(H^2_{\rm per})^2\times\R^2$ to $(L^2_{\rm per})^2\times\R^2$ sending $(P,\lambda,\zeta)$ to
\begin{equation}\label{aug}
 \left(S_\lambda(P)-\zeta X',\ P_1(0)-m,\ P_1'(0)\right) .
\end{equation}
The derivative at $(X,1,0)$ has index zero, since we have added two variables and two scalar conditions to $J$. As in the proof of Proposition~\ref{prop:branch}, $\av{S_\lambda(P),P'}=0$ in the mean $L^2$ inner product. At a nearby zero of~\eqref{aug} we thus have $\zeta\av{X',P'}=0$. Since $\av{X',P'}$ is close to $\av{X',X'}>0$, we get $\zeta=0$.

To prove injectivity, let $(\dot P,\dot\lambda,\dot\zeta)$ belong to the kernel of the derivative. Differentiating the identity $\av{S_\lambda(P),P'}=0$ at $(X,1)$ gives $\dot\zeta\av{X',X'}=0$, so $\dot\zeta=0$. The variation of $P(\lambda t)$ is therefore a Jacobi field. Its first component and the derivative of that component vanish at zero by~\eqref{aug} and $U'(0)=0$. Proposition~\ref{inj}\,\textup{(ii)} now gives
\[
 \dot P(t)+\dot\lambda\,tX'(t)=0\qquad\text{for all }t\in\R .
\]
Subtracting the identities at $t+T$ and $t$ yields $\dot\lambda\,TX'(t)=0$. Thus $\dot\lambda=0$ and $\dot P=0$.

The derivative is invertible, and the implicit function theorem gives a $C^1$ family parametrised by $m$. Along this family, $H^2$ convergence implies $C^1$ convergence, which the equations improve to $C^2$ convergence. The same argument applies to the linearised equations with continuous forcing.

By Proposition~\ref{inj}\,\textup{(i)}, any two minima of $U$ with the same value differ by a period. Since the minimum at zero is nondegenerate and unique modulo $T$, it remains a global minimum under small perturbations along the family. If each component has exactly two critical points per least period, $C^2$ continuity and nondegeneracy preserve this count. In particular, $T/\lambda$ remains the least period.

To prescribe both initial data, we vary the minimum and the phase. Since $U_m(0)=m$ and $U_m'(0)=0$, the map $(m,\tau)\mapsto(U_m(\tau),U_m'(\tau))$ has Jacobian matrix
\[
 \begin{pmatrix}
  \partial_m U_m(0)&U_m'(0)\\
  \partial_m U_m'(0)&U_m''(0)
 \end{pmatrix}
 =\begin{pmatrix}1&0\\0&U_m''(0)\end{pmatrix}
 \qquad\text{at }(m,0).
\]
As $U_m''(0)>0$ by Proposition~\ref{inj}\,\textup{(iii)}, the map is locally invertible.

\emph{Step 2. The range of the minimum.}
Consider the set of minima of $U$ attained by periodic pairs with exactly two critical points of each component per least period. This set is nonempty by Proposition~\ref{prop:branch} and the discussion following it, and open in $(0,1)$ by Step~1.

To prove closedness, let $m_i\to m\in(0,1)$ be a sequence of such minima. Translate the corresponding pairs so that $U_i(0)=m_i$, and denote their least periods by $T_i$. By Theorem~\ref{allT}\,\textup{(i)}, $T_i>T_*$. Along a subsequence $(U_i,V_i)\to(U,V)$ in $C^2_{\loc}$ with $U(0)=\min_{\R}U=m$. Since $m<1$, Proposition~\ref{inj}\,\textup{(iii)} gives $U''(0)>0$.

We claim that $T_i$ is bounded. Otherwise we may assume $T_i\to\infty$. The consecutive maxima of $U_i$ on either side of zero are $T_i$ apart. Thus $U_i$ is monotone on $[0,T_i/2]$ or $[-T_i/2,0]$. Passing to a subsequence, we see that $U$ is monotone on a half-line.

Let $\ell\ge m>0$ be the limit of $U$ at the infinite end of this half-line. Passing to the limit in~\eqref{greenpair} gives
\[
 V(t)\to\ell^{2q-1},\qquad
 \ell=\ell^{(2q-1)(2p-1)} .
\]
Thus $\ell=1$, and compactness of translates gives $U'(t)\to0$. As $(U,U')$ approaches $(1,0)$, Step~1 implies that $(U,V)$ is constant or periodic. The constant solution is excluded by $U(0)=m<1$, while a nonconstant periodic function cannot be monotone on a half-line.

We may therefore assume that $T_i\to T\in(0,\infty)$. On rescaling to a common circle, $C^2$ convergence and nondegeneracy preserve the two critical points of each component. Hence $T$ is the least period of the limit pair. The set of minima is closed in $(0,1)$ and consequently equals $(0,1)$.

\emph{Step 3. Periodicity when $\inf_\R U>0$.}
Let $(U,V)$ be a bounded positive solution with $m=\inf_\R U>0$. If $m\ge1$, Lemma~\ref{oneside} gives $U=V=1$. Suppose $0<m<1$. Choose $t_i$ such that $U(t_i)\to m$. Every limit of the translates $U(t_i+\cdot)$ has a minimum at zero. By local $C^1$ compactness, $U'(t_i)\to0$.

Step~2 provides a periodic pair with minimum $m$ in the first component. Applying the inverse function theorem as in Step~1, we find $m_i\to m$ and $\tau_i\to0$ such that, for all large $i$,
\[
 U_{m_i}(\tau_i)=U(t_i),\qquad U_{m_i}'(\tau_i)=U'(t_i).
\]
By Proposition~\ref{inj}\,\textup{(i)},
\[
 (U,V)(t_i+t)=(U_{m_i},V_{m_i})(\tau_i+t)
 \qquad\text{for all }t\in\R .
\]
Taking infima of the first components gives $m_i=m$. Thus $U$ attains its infimum at $t_i-\tau_i$. Translating a minimum to zero, we obtain uniqueness from the same proposition.

Locally, $T(m)=T/\lambda(m)$ and $(U_m,V_m)(T(m)\,\cdot)=P_m(T\,\cdot)$, so Step~1 gives the $C^1$ dependence in~\textup{(iii)}. Near $m=1$ the family agrees with the local branch by uniqueness, whence $T(m)\to T_*$ by~\eqref{branch:expansion}. Integrating $U_m'/U_m\le\alpha$ from zero to a maximum in $[0,T(m)]$, we obtain $\alpha T(m)\ge\log(\max U_m/m)>\log(1/m)$. Hence $T(m)\to\infty$ as $m\to0^+$.

\emph{Step 4. Monotonicity of the energy.}
We show that a zero of~$E'(m)$ would produce a third independent Jacobi field of polynomial growth, contrary to Proposition~\ref{inj}\,\textup{(ii)}. For a fixed member~$X$ of the family, we use the parametrisation in~\eqref{aug} and consider the action
\begin{align*}
 \cA(\lambda,P)
 &=\av{\lambda^2 P_1'P_2'+(\alpha-\beta)\lambda P_1'P_2+\alpha\beta P_1P_2}\\
 &\quad-\frac{\alpha\beta}{2p}\av{P_2^p H_\lambda P_2^p}
       -\frac{\alpha\beta}{2q}\av{P_1^q H_\lambda P_1^q}.
\end{align*}
Here $\av{\cdot}$ denotes the period mean, and the gradient with respect to $P$ is $S_\lambda(P)$. For a solution $P(\lambda t)$ we claim that
\begin{equation}\label{action}
 E=\lambda\cA_\lambda-\cA .
\end{equation}
Indeed, in the notation of~\eqref{energy}, the mean of~$\mathcal P[w(\lambda\,\cdot)]$ is
\[
 \int_0^\infty -sH'(s)\av{w(\cdot)w(\cdot+\lambda s)}\dd s
 =\tfrac12 (1+\lambda\partial_\lambda)\av{w H_\lambda w}.
\]
Here integration by parts is justified by~$sH(s)\to0$ at both ends of~$(0,\infty)$. Averaging~\eqref{energy} now gives~\eqref{action}.

We now differentiate with respect to $m$ at $(P,\lambda)=(X,1)$ and denote this derivative by a dot. Since $U'(0)=0$ and $\dot P_1(0)=1$, the Jacobi fields $X'$ and $\dot P+\dot\lambda\,tX'$ are linearly independent. They span the space of polynomially bounded Jacobi fields by Proposition~\ref{inj}\,\textup{(ii)}.

In particular, the first component of every such field has the same value at $0$ and $T$. To obtain a contradiction if $E'(m)=0$, set
\[
 W(t)=t\dot P(t)+\frac{\dot\lambda}{2}t^2X'(t).
\]
For any $T$-periodic pair $Y$, we have
\[
 (W+Y)_1(T)-(W+Y)_1(0)
 =T\dot P_1(0)+\tfrac12\dot\lambda\,T^2 U'(0)=T .
\]
It thus suffices to find a periodic solution of $JY=-JW$, for then $W+Y$ would be a Jacobi field of at most quadratic growth.

\Needspace{8\baselineskip}
On the real line, write $[J,t]Z=J(tZ)-tJZ$. Since $JX'=J(\dot P+\dot\lambda\,tX')=0$, the terms linear in $t$ cancel and
\begin{equation}\label{vary}
 JW=[J,t]\dot P+\tfrac{\dot\lambda}{2}[[J,t],t]X' .
\end{equation}
Both commutators preserve periodicity. In the integrals with argument $t+s$ they introduce factors of $s$ and $s^2$, respectively. The evenness of $H$ and integration by parts show that $[J,t]$ is skew-adjoint in the mean $L^2$ inner product.

Differentiating $S_1(X(\lambda\,\cdot))(t)=S_\lambda(X)(\lambda t)$ at $\lambda=1$ and using $S_1(X)=0$, we obtain $\partial_\lambda S_\lambda(X)|_{\lambda=1}=[J,t]X'$. We also have
\begin{equation}\label{second}
 \cA_{\lambda\lambda}(1,X)=-\tfrac12\av{X',[[J,t],t]X'}.
\end{equation}
Indeed, the differential terms on both sides equal $2\av{U'V'}$. For $(r,w)=(q,U)$ or $(p,V)$, periodic integration by parts gives the same nonlocal contribution on both sides,
\[
 \frac{\alpha\beta}{2r}\int_\R s^2H(s)\av{(w^r)'(\cdot)(w^r)'(\cdot+s)}\dd s .
\]
Only the first two moments of $H$ are needed here.

Differentiating~\eqref{action} along the family and using $D_P\cA(1,X)=0$, we obtain
\begin{equation}\label{edot}
 E'(m)=\av{[J,t]X',\dot P}+\dot\lambda\cA_{\lambda\lambda}(1,X)
      =-\av{X',JW},
\end{equation}
where the last equality follows from skew-adjointness and~\eqref{vary}--\eqref{second}.

Suppose that $E'(m)=0$. By~\eqref{edot}, $JW$ is orthogonal to $X'$. If $\dot\lambda\ne0$, then $\dot P+\dot\lambda\,tX'$ is not periodic, so $X'$ spans the periodic kernel of $J$. If $\dot\lambda=0$, the kernel is spanned by $X'$ and $\dot P$. In this case $\av{\dot P,JW}=\av{\dot P,[J,t]\dot P}=0$ by~\eqref{vary} and skew-adjointness.

In either case the Fredholm alternative gives a $T$-periodic solution of $JY=-JW$. This contradicts the increment of the first component of $W+Y$ over one period. Hence $E'(m)\ne0$.

As $m\to1^-$, the profiles converge to $(1,1)$ by~\eqref{branch:expansion}. As $m\to0^+$, both profiles centred at a minimum of $U$ tend locally to zero by~\eqref{log} and~\eqref{lowcompare}. Dominated convergence in~\eqref{energy} yields
\[
 \lim_{m\to0^+}E(m)=0,\qquad \lim_{m\to1^-}E(m)=\Eh.
\]
Since $\Eh<0$ and $E'$ never vanishes, we conclude that $E'(m)<0$ on $(0,1)$.

For every positive singular solution, Theorem~\ref{main} ensures $\inf_\R U>0$, so Step~3 applies. Conversely, undoing the change of variables~\eqref{profiles} turns every positive periodic solution of~\eqref{eq} into a solution of~\eqref{sys}. Comparison with~\eqref{model} ensures that the potentials are finite and the singularity is nonremovable. The unique minimum of $U_m$ in each period fixes the phase modulo $T(m)$.
\end{proof}

\subsection{The case of equal exponents}\label{sec:equal}

For $p=q$, we have $\alpha=\beta=(N-2)/2$ and $A=B$ by~\eqref{scales} and~\eqref{amp}. We show that $U=V$ for every bounded positive solution of~\eqref{eq}.

\begin{proof}[Proof of Corollary~\ref{equal}]
Let $h=U-V$ and $F=U^p-V^p$. By convexity, $p V^{p-1}h\le F\le p U^{p-1}h$. Subtracting the equations in~\eqref{eq} and using $H\ge0$, we obtain
\[
 h(-h''+\alpha^2h)
 =\alpha^2h\big[(H*V^p)V^{p-1}-(H*U^p)U^{p-1}\big]
 \le -\frac{\alpha^2}{p}F(H*F).
\]
Since $F$ need not be square integrable a priori, we test with $\chi^2$, where $\chi\in C_c^\infty(\R)$. Integration by parts gives
\[
 \int_\R\bigl(|(\chi h)'|^2+\alpha^2\chi^2 h^2\bigr)
 \le \int_\R |\chi'|^2h^2-\frac{\alpha^2}{p}\int_\R\chi^2 F(H*F).
\]
By the evenness of $H$,
\begin{align*}
 \int_\R\chi^2 F(H*F)
 &=\int_\R\chi F\big[H*(\chi F)\big]\\
 &\quad+\frac12\iint_{\R^2}H(t-s)F(t)F(s)
          \big(\chi(t)-\chi(s)\big)^2\dd s\dd t .
\end{align*}
The first term is nonnegative by~\eqref{prod} and Plancherel's theorem. For the second, we use $\|\chi(\cdot+s)-\chi\|_2\le |s|\,\|\chi'\|_2$ to bound its absolute value by
\[
 \tfrac12\|F\|_\infty^2\|\chi'\|_2^2\int_\R s^2H(s)\dd s\le C\|\chi'\|_2^2,
\]
since $H$ decays exponentially by~\eqref{hk}. Taking $\chi(t)=\chi_0(t/R)$ with $\chi_0\in C_c^\infty(\R)$ equal to one on $[-1,1]$, we get
\[
 \alpha^2\int_{-R}^R h^2\dd t\le C\|\chi'\|_2^2\le C/R .
\]
Letting $R\to\infty$ gives $U=V$ and hence $u=v$ by Theorem~\ref{main} and~\eqref{profiles}.

It remains to prove the classification under the additional assumption on $\mu$. In the notation of Feng and Yang~\cite{FY}, $K_{N-\mu}=\kappa H$ and $c_0=(p\alpha^2/\kappa)^{1/(2p-2)}$. Hence $c_0U$ solves the scalar equation in~\cite[(1.6)]{FY}. By~\cite[Theorem~1.3]{FY}, the nonconstant profiles with positive infimum are, up to translation,
\[
 U_m=V_m=c_0^{-1}v_{c_0m},\qquad 0<m<1,
\]
where $v_{c_0m}$ has minimum $c_0m$ at zero. This proves Theorem~\ref{class}\,\textup{(i)--(ii)} in this case.

Writing $E_{\rm FY}(c)$ for the energy~\cite[(1.8)]{FY} at minimum $c$, we obtain from~\eqref{energy}
\[
 E(m)=\frac{2}{c_0^2}E_{\rm FY}(c_0m),\qquad
 \Eh=-\alpha^2(1-1/p).
\]
The regularity and energy assertions in~\textup{(iii)} now follow from~\cite[Theorem~1.4]{FY}. For the period,~\cite[(3.6)]{FY} gives $T(m)>(2/\alpha)\log(1/m)$, so $T(m)\to\infty$ as $m\to0^+$. At the other endpoint we take the positive square root in~\eqref{freq} to recover the scalar frequency equation
\[
 \omega^2+(2-p)\alpha^2-c_0^{2p-2}\widehat K_{N-\mu}(\omega)=0 .
\]
In view of~\cite[Lemma~3.6]{FY}, we thus have $T(m)\to T_*$ as $m\to1^-$.
\end{proof}

\noindent\textbf{Data availability.} No datasets were generated or analysed in this mathematical study.

\medskip
\noindent\textbf{Use of AI tools.}
We developed parts of the proofs in discussions with OpenAI Codex.
We also used it to draft and polish the manuscript.
\renewcommand{\bibfont}{\fontsize{10.6}{13.3}\selectfont\frenchspacing\urlstyle{same}\rightskip=0pt plus 1em\relax}
\setlength{\bibsep}{3pt plus 1pt minus 1pt}

\hypersetup{urlcolor=black}

\end{document}